%% file: main.tex
\pdfoutput=1
\documentclass[11pt,letterpaper]{article}
\usepackage{jahnel}
\usepackage{graphicx}
\DeclareMathOperator{\dist}{dist}
\newcommand{\cS}{\mathcal S}
\newcommand{\cC}{\mathcal C}

\runningtitle{Isotropic Poisson line Cox percolation}
\hypersetup{pdftitle={A nontrivial phase transition for isotropic Poisson line Cox percolation},pdfauthor={Christian Hirsch, Benedikt Jahnel}}

\title{\textbf{A nontrivial phase transition for isotropic\\ Poisson line Cox percolation}}

\author{%
  Christian Hirsch\thanks{Institut f\"ur Mathematische Stochastik, Georg-August-Universit\"at G\"ottingen, Goldschmidtstra\ss e~7, 37077 G\"ottingen, Germany. \texttt{christian.hirsch@uni-goettingen.de}. \orcid{0000-0003-4136-3740}.}
  \and
  Benedikt Jahnel\thanks{Institut f\"ur Mathematische Stochastik, Technische Universit\"at Braunschweig, Universit\"atsplatz~2, 38106 Braunschweig, Germany, and Weierstrass Institute for Applied Analysis and Stochastics, Mohrenstra\ss e~39, 10117 Berlin, Germany. \texttt{benedikt.jahnel@tu-braunschweig.de}. \orcid{0000-0002-4212-0065}.}%
}

\date{3rd January 2027}

\begin{document}

\maketitle
\thispagestyle{plain}

\begin{abstract}
We study the planar Boolean model formed by disks centred at Poisson points on isotropic Poisson lines. For every positive line intensity~$\mu$ and disk radius~$r$, we show that the critical linear point intensity for percolation is positive and finite. We determine its order up to universal constants for all $\mu,r>0$, including the logarithmic growth as $\mu r\to0$. We also prove convergence to the critical intensity of the Poisson--Boolean model in the dense-line limit, uniqueness of the unbounded component, and a lower bound ruling out stretched exponential decay of crossing probabilities. For the supercritical phase, a multiscale argument for closed lattice crossings uses that lines meeting two distant windows have normal angles in a short interval, so that deleting these directions decouples the windows. For the subcritical phase, a second multiscale argument for occupied crossings conditions on the lines shared by distant windows and uses a crossing estimate that is uniform over prescribed lines. 

\medskip
\noindent\textit{2020 Mathematics Subject Classification.} Primary 60K35; Secondary 60D05, 60G55.

\noindent\textit{Key words and phrases.} Continuum percolation, Poisson line Cox process, Boolean model, renormalisation.
\end{abstract}

\section{Introduction}
\label{sec:introduction}

Poisson line Cox processes describe points distributed along a random system of straight lines. Choi and Baccelli~\cite[Section~II]{ChBa18} study this construction as a model for vehicles distributed along random roads. Placing a disk around each point gives a model of connectivity in which both the geometry of the lines and the gaps between points matter; such models are studied for device-to-device networks on street systems in~\cite{CGHJEP18}. We study the planar isotropic model, in which the lines have no preferred direction. Conditionally on the lines, the points on each line form a Poisson process, independently from line to line.
Intersections between lines allow occupied paths to pass from one line to another. Increasing the point intensity makes such connections more likely locally, but a single line can also influence configurations in regions arbitrarily far apart. Establishing percolation therefore requires control of these connections across increasing spatial scales. 

General criteria for Cox percolation were proved in~\cite[Section~2.1]{HJC19}. The supercritical result there assumes stabilisation of the directing random measure together with an additional connectivity condition. Poisson line length measures do not satisfy the stabilisation hypothesis; see the discussion in~\cite[Section~3]{JT22}.

Phase transitions for a non-stabilising environment of horizontal and vertical Poisson lines were established in~\cite{JJV23}, where it is also shown that connection probabilities in the subcritical phase do not decay exponentially~\cite[Proposition~1.5]{JJV23}. The supercritical argument there exploits the two coordinate directions to compare occupied connections along streets with bond percolation on a randomly stretched square lattice~\cite[Sections~1.3 and~2]{JJV23}. The outlook in~\cite[Section~1.4]{JJV23} identifies the general Poisson line environment as a further problem, for which this lattice representation is unavailable. Hil\'ario, S\'a, Sanchis, and Teixeira~\cite[Section~9]{HSST26} also ask whether the Poisson line Cox Boolean model has a nontrivial phase transition. Percolation in environments whose dependence is carried by lines or columns has also been studied on lattices, by Hoffman~\cite{Hof05} and by Duminil-Copin, Hil\'ario, Kozma, and Sidoravicius~\cite{DHKS18}, and for Poisson cylinders, by Tykesson and Windisch~\cite{TW12} and by Hil\'ario, Sidoravicius, and Teixeira~\cite{HST15}.

Our results answer this question in the planar isotropic case: the critical intensity is positive and finite. \cref{thm:main} treats the supercritical part. For every positive line intensity~$\mu$ and disk radius~$r$, the Boolean model percolates almost surely once the linear point intensity exceeds a constant multiple of $r^{-1}[1+\logp(1/(\mu r))]$. In particular, the critical intensity grows at most logarithmically as the line density tends to zero at fixed radius. \cref{sub:thm:main} treats the subcritical part: for every $\mu$ and~$r$ the Boolean model has only bounded components once the linear point intensity is sufficiently small. \cref{cor:dense-planar} gives two-sided bounds. When $\mu r\ge1$, the critical linear intensity is within universal constant factors of $1/(\mu r^2)$. When $\mu r<1$, it is of order $r^{-1}[1+\log(1/(\mu r))]$. The lower bound in this regime follows by rescaling to unit line intensity and estimating the probability that a chain traverses a fixed annulus containing only a few lines.

We prove percolation by comparing the Boolean model with a site model on a fine square lattice. A site is declared open when there is a Cox point sufficiently close to it. The lattice spacing is chosen so that an infinite nearest-neighbour path of open sites produces an unbounded occupied component. To establish such a path, we join open crossings of overlapping rectangles.
At the initial scale, we look for a polygon that encloses the inner square and whose sides lie on lines of the process. We use four lines, two nearly horizontal and two nearly vertical. If points are sufficiently dense along these lines, the polygon prevents a closed crossing from the inner square to the boundary of a larger square. We prove this estimate uniformly after deleting a small set of directions, because such deletions also occur in the comparison between scales.

A closed crossing at a larger scale forces two smaller closed crossings in well-separated windows. These events can depend on the same Poisson lines. However, every line meeting both windows has its normal angle in a short angular interval. Deleting all lines in that interval makes the two local configurations independent. Since deleting points can only create additional closed crossings, the independent configurations give an upper bound on the probability of the original pair of crossings. \cref{fig:deletion} illustrates this comparison.

We therefore estimate crossing probabilities uniformly over the angular restrictions produced by deletion. The ratios between successive scales increase sufficiently rapidly that the total angular loss remains small. The resulting quadratic recursion makes closed crossings increasingly unlikely. Planar crossing duality and a summable bound over the scales give positive probability of an unbounded connected union of open rectangle crossings. One fixed point intensity is used throughout the argument.

The subcritical phase requires a different argument: deleting lines can destroy an occupied crossing but cannot create one. We dominate the occupied set by the sites near many lines together with an independent Bernoulli field, and run a second multiscale argument, now for occupied crossings. Given the lines that meet several distant windows, the crossings in these windows are independent.  The induction bounds how much one prescribed line can increase the crossing probability, and the Poisson law of the number of shared lines then gives a bound for the joint crossing probability; \cref{sec:subcritical} begins with a more detailed overview.

\cref{sec:setting} introduces the model and states the main results. \cref{sec:strategy} proves \cref{thm:main} from an initial estimate and a crossing recursion. \cref{sec:subcritical} proves \cref{sub:thm:main,cor:dense-planar}. \cref{sec:unique-decay,sec:dense-limit} prove uniqueness, the crossing lower bound, and the dense-line limit. \cref{sec:extensions} discusses random radii, other directional distributions, higher dimensions, and the open question on the decay of long connections.

\section{Setting and main results}
\label{sec:setting}

The model has three parameters: the line intensity $\mu>0$, the point intensity $\lambda>0$ along each line, and the disk radius $r>0$. We first specify the random lines, then place points on them, and finally take the union of disks around those points. The normalisation of the line intensity will make $\mu$ equal to the expected total line length per unit area.

For $\theta\in[0,\pi)$, put $n_\theta\coloneqq(\cos\theta,\sin\theta)$. This vector is normal to the line, and the parameter $\varsigma\in\R$ gives its signed displacement from the origin. We parameterise unoriented lines by
\begin{equation}\label{eq:line-parameters}
  \ell(\theta,\varsigma)\coloneqq\{x\in\R^2\colon x\cdot n_\theta=\varsigma\},\qquad\theta\in[0,\pi),\ \varsigma\in\R\,.
\end{equation}
Let $\cL$ be a Poisson process on this space of lines, with intensity measure
\begin{equation}\label{eq:line-intensity}
  \nu_\mu(\d\theta\,\d \varsigma)\coloneqq\frac\mu\pi\dd\theta\dd \varsigma\,.
\end{equation}
The constant angular density expresses isotropy, while Lebesgue measure in the displacement parameter gives translation invariance. The random measure directing the Cox process records the total length of these lines inside a set. For a Borel set $\mathcal Y\subseteq\R^2$, define
\begin{equation}\label{eq:directing-measure}
  \Lambda(\mathcal Y)\coloneqq\sum_{\ell\in\cL}\cH^1(\ell\cap \mathcal Y)\,,
\end{equation}
where $\cH^1$ denotes length. For bounded~$\mathcal Y$, write $\lvert \mathcal Y\rvert$ for its area. Campbell's formula~\cite[Proposition~2.7]{LP17} and integration over line displacements give $\E\Lambda(\mathcal Y)=\mu\lvert \mathcal Y\rvert$, which explains the chosen normalisation.

Conditionally on~$\cL$, let $X_\lambda$ be Poisson with intensity measure~$\lambda\Lambda$. Equivalently, place an independent Poisson point process of intensity~$\lambda$ per unit length on each line and take their union. The marking theorem makes these pairs of lines and point configurations a Poisson process on the corresponding marked space~\cite[Theorem~5.6]{LP17}. This representation will allow us to delete a line together with all its points. Both $\Lambda$ and $X_\lambda$ are locally finite almost surely, and $\P$ denotes the joint law of the lines and their points.

\begin{figure}[ht]
  \centering
  \input{figures/fig_model}
  \caption{Numerical illustration of the model in the window $[0,12]\times[0,7]$ with $\mu=0.6$, $\lambda=1.4$ and $r=0.5$. Grey lines are the lines of~$\cL$ meeting the window, dots are the points of~$X_\lambda$ in the window, and disks are the balls $B(x,r)$. The largest connected component of $\Xi_\lambda$ within the window is shaded in teal. It passes from one line to another near intersections; the other components are separated from it by gaps between consecutive points along the lines.}
  \label{fig:model}
\end{figure}
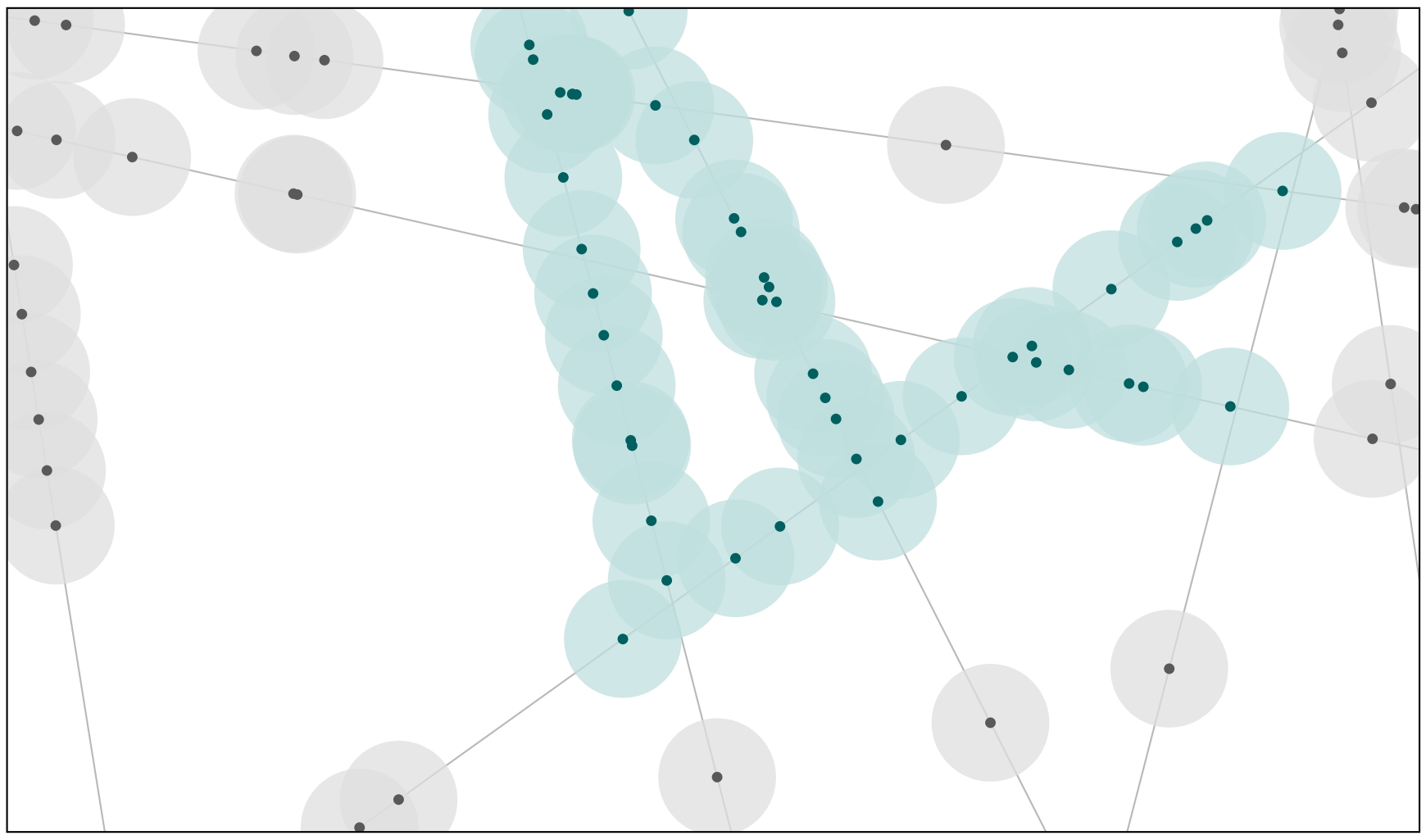

For $x\in\R^2$ and $t>0$, write $B(x,t)$ for the open Euclidean disk of radius~$t$ centred at~$x$. The occupied set is the union of disks of radius~$r$ around the Cox points:
\begin{equation}\label{eq:occupied-set}
  \Xi_\lambda\coloneqq\bigcup_{x\in X_\lambda}B(x,r)\,.
\end{equation}
Two such disks are connected when they overlap, including when their centres lie on different lines. \cref{fig:model} illustrates these connections. We say that $\Xi_\lambda$ percolates if it has an unbounded connected component and define
\begin{equation}\label{eq:critical-intensity}
  \lambda_c(\mu,r)\coloneqq\inf\{\lambda>0\colon\P(\Xi_\lambda\text{ percolates})>0\}\,,
\end{equation}
with $\inf\varnothing=\infty$. Our first main result gives a finite upper bound for this threshold. To state it uniformly in the line density, put $\logp t\coloneqq\max(0,\log t)$ for $t>0$.

Throughout, universal constants are positive and finite and do not depend on the model parameters, the scales, or the angular restrictions considered below. We use $C$ for the constant in the main bound, $c,C_0$ for those in the initial estimate, and subscripted constants for intermediate bounds.

\begin{theorem}[Supercritical phase]
\label{thm:main}
There is a universal finite constant~$C$ such that, for every $\mu,r>0$,
\begin{equation*}
  \lambda_c(\mu,r)\le\frac{C}{r}\Bigl[1+\logp\Big(\frac{1}{\mu r}\Big)\Bigr]<\infty\,.
\end{equation*}
Moreover, $\Xi_\lambda$ percolates almost surely whenever $\lambda\ge Cr^{-1}[1+\logp(1/(\mu r))]$.
\end{theorem}

\cref{thm:main} applies at every positive line density, including arbitrarily sparse line environments. Rescaling space by $x\mapsto x/r$ gives $\lambda_c(\mu,r)=r^{-1}\lambda_c(\mu r,1)$, so the product~$\mu r$ is the dimensionless line density. For fixed~$r$, this upper bound grows at most logarithmically as $\mu$ tends to zero. The critical intensity is non-increasing in~$\mu$. Indeed, the superposition of two independent models with line intensities $\mu$ and $\mu'-\mu$ and the same point intensity has the law of the model with line intensity~$\mu'$, and its occupied set contains that of the first model. The optimality of the upper bound is discussed after \cref{cor:dense-planar}.

Our second main result shows that the critical intensity is positive.

\begin{theorem}[Subcritical phase]
\label{sub:thm:main}
For every $\mu,r>0$, we have
\begin{equation*}
  \lambda_c(\mu,r)>0\,.
\end{equation*}
More precisely, there is a function $\lambda_0\colon(0,\infty)\to(0,\infty)$ such that, for all $\mu,r>0$ and all $\lambda\le\lambda_0(\mu r)/r$, almost surely all connected components of~$\Xi_\lambda$ are bounded.
\end{theorem}

\cref{thm:main,sub:thm:main} together give $0<\lambda_c(\mu,r)<\infty$ for all $\mu,r>0$, so the phase transition is nontrivial at every line intensity and disk radius. The subcritical proof also controls the probability of long connections: for small~$\lambda$, the probability that the occupied set connects a disk to the complement of the concentric disk of eight times its radius decays polynomially in the scale; see \eqref{sub:eq:chain-crossing-bound} and \cref{sub:rem:all-scales}. Random radii and higher dimensions are discussed in \cref{sec:extensions}.

The two proofs also give bounds on the critical intensity. The upper and lower bounds have the same order throughout the parameter range.

\begin{corollary}[Two-sided bounds on the critical intensity]
\label[corollary]{cor:dense-planar}
There are universal constants $0<c_{\rm d}<C_{\rm d}<\infty$ such that, for all $\mu,r>0$, we have
\[
   \frac{c_{\rm d}\,[1+\logp(1/(\mu r))]}{r\max\{1,\mu r\}}\le\lambda_c(\mu,r)\le\frac{C_{\rm d}\,[1+\logp(1/(\mu r))]}{r\max\{1,\mu r\}}\,.
\]
\end{corollary}
For $\mu r\ge1$, the bounds read $c_{\rm d}/(\mu r^2)\le\lambda_c(\mu,r)\le C_{\rm d}/(\mu r^2)$. Since the mean number of Cox points per unit area is $\mu\lambda$, at criticality the mean number of points in a disk of radius~$r$ then stays between two positive universal constants. For $\mu r<1$, the bounds show that the critical intensity is of order $r^{-1}[1+\log(1/(\mu r))]$. We prove the corollary at the start of \cref{sec:subcritical}. The two proofs of the phase transition are multiscale arguments for crossings of annuli, but they decouple distant crossings in opposite ways. Deleting lines can only create closed crossings. In the supercritical phase, the lines meeting two distant windows can therefore be deleted, at the price of a short interval of directions. In the subcritical phase, deletion goes in the wrong direction. There we condition on the lines shared by several windows and control them through their intensity.

The following result describes the unbounded component and gives a lower bound on long connections. For $x\in\R^2$ and $R>r$, let $\mathcal J_r(x,R)$ be the event that there is a finite sequence of Cox points with consecutive distances less than $2r$, starting in $\bar B(x,R-r)$ and ending outside $\bar B(x,8R+r)$, where $\bar B$ denotes a closed disk. We write $\mathcal J=\mathcal J_1$.

\begin{theorem}[Uniqueness and long connections]
\label[theorem]{thm:unique-decay}
For every $\mu,\lambda,r>0$, almost surely $\Xi_\lambda$ has at most one unbounded component. Moreover, there are constants $C,R_*>0$ depending on $\mu r$ and $\lambda r$ such that
\[
  \P(\mathcal J_r(0,R))\ge \exp\{-C(\log(R/r))^2\}\qquad(R/r\ge R_*).
\]
\end{theorem}

In particular, there is a unique unbounded component almost surely for $\lambda>\lambda_c(\mu,r)$. Even in the subcritical phase, the upper bounds on long connections cannot be stretched exponential. This absence of exponential decay was first observed for the environment of horizontal and vertical Poisson lines in~\cite[Proposition~1.5]{JJV23}, where a bundle of parallel lines in a strip of bounded width carries a long connection at a cost of order $\exp(-C\log R\,\log\log R)$. Our lower bound uses the same mechanism. For isotropic lines, the bundle must in addition be aligned in direction up to an angle of order $r/R$, which costs a further factor of order $r/R$ for each line and leads to the exponent $(\log(R/r))^2$. We prove these assertions in \cref{sec:unique-decay}.

At high line intensity, the critical point density approaches that of the ordinary Poisson--Boolean model. Write $\lambda_{\rm PB}$ for the critical intensity of a homogeneous planar Poisson point process with disks of radius one.

\begin{theorem}[Dense-line limit]
\label[theorem]{thm:dense-limit}
As $\mu r\to\infty$,
\[
  \mu r^2\lambda_c(\mu,r)\longrightarrow\lambda_{\rm PB}.
\]
\end{theorem}

Local convergence of the Cox process alone does not imply convergence of the critical intensities. In \cref{sec:dense-limit}, we compare point counts with those of a homogeneous Poisson process on an initial window and use the two crossing recursions to extend the comparison to arbitrarily large scales.

\section{The supercritical phase: proof of \texorpdfstring{\cref{thm:main}}{the first main theorem}}
\label{sec:strategy}

We prove \cref{thm:main} by controlling closed lattice crossings at successively larger scales. The recursion makes these probabilities summable, so planar crossing duality gives a sequence of mutually connected open rectangle crossings. We first derive this criterion and then choose the initial scale and the point intensity.

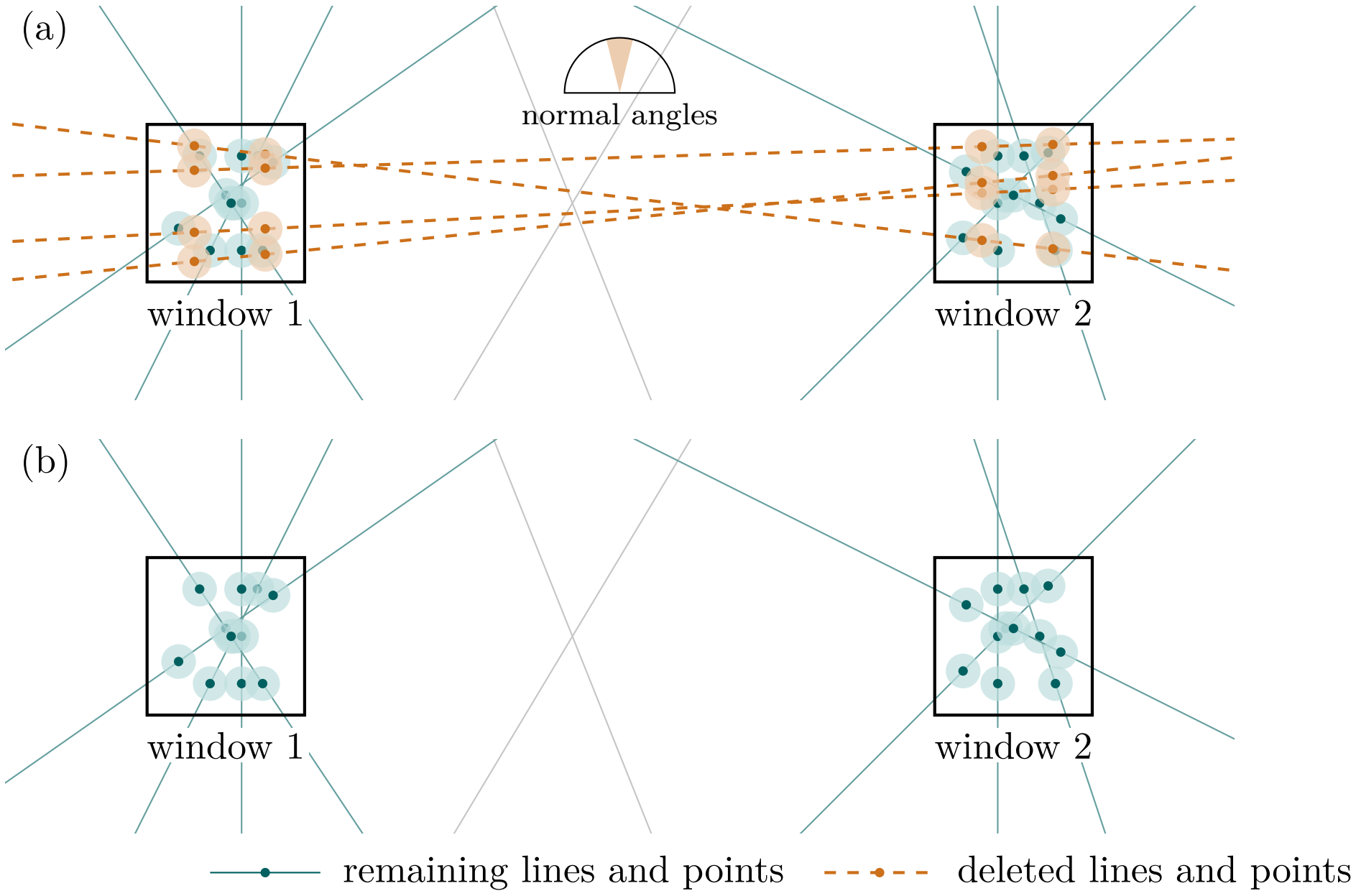
\begin{figure}[ht]
  \centering
  \input{figures/fig_angular_deletion}
  \caption{Angular deletion in two separated observation windows, schematic. (a)~The dashed amber lines have normal angles in the shaded sector of the inset; this sector contains every direction that permits a line to meet both squares. (b)~Removing all lines in this angular interval and their points leaves the solid lines and their points shown in~(a). No remaining line meets both windows, so the two restrictions of the marked Poisson process are independent. Solid teal segments show the remaining lines, dark dots show their points, and disks show neighbourhoods of the displayed points. Only points inside the windows are shown. The angular range and disk radii are enlarged for visibility.}
  \label{fig:deletion}
\end{figure}

The reduction of one large crossing to two separated smaller crossings follows the geometric argument used by Gou\'er\'e~\cite[Lemma~3.3]{Gou08} for Poisson--Boolean percolation. Here the two smaller crossings may depend on the same lines, so the reduction must be accompanied by a comparison of their laws. Estimates for lines meeting two separated sets also enter the study of Poisson cylinders by Tykesson and Windisch~\cite[Lemma~3.1]{TW12}. In the present model, deleting a short interval of normal angles makes the two local configurations independent, as illustrated in \cref{fig:deletion}.

The angular restriction changes the law of the lines. We therefore formulate all crossing estimates uniformly over the sets of directions that can remain after deletion. The permitted total loss of directions will be small enough for the initial polygon construction to apply throughout the comparison.

\subsection{Lattice events and probability estimates}
\label{sec:lattice-events}

We record nearby Cox points on a lattice so that an infinite connected set of open sites produces an occupied Boolean component. We estimate closed paths crossing square annuli and later use planar duality to obtain open rectangle crossings. The initial estimate and the recursion give bounds on the probability of a closed crossing.

For $v=(v_1,v_2)\in\R^2$, write $\lVert v\rVert_1\coloneqq\lvert v_1\rvert+\lvert v_2\rvert$, $\lVert v\rVert_2\coloneqq(v_1^2+v_2^2)^{1/2}$ and $\lVert v\rVert_\infty\coloneqq\max(\lvert v_1\rvert,\lvert v_2\rvert)$. Let $\N\coloneqq\{1,2,\dots\}$. The lattice spacing is $h=r/8$ for the proof of \cref{thm:main}. We allow $0<h\le r/8$ and a distance threshold $b\in[r/2,r)$ with $2b+h<2r$ for the crossing recursion and percolation criterion below. Work on~$h\Z^2$. Nearest neighbours are at Euclidean distance~$h$, whereas star neighbours are distinct sites at maximum-norm distance~$h$. A path is a finite sequence of sites with consecutive sites adjacent in the specified sense; connectedness means that every pair can be joined by such a path.

The state of a site $z\in h\Z^2$ records whether there is a Cox point within distance~$b$ (we take $b=r/2$ for \cref{thm:main}):
\begin{equation}\label{eq:site-states}
  z\text{ is \emph{open}}\quad\Longleftrightarrow\quad X_\lambda(B(z,b))\ge1\,.
\end{equation}
A site that is not open is called \emph{closed}.
For each open site, choose a point $p_z\in X_\lambda\cap B(z,b)$. If $z,w$ are nearest neighbours, then $\lVert p_z-p_w\rVert_2<2b+h<2r$, so the Boolean disks centred at $p_z,p_w$ intersect. Hence, for every connected open set of sites, the disks associated with its sites lie in one Boolean component. If the set of sites is infinite, it is unbounded because the lattice is locally finite. The points~$p_z$ are then unbounded as well, since $\lVert p_z-z\rVert_2<b$. Thus, an infinite nearest-neighbour open cluster implies percolation of~$\Xi_\lambda$.

We use star adjacency for closed paths because planar site crossing duality pairs nearest-neighbour open paths with closed paths that may also take diagonal steps. The site states in \eqref{eq:site-states} may be dependent at arbitrarily large distances, and the choice of lattice does not remove this dependence.

Write $Q_L(x)\coloneqq x+[-L,L]^2$ and $Q_L\coloneqq Q_L(0)$. Every scale $L$ considered here belongs to~$h\N$ and is at least~$r$, and every crossing centre~$x$ belongs to~$h\Z^2$. To prove percolation for sufficiently large $\lambda$, we will make closed crossings unlikely. Define
\begin{equation}\label{eq:bad-crossing}
  \cB(x,L)\coloneqq\Bigg\{
    \begin{gathered}
      \text{there is a closed star path in }Q_{2L}(x)\text{ joining}\\
      \text{a site of }Q_L(x)\text{ to a site of }\partial Q_{2L}(x)
    \end{gathered}
  \Bigg\}\,.
\end{equation}
Every site of the path lies in $Q_{2L}(x)$, and its state is determined by the points in its disk of radius~$b$. Hence, $\cB(x,L)$ depends only on points in $Q_{2L+b}(x)\subseteq Q_{3L}(x)$. Adding points can only change closed sites into open sites, so this event is decreasing under addition of points. Equivalently, deleting lines and their points preserves every closed crossing already present.

The initial estimate must continue to hold when some directions have been deleted. For a measurable set $E\subseteq[0,\pi)$, let $\P_E$ denote the same construction with line intensity measure $\1\{\theta\in E\}\nu_\mu(\d\theta\,\d \varsigma)$. The parameters $\mu,\lambda,r$ remain fixed, and the angular density is not renormalised after restriction. The original isotropic law is $\P=\P_{[0,\pi)}$, and $\lvert E\rvert$ denotes the Lebesgue measure of an angular set. By the restriction theorem for Poisson processes~\cite[Theorem~5.2]{LP17}, deleting all lines with normal angles outside~$E$, together with their points, gives precisely the law~$\P_E$. Using the same point configurations on the remaining lines couples the restricted point process to the original one by inclusion.
The first proposition bounds $\P_E(\cB(0,L))$ uniformly over these restrictions. Its two terms correspond to the two stages of the construction: finding lines that form a polygon around the inner square and then obtaining sufficiently dense points along them.

\begin{proposition}[Uniform initial-scale estimate]
\label[proposition]{prop:initial}
There are universal constants $c,C_0>0$ such that, whenever $\lvert[0,\pi)\setminus E\rvert\le10^{-3}$ and $L\in h\N$ with $L\ge r$,
\begin{equation*}
  \P_E(\cB(0,L))\le C_0\e^{-c\mu L}+C_0(1+L/r)\e^{-c\lambda r}\,.
\end{equation*}
\end{proposition}
The proof is given in \cref{sec:initial}.
The first term bounds the probability that one of the four families of lines needed to form the polygon is empty. Once the lines have been chosen, the second term bounds the probability that some interval along them contains no Cox point. Increasing~$L$ gives more candidate lines for each side of the polygon and also more intervals to fill. Thus, we first choose $L$ of order $\max(r,1/\mu)$, with a sufficiently large constant, to make the first probability small. We then take $\lambda$ large enough that the exponential factor in the second term compensates for the number of intervals. This is the source of the logarithm in the final intensity bound.

The recursion compares one crossing at scale~$L_{n+1}$ with two crossings at scale~$L_n$. To make the smaller crossings independent, we delete the directions of lines that can meet both windows. The sum of the angular measures deleted at successive scales must stay below the threshold in \cref{prop:initial}.

Fix an integer $A\ge2^{20}$; for \cref{thm:main} we take $A=2^{20}$. For $n\ge0$, set
\begin{equation}\label{eq:scales-angular-loss}
  A_n\coloneqq A(n+1)^2,\qquad L_{n+1}\coloneqq A_nL_n,\qquad\delta_n\coloneqq64\sum_{k=n}^\infty A_k^{-1}\,.
\end{equation}
Here $L_0\in h\N$ and $L_0\ge r$ will be chosen in the proof. Thus, $L_n=L_0A^n(n!)^2$, $\delta_n=\delta_{n+1}+64/A_n$, and $\delta_0<10^{-3}$. Define
\begin{equation}\label{eq:uniform-crossing-probability}
  \begin{aligned}
    \cE_n\coloneqq\bigl\{E\subseteq[0,\pi)\colon E\text{ is measurable and }\lvert[0,\pi)\setminus E\rvert\le\delta_n\bigr\}\quad\text{and}\quad
    q_n\coloneqq\sup_{E\in\cE_n}\P_E(\cB(0,L_n))\,.
  \end{aligned}
\end{equation}
Each law~$\P_E$ is translation invariant, so $q_n$ also bounds these probabilities at every lattice translate. At step $n$, we delete a set of directions $I$ of measure at most $64/A_n$. If $E\in\cE_{n+1}$, then $E\setminus I\in\cE_n$ because $\delta_{n+1}+64/A_n=\delta_n$.

\begin{proposition}[Crossing recursion]
\label[proposition]{prop:recursion}
For every $n\ge0$, we have
\begin{equation*} 
  q_{n+1}\le2401\,A_n^4q_n^2\,.
\end{equation*}
\end{proposition}

The factor $2401\,A_n^4$ counts the pairs of positions of the two smaller crossings; the square~$q_n^2$ reflects their independence after the deletion.
It remains to explain why positive probability of percolation implies probability one. A stationary Poisson hyperplane process with positive intensity is mixing when its directional distribution assigns zero mass to every great subsphere, by Hug and Schneider~\cite[Theorem~7.1.4]{HS24}. In the plane this condition means that each individual unoriented direction has probability zero, so it holds for the uniform angular law in \eqref{eq:line-intensity}. The map from $\cL$ to the line-length measure $\Lambda$ is measurable and commutes with translations, so $\Lambda$ is mixing as well.

We verify directly that mixing passes to the Cox process. For a measure or point configuration~$\eta$, write $\tau_y\eta(A)=\eta(A+y)$. Let $F$ and~$G$ be bounded measurable functions of the point configuration in bounded windows, and put $f(\Lambda)=\E[F(X_\lambda)\,\lvert\,\Lambda]$ and $g(\Lambda)=\E[G(X_\lambda)\,\lvert\,\Lambda]$. For all sufficiently large $\lVert y\rVert_2$, the two windows are disjoint. Conditional independence of Poisson restrictions and mixing of~$\Lambda$ give
\[
  \E[F(X_\lambda)G(\tau_yX_\lambda)]
  =\E[f(\Lambda)g(\tau_y\Lambda)]
  \longrightarrow \E[f(\Lambda)]\E[g(\Lambda)]
  =\E[F(X_\lambda)]\E[G(X_\lambda)]\,.
\]
Approximation in $L^1$ by bounded functions of the configuration in bounded windows extends this limit to indicators of arbitrary measurable events. For a translation-invariant event~$A$, it gives $\P(A)=\P(A)^2$. In particular,
\begin{equation}\label{eq:percolation-zero-one}
  \P(\Xi_\lambda\text{ percolates})\in\{0,1\}\,.
\end{equation}

\subsection{Proof of \texorpdfstring{\cref{thm:main}}{the first main theorem}}
\label{sec:proof-main}

The recursion will give a summable bound on closed crossings at all scales. We combine this bound with an elementary planar construction that joins open crossings of overlapping rectangles. Hence, the initial probability $q_0$ alone will suffice for percolation.

\begin{proof}[Proof of \cref{thm:main}]
Fix $\mu,r,\lambda>0$ and an admissible initial scale $L_0$. We first prove the criterion
\begin{equation}\label{eq:percolation-criterion}
 q_0\le\varepsilon\quad\Longrightarrow\quad\P(\Xi_\lambda\text{ percolates})=1,
 \qquad \varepsilon=(2C_1 A^4)^{-1},\quad C_1=256\cdot2401.
\end{equation}
It holds for all the choices of $h,b,A$ allowed above. Put $u_n=C_1A_n^4q_n$. By \cref{prop:recursion} and $A_{n+1}/A_n\le4$, we have
\begin{equation}\label{eq:iterated-crossing-bound}
 u_{n+1}\le\frac{2401}{C_1}\Big(\frac{A_{n+1}}{A_n}\Big)^4u_n^2\le u_n^2.
\end{equation}
Thus, $q_0\le\varepsilon$ implies $u_n\le2^{-2^n}$.

For $t=4L_0\,2^m$, $m\ge0$, let $H(t)$ be the event of a nearest-neighbour open left-to-right crossing of $[0,4t]\times[-t,t]$, and $V(t)$ the event of a nearest-neighbour open bottom-to-top crossing of $[2t,3t]\times[-2t,2t]$. On $H(t)\cap V(t)\cap H(2t)$, every vertical crossing intersects every horizontal crossing of either rectangle, since nearest-neighbour paths joining opposite pairs of sides of a lattice rectangle must intersect; see \cref{fig:rectangles}. Consequently, the intersection of $H(t)$ and $V(t)$ over all such $t$ implies Boolean percolation.

By planar site crossing duality~\cite{Gri99}, failure of either $H(t)$ or $V(t)$ implies a closed star path in $Q_{4t}$ whose endpoints are at maximum-norm distance at least $t$. Choose $n$ such that $4L_n\le t<4L_{n+1}$. Rounding its first endpoint to a centre $x\in L_n\Z^2$ moves it by at most $L_n/2$ in maximum norm. Thus, $x\in Q_{17L_{n+1}}$ and the path reaches outside $Q_{2L_n}(x)$ from inside $Q_{L_n}(x)$. Stopping it at the boundary gives $\cB(x,L_n)$. There are at most $(34A_n+1)^2\le1225A_n^2$ choices for $x$ at scale $n$, simultaneously for all the dyadic values of $t$ in this range. Therefore,
\begin{align*}
 \P\big(\Xi_\lambda\text{ does not percolate}\big)
 &\le\sum_{n\ge0}\sum_{x\in L_n\Z^2\cap Q_{17L_{n+1}}}\P(\cB(x,L_n))\\
 &\le1225\sum_{n\ge0}A_n^2q_n
 \le\frac{1225}{C_1}\sum_{n\ge0}2^{-2^n}<\frac12.
\end{align*}
The zero--one law \eqref{eq:percolation-zero-one} proves \eqref{eq:percolation-criterion}.

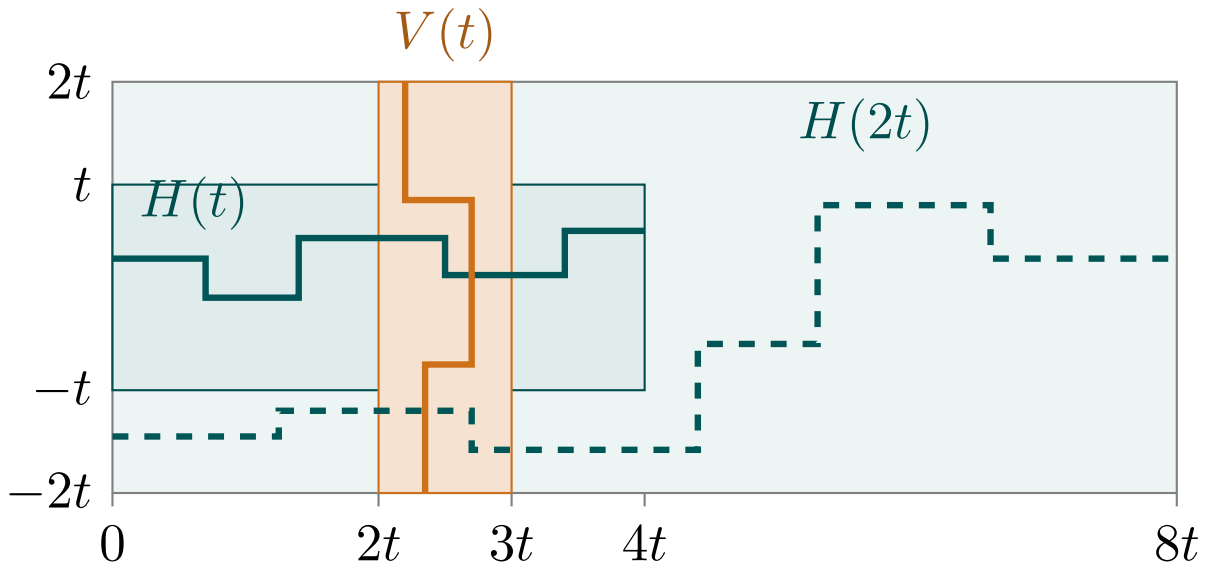
\begin{figure}[ht]
 \centering
 \input{figures/fig_rectangles}
 \caption{Joining open crossings at successive dyadic scales. The horizontal rectangles defining $H(t)$ and $H(2t)$ are nested. The shaded rectangle defining $V(t)$ crosses both vertical ranges, so every vertical nearest-neighbour crossing shares a site with every horizontal crossing.}
 \label{fig:rectangles}
\end{figure}

We now take $h=r/8$, $b=r/2$, and $A=2^{20}$. We choose the initial scale $L_0$ so that all four line families are nonempty with high probability. We then choose the point intensity so that the probability bound for an empty interval along the selected lines is at most $\varepsilon/2$. Let $c,C_0$ be the constants in \cref{prop:initial}. Choose a universal $C_2\ge1$ such that $C_0\exp(-cC_2)\le\varepsilon/2$, and put $C_3\coloneqq11/2+4C_2$. The initial scale is at least both the disk radius and a constant multiple of $1/\mu$. We use the following initial scale and bound on the point intensity:
\begin{align}\label{eq:parameter-choice}
  L_0&\coloneqq h\bigl\lceil\max(r,C_2/\mu)/h\bigr\rceil,&C_4&\coloneqq\frac1c\max\{1,\log(2C_0C_3/\varepsilon)\},\\
  \lambda&\ge\frac{C_4}{r}\bigl[1+\logp(1/(\mu r))\bigr],&1+L_0/r&\le C_3\max\{1,1/(\mu r)\}\,.\notag
\end{align}
Indeed, the definition of~$L_0$ gives $L_0\in h\N$, $L_0\ge r$, $\mu L_0\ge C_2$, and $L_0/r\le9/8+C_2/(\mu r)$, which proves the last inequality. To bound the probability of an empty interval along the chosen lines, observe that the definition of~$C_4$ implies $cC_4[1+\logp(1/(\mu r))]\ge\log(2C_0C_3/\varepsilon)+\logp(1/(\mu r))$, and consequently $C_0(1+L_0/r)\exp(-c\lambda r)\le\varepsilon/2$.

Every $E\in\cE_0$ satisfies $|[0,\pi)\setminus E|\le\delta_0<10^{-3}$. By \cref{prop:initial}, both terms of the initial estimate are at most $\varepsilon/2$, so $q_0\le\varepsilon$. The criterion \eqref{eq:percolation-criterion} gives the claimed almost sure percolation and the bound on $\lambda_c$ with $C=C_4$.
\end{proof}

\subsection{Proof of \texorpdfstring{\cref{prop:recursion}}{the recursion}: deleting directions}
\label{sec:recursion}

A closed crossing at scale $L_{n+1}$ forces two separated closed crossings at scale $L_n$. There are at most $2401A_n^4$ possible pairs of crossing centres. For each pair, the normal angles of lines meeting both windows lie in an interval of length at most $64/A_n$ modulo~$\pi$. The extraction of the smaller crossings follows the geometric argument in Gou\'er\'e~\cite[Lemma~3.3]{Gou08}, applied here to closed lattice paths; see \cref{fig:recursion}.

\begin{figure}[ht]
  \centering
  \input{figures/fig_recursion}
  \caption{Extraction of two crossings in the proof of \cref{prop:recursion}, schematic with $L=1$ and $A_n=6$; the proof uses $A_n\ge2^{20}$. Grey dots form the coarse lattice~$L\Z^2$. The dashed closed path joins~$Q_R$ to~$\partial Q_{2R}$. A vertex $z_{\mathrm{in}}\in\partial Q_R$ and a later vertex $z_{\mathrm{out}}\in\partial Q_{2R}$ are rounded to the centres $x,y\in L\Z^2$. The thick parts give the crossings in $\cB(x,L)$ and~$\cB(y,L)$: they join $Q_L(x)$ to~$\partial Q_{2L}(x)$ inside~$Q_{2L}(x)$, and similarly for~$y$. The shaded windows $Q_{3L}(x)$ and $Q_{3L}(y)$ determine the two events. Deleting all directions that permit a line to meet both windows makes the two configurations independent, as in \cref{fig:deletion}.}
  \label{fig:recursion}
\end{figure}

\begin{proof}[Proof of \cref{prop:recursion}]
Fix an integer $n\ge0$ and write $L\coloneqq L_n$ and $R\coloneqq L_{n+1}=A_nL$. Let $E\in\cE_{n+1}$. Let $\cK$ be the set of all pairs $(x,y)$ with $x,y\in L\Z^2\cap Q_{3R}$ and $\lVert x-y\rVert_\infty\ge(A_n-1)L$. This finite set does not depend on the configuration. Put $W_z\coloneqq Q_{3L}(z)$ for $z\in L\Z^2$. The event~$\cB(z,L)$ is determined by the points in~$W_z$, as shown after \eqref{eq:bad-crossing}.

\emph{Step 1: Reduction by coupling and independence.} We first state the two geometric facts needed for the probability estimate. The first is the covering and counting bound
\begin{equation}\label{eq:recursion-geometric-cover}
  \cB(0,R)\subseteq\bigcup_{(x,y)\in\cK}\bigl(\cB(x,L)\cap\cB(y,L)\bigr),\qquad\#\cK\le2401A_n^4\,.
\end{equation}
The second is that, for every $(x,y)\in\cK$, there is a deterministic measurable set $I=I(x,y)\subseteq[0,\pi)$ with $\lvert I\rvert\le64/A_n$ that contains the normal angle of every line meeting both~$W_x$ and~$W_y$. We will prove the covering bound in Step~2 and construct this angular set in Step~3. We now show in full how these two facts imply the proposition.

Fix a pair $(x,y)\in\cK$ and an angular set~$I$ with the stated properties, and put $E'\coloneqq E\setminus I$. Since $E\in\cE_{n+1}$, the loss of directions satisfies $\lvert[0,\pi)\setminus E'\rvert\le\delta_{n+1}+64/A_n=\delta_n$, so $E'\in\cE_n$. Start with the marked lines under~$\P_E$, delete those whose angles belong to~$I$, and keep all points on the other lines. The restriction and marking properties described in \cref{sec:setting,sec:lattice-events} give exactly the law~$\P_{E'}$ for this configuration. In particular, the angular density remains~$\mu/\pi$ on~$E'$. Since deletion removes points, each closed crossing present before deletion remains a closed crossing afterwards. Thus, this coupling bounds the probability of the original pair of crossings by its probability under~$\P_{E'}$.

To obtain independence under~$\P_{E'}$, let $\mathcal M_x$ be the set of line parameters $(\theta,\varsigma)$ with $\theta\in E'$ and $\ell(\theta,\varsigma)\cap W_x\neq\varnothing$, and define~$\mathcal M_y$ in the same way. These measurable sets are disjoint: a line meeting both windows would have its normal angle in~$I$, whereas $E'\cap I=\varnothing$. The restrictions of the marked Poisson process to~$\mathcal M_x$ and~$\mathcal M_y$ are therefore independent. Every point that can affect~$\cB(x,L)$ lies on a line from~$\mathcal M_x$, and the points on that line are included in the corresponding restriction; the same assertion holds for~$y$. Hence, the two crossing events are independent under~$\P_{E'}$. Both marginal laws come from the stationary model with angular set~$E'$, so translation invariance and $E'\in\cE_n$ give
\begin{align}\label{eq:recursion-probability-reduction}
  \P_E\bigl(\cB(x,L)\cap\cB(y,L)\bigr)&\le\P_{E'}\bigl(\cB(x,L)\cap\cB(y,L)\bigr)=\P_{E'}(\cB(x,L))\,\P_{E'}(\cB(y,L))\le q_n^2,\\
  \P_E(\cB(0,R))&\le\sum_{(x,y)\in\cK}\P_E\bigl(\cB(x,L)\cap\cB(y,L)\bigr)\le2401A_n^4q_n^2\,.\notag
\end{align}
The second line uses \eqref{eq:recursion-geometric-cover} and a union bound. The first line is proved separately for each deterministic pair, so each pair may use its own angular set~$I$ and hence its own law~$\P_{E'}$. The same supremum~$q_n$ bounds every such law. In particular, the angular losses are not added over the pairs in~$\cK$, and no conditioning on a randomly selected pair is involved. Taking the supremum over $E\in\cE_{n+1}$ gives $q_{n+1}\le2401A_n^4q_n^2$. It remains to verify the two geometric facts used in this deduction.

\emph{Step 2: Two separated crossings.} On~$\cB(0,R)$, choose a finite closed star path from a site of~$Q_R$ to~$\partial Q_{2R}$, contained in~$Q_{2R}$. Because $R$ and the site coordinates are integer multiples of~$h$, a star step changes each coordinate by at most~$h$ and cannot jump across a lattice boundary without hitting it. The path therefore has a vertex $z_{\mathrm{in}}\in\partial Q_R$ followed by a vertex $z_{\mathrm{out}}\in\partial Q_{2R}$. Restrict attention to the segment of the path between these two vertices. Their maximum-norm distance is at least~$R$: in a coordinate where $z_{\mathrm{out}}$ has absolute value~$2R$, the corresponding coordinate of~$z_{\mathrm{in}}$ has absolute value at most~$R$.

Round each coordinate of $z_{\mathrm{in}}$ and~$z_{\mathrm{out}}$ to a nearest multiple of~$L$, using a fixed convention for ties, to obtain $x,y\in L\Z^2$ with $\lVert x-z_{\mathrm{in}}\rVert_\infty,\lVert y-z_{\mathrm{out}}\rVert_\infty\le L/2$. Since $L\in h\N$, these centres are also sites of~$h\Z^2$. They lie in~$Q_{3R}$, and $\lVert x-y\rVert_\infty\ge R-L=(A_n-1)L$, so $(x,y)\in\cK$. The point~$z_{\mathrm{in}}$ lies in~$Q_L(x)$, whereas $\lVert z_{\mathrm{out}}-x\rVert_\infty\ge R-L/2>2L$. Truncating the path at its first visit to~$\partial Q_{2L}(x)$ gives a closed crossing in~$\cB(x,L)$. Applying the same argument to the reverse path starting at~$z_{\mathrm{out}}$ gives a crossing in~$\cB(y,L)$. In both cases the exact boundary is reached because its coordinates are multiples of~$h$.

This proves the inclusion in \eqref{eq:recursion-geometric-cover}. Since $A_n$ is an integer, there are $(6A_n+1)^2\le49A_n^2$ possible centres in $L\Z^2\cap Q_{3R}$, and hence $\#\cK\le(49A_n^2)^2=2401A_n^4$. Both parts of the covering and counting bound are now established.

\emph{Step 3: The deleted directions.} Fix $(x,y)\in\cK$. We choose $I\coloneqq\{\theta\in[0,\pi)\colon\lvert(x-y)\cdot n_\theta\rvert\le6\sqrt2L\}$. This set is measurable and depends only on the fixed centres and scale. To check that it contains every direction shared by the two windows, suppose $\ell(\theta,\varsigma)$ meets~$W_x$ at~$w$ and~$W_y$ at~$w'$. Since $w\cdot n_\theta=w'\cdot n_\theta=\varsigma$, we have $\lvert(x-y)\cdot n_\theta\rvert\le\lVert x-w\rVert_2+\lVert w'-y\rVert_2\le6\sqrt2L$. Thus, the normal angle of any line meeting both windows belongs to~$I$. The definition includes the endpoint angles, so lines at equality are removed as well.

It remains to check that the angular set is small enough. Write $x-y=\lVert x-y\rVert_2(\cos\varphi,\sin\varphi)$ for some angle~$\varphi$. The inequality defining~$I$ is $\lvert\cos(\theta-\varphi)\rvert\le6\sqrt2L/\lVert x-y\rVert_2$. Since $\lVert x-y\rVert_2\ge(A_n-1)L$ and $A_n\ge A>100$, its right-hand side is less than~$1/2$. Over an interval of length~$\pi$, this condition selects an angular interval, possibly split at~$0$, of total length $2\arcsin(6\sqrt2L/\lVert x-y\rVert_2)$. Using $\arcsin t\le2t$ for $0\le t\le1/2$, we obtain
\begin{equation}\label{eq:recursion-angular-bound}
  \lvert I\rvert=2\arcsin(6\sqrt2L/\lVert x-y\rVert_2)\le\frac{24\sqrt2L}{\lVert x-y\rVert_2}\le\frac{24\sqrt2}{A_n-1}\le\frac{64}{A_n}\,.
\end{equation}
The last inequality holds for $A_n\ge3$. This verifies the second geometric fact and completes the reduction in Step~1, proving the proposition.
\end{proof}

\subsection{Proof of \texorpdfstring{\cref{prop:initial}}{the initial estimate}: the initial estimate}
\label{sec:initial}

We construct an event $\cH$ which excludes a closed crossing. The event requires four lines forming a polygon around the inner square and sufficiently dense points on those lines. The two sources of failure are an empty line family and an empty interval of a chosen line.

Fix an angular set $E$ and a scale $L$ satisfying the hypotheses of \cref{prop:initial}. Put $c_1\coloneqq1/100$, $I_+\coloneqq[1.4L,1.5L]$ and $I_-\coloneqq[-1.5L,-1.4L]$. For $j\in\{1,2\}$, write $\ell_j(\iota,\upsilon)$ for the line with equation $w_j=\iota+\upsilon w_{3-j}$, and let $\mathfrak L_E$ be the set of lines with normal angles in~$E$. The four families provide candidates for the top, bottom, right and left sides of the polygon, respectively:
\begin{equation*}
  \begin{aligned}
    \cF_{\uparrow}&\coloneqq\mathfrak L_E\cap\{\ell_2(\iota,\upsilon)\colon \iota\in I_+,\ \lvert\upsilon\rvert\le c_1\},\\
    \cF_{\downarrow}&\coloneqq\mathfrak L_E\cap\{\ell_2(\iota,\upsilon)\colon \iota\in I_-,\ \lvert\upsilon\rvert\le c_1\},\\
    \cF_{\rightarrow}&\coloneqq\mathfrak L_E\cap\{\ell_1(\iota,\upsilon)\colon \iota\in I_+,\ \lvert\upsilon\rvert\le c_1\},\\
    \cF_{\leftarrow}&\coloneqq\mathfrak L_E\cap\{\ell_1(\iota,\upsilon)\colon \iota\in I_-,\ \lvert\upsilon\rvert\le c_1\}.
  \end{aligned}
\end{equation*}
The intercept ranges and slope bound allow us to fit the polygon between $Q_{1.3L}$ and $Q_{1.6L}$ by checking the two coordinates separately. We can select its four sides when each family contains at least one line of the process, that is, on the event
\begin{equation*}
  \cA\coloneqq\bigcap_{i\in\{\uparrow,\downarrow,\rightarrow,\leftarrow\}}
  \{\cL\cap\cF_i\neq\varnothing\}\,.
\end{equation*}
On~$\cA$, choose from each family the line with the smallest value of~$\lvert\upsilon\rvert$, breaking ties first by~$\upsilon$ and then by~$\iota$, and denote its coefficients by $(\iota_i,\upsilon_i)$ for $i\in\{\uparrow,\downarrow,\rightarrow,\leftarrow\}$. This choice uses only the line environment; any other measurable selection rule would serve as well. Define $\Pi$ as the intersection of the four inward half-planes, so that a point $w=(w_1,w_2)$ belongs to $\Pi$ exactly when
\begin{equation}\label{eq:polygon-definition}
  \begin{aligned}
    w_2\le \iota_{\uparrow}+\upsilon_{\uparrow}w_1,\  w_2\ge \iota_{\downarrow}+\upsilon_{\downarrow}w_1,\  w_1\le \iota_{\rightarrow}+\upsilon_{\rightarrow}w_2,\ w_1\ge \iota_{\leftarrow}+\upsilon_{\leftarrow}w_2\,.
  \end{aligned}
\end{equation}
Write $\Gamma\coloneqq\partial \Pi$. Each selected line passes through the interior of $Q_{2L}$ and therefore has a chord of positive length~$Z_i$ in this square. Divide this chord into $\lceil16Z_i/r\rceil$ equal arclength intervals, using half-open intervals with the final endpoint included in the last interval. Orient the chord from its lexicographically smaller endpoint to fix the partition convention. The event requiring points along all four chords is
\begin{equation}\label{eq:successful-polygon}
  \cH\coloneqq\cA\cap\Bigg\{
    \begin{gathered}
      \text{every interval in the four chosen partitions contains}\\
      \text{a point of the Poisson process on its selected line}
    \end{gathered}
  \Bigg\}\,.
\end{equation}
The partitions in \eqref{eq:successful-polygon} are defined on~$\cA$, and $\cH$ is declared false on~$\cA^\c$. \cref{fig:polygon} shows the construction.
On $\cH$, the polygon prevents a closed star crossing. We verify this inclusion before estimating $\P_E(\cH^\c)$.

\begin{figure}[ht]
  \centering
  \input{figures/fig_polygon}
  \caption{The construction in the proof of \cref{prop:initial} for $L=r=1$ and $h=1/8$. One line is selected from each of the families $\cF_{\uparrow},\cF_{\downarrow},\cF_{\rightarrow},\cF_{\leftarrow}$; thin lines are their chords in~$Q_{2L}$ and the thick teal curve is the boundary~$\Gamma$ of the polygon~$\Pi$. The two dotted squares are $Q_{1.3L}$ and $Q_{1.6L}$. The smaller lies in the interior of $\Pi$, and the larger contains $\Pi$. The dashed square is~$Q_L$. Dots show one point in each interval of the partition of the chords, as on the event~$\cH$, at sampled positions. Shaded tiles meet the polygon; their centres are open on $\cH$. A closed star path from~$Q_L$ to~$\partial Q_{2L}$ would have to cross this polygon. Schematic: the slopes are enlarged from at most $c_1=1/100$ to at most~$1/20$, which preserves both inclusions.}
  \label{fig:polygon}
\end{figure}

\begin{proof}[Proof of \cref{prop:initial}]
On $\cA$, we first check that the polygon lies strictly between the inner and outer squares. Indeed, if $\lvert w_1\rvert,\lvert w_2\rvert\le1.3L$, then $w_2-\upsilon_{\uparrow}w_1\le1.3L(1+c_1)=1.313L<1.4L\le \iota_{\uparrow}$ and $w_2-\upsilon_{\downarrow}w_1\ge-1.313L>-1.4L\ge \iota_{\downarrow}$. Interchanging the coordinates verifies the other two inequalities in \eqref{eq:polygon-definition}, so $Q_{1.3L}\subseteq\interior \Pi$. Conversely, those inequalities give $\lvert w_2\rvert\le1.5L+c_1\lvert w_1\rvert$ and $\lvert w_1\rvert\le1.5L+c_1\lvert w_2\rvert$ for $w\in \Pi$. Taking the larger coordinate yields $\Pi\subseteq Q_{1.5L/(1-c_1)}\subseteq Q_{1.6L}$. Thus, $\Pi$ is a bounded convex polygon with nonempty interior, and its boundary~$\Gamma$ is contained in the four chords partitioned in \eqref{eq:successful-polygon}. Each partition interval has length $Z_i/\lceil16Z_i/r\rceil\le r/16$. Since every interval contains a point on~$\cH$, every point of~$\Gamma$ is within Euclidean distance at most~$r/16$ of a Cox point.
This proximity prevents a closed star path from crossing the polygon. Suppose such a path in~$Q_{2L}$ starts in~$Q_L$ and ends on~$\partial Q_{2L}$, and interpolate its edges by straight line segments. The initial point belongs to~$\interior \Pi$ and the terminal point lies outside~$\Pi$, so the interpolated path meets~$\Gamma$. At an intersection point~$w$, an endpoint~$z$ of the intersecting edge satisfies $\lVert z-w\rVert_2\le\sqrt2h$. On~$\cH$ there is a Cox point~$p$ with $\lVert p-w\rVert_2\le r/16$, and therefore $\lVert p-z\rVert_2\le r/16+\sqrt2h<r/2$. This makes~$z$ open, a contradiction. If the intersection is at a lattice vertex, use that vertex as~$z$. Hence, $\cH\subseteq\cB(0,L)^\c$.

It therefore suffices to estimate the probability that the polygon construction fails. Put $c_0\coloneqq(2\arctan c_1-10^{-3})/(10\pi\sqrt{1+c_1^2})>0$ and $C_5\coloneqq324$. We will prove
\begin{equation}\label{eq:initial-reduction}
  \P_E(\cH^\c)\le4\e^{-c_0\mu L}+C_5(1+L/r)\e^{-\lambda r/32}\,.
\end{equation}
With $c\coloneqq\min(c_0,1/32)$ and $C_0\coloneqq\max(4,C_5)$, this gives the bound in \cref{prop:initial}, uniformly in $E,L,\mu,\lambda,r$. The two terms in \eqref{eq:initial-reduction} correspond to an empty line family and an empty interval on a selected line.

We first bound the probability that at least one of the four families contains no line of the process. For a horizontal line $w_2=\iota+\upsilon w_1$, a unit normal is $(-\upsilon,1)/\sqrt{1+\upsilon^2}$. Its normal-angle interval has length $2\arctan c_1$ around~$\pi/2$, and at a fixed angle an intercept interval of length $L/10$ gives a displacement interval of length $L/(10\sqrt{1+\upsilon^2})$. For a vertical line $w_1=\iota+\upsilon w_2$, the normal $(1,-\upsilon)/\sqrt{1+\upsilon^2}$ gives the same displacement length. If this normal angle is outside $[0,\pi)$, changing the signs of both the normal and displacement preserves that length. The vertical angular interval is understood modulo~$\pi$ and also has measure $2\arctan c_1$.

Write $J$ for either normal-angle interval. Since $\lvert[0,\pi)\setminus E\rvert\le10^{-3}$, the measure of $J\cap E$ is at least $2\arctan c_1-10^{-3}>0$. Thus, for each $i\in\{\uparrow,\downarrow,\rightarrow,\leftarrow\}$, integration over the allowed displacements and then over~$J\cap E$ gives
\begin{equation}\label{eq:initial-line-counts}
  \begin{aligned}
    \nu_\mu(\cF_i)\ge\frac\mu\pi\int_{J\cap E}\frac{L}{10\sqrt{1+c_1^2}}\dd\theta\ge c_0\mu L\quad\text{and}\quad    \P_E(\cA^\c)\le4\e^{-c_0\mu L}\,.
  \end{aligned}
\end{equation}
The bound on $\P_E(\cA^\c)$ follows from the Poisson void probabilities and a union bound. The four families have finite intensity and are disjoint: the horizontal and vertical angular intervals do not overlap, and the positive and negative intercept ranges within either orientation are disjoint. Their realised counts are therefore finite almost surely, and the selection by angle and displacement is measurable. Since the selection does not depend on the point processes, conditional on the line environment the four selected lines carry independent Poisson processes of intensity~$\lambda$ per unit length.

We next bound the probability of a point gap in one of the chosen intervals. For a selected horizontal line and $\lvert w_1\rvert\le2L$, its second coordinate has absolute value at most $1.5L+2c_1 L<2L$. Hence, its chord in~$Q_{2L}$ joins the two vertical sides and has length $4L\sqrt{1+\upsilon_i^2}\in[4L,5L]$. The same calculation applies to a selected vertical line after interchanging the coordinates. It follows that $16Z_i/r\ge64$, so $16Z_i/r\le\lceil16Z_i/r\rceil\le32Z_i/r$. Every interval has length between $r/32$ and $r/16$, and the four partitions contain at most $320L/r+4\le C_5(1+L/r)$ intervals in total.

On $\cA$, condition on the lines. Each chosen interval contains no point of the process on its selected line with probability at most $\exp(-\lambda r/32)$. By a union bound, the conditional probability that at least one such interval is empty is at most $C_5(1+L/r)\exp(-\lambda r/32)$. Averaging this bound and adding \eqref{eq:initial-line-counts} proves the probability estimate in \eqref{eq:initial-reduction}. The inclusion $\cB(0,L)\subseteq\cH^\c$ proves the proposition.
\end{proof}

\section{Proofs of \texorpdfstring{\cref{sub:thm:main} and \cref{cor:dense-planar}}{the subcritical theorem and the bounds on the critical intensity}}
\label{sec:subcritical}
The two-sided bounds follow from the supercritical estimate, the dense-line limit, and a lower bound for sparse lines. We state this last bound and derive the corollary before proving the lattice crossing estimate that it uses. The same lattice estimate will give the subcritical phase at any fixed line intensity.

\begin{lemma}[Lower bound for sparse lines]
\label[lemma]{sub:lem:sparse}
There are universal constants $c_*,\rho_*>0$, with $\rho_*<1$, such that
\begin{equation}\label{sub:eq:sparse}
  \lambda_c(1,\rho)\ge\frac{c_*}{\rho}\log(1/\rho)
  \qquad(0<\rho\le\rho_*).
\end{equation}
\end{lemma}

We prove \cref{sub:lem:sparse} in \cref{sub:sec:sparse}.

\begin{proof}[Proof of \cref{cor:dense-planar}]
Write $\bar\mu\coloneqq\mu r$ and $\psi(m)\coloneqq[1+\logp(1/m)]/\max\{1,m\}$ for $m>0$, so that $\psi(m)=1/m$ for $m\ge1$ and $\psi(m)=1+\log(1/m)$ for $m<1$. By the scaling relation $\lambda_c(\mu,r)=r^{-1}\lambda_c(\bar\mu,1)$, it suffices to find universal constants $0<c_{\rm d}<C_{\rm d}<\infty$ such that
\begin{equation}\label{eq:two-sided-unit}
  c_{\rm d}\,\psi(\bar\mu)\le\lambda_c(\bar\mu,1)\le C_{\rm d}\,\psi(\bar\mu)
  \qquad(\bar\mu>0).
\end{equation}
We treat dense, intermediate and sparse lines separately. Let $c_*$ and $\rho_*<1$ be the constants in \eqref{sub:eq:sparse}, and let $C$ be the constant of \cref{thm:main}.

\emph{Dense lines.} At unit radius, \cref{thm:dense-limit} states that $\bar\mu\lambda_c(\bar\mu,1)\to\lambda_{\rm PB}$ as $\bar\mu\to\infty$, and $0<\lambda_{\rm PB}<\infty$ by~\cite[Theorem~1.2]{ATT18}. Hence, there exists a universal $M_0>1$ such that
\[
  \frac{\lambda_{\rm PB}}{2\bar\mu}\le\lambda_c(\bar\mu,1)
  \le\frac{2\lambda_{\rm PB}}{\bar\mu}\qquad(\bar\mu\ge M_0).
\]
Since $\psi(\bar\mu)=1/\bar\mu$ in this range, this is \eqref{eq:two-sided-unit} for $\bar\mu\ge M_0$, with the constants $\lambda_{\rm PB}/2$ and $2\lambda_{\rm PB}$.

\emph{Intermediate lines.} Recall from \cref{sec:setting} that the critical intensity is non-increasing in the line intensity. For $\rho_*\le\bar\mu\le M_0$, this monotonicity, the lower bound for dense lines at $M_0$, and \cref{thm:main} at line intensity~$\rho_*$ give
\[
  \frac{\lambda_{\rm PB}}{2M_0}\le\lambda_c(M_0,1)\le\lambda_c(\bar\mu,1)
  \le\lambda_c(\rho_*,1)\le C\bigl[1+\log(1/\rho_*)\bigr].
\]
In this range, $1/M_0\le\psi(\bar\mu)\le1+\log(1/\rho_*)$. Therefore, \eqref{eq:two-sided-unit} holds for $\rho_*\le\bar\mu\le M_0$ with the constants $\lambda_{\rm PB}/(2M_0[1+\log(1/\rho_*)])$ and $CM_0[1+\log(1/\rho_*)]$.

\emph{Sparse lines.} Let $0<\bar\mu<\rho_*$, so that $\psi(\bar\mu)=1+\log(1/\bar\mu)$. The upper bound in \eqref{eq:two-sided-unit} holds with the constant~$C$ by \cref{thm:main} at unit radius. For the lower bound, we rescale space by $x\mapsto\bar\mu x$. This turns line intensity~$\bar\mu$ and unit radius into line intensity one and radius~$\bar\mu$, and divides the point intensity along the lines by~$\bar\mu$. Together with \eqref{sub:eq:sparse}, we obtain
\[
  \lambda_c(\bar\mu,1)=\bar\mu\lambda_c(1,\bar\mu)
       \ge c_*\log(1/\bar\mu)
       \ge\frac{c_*\log(1/\rho_*)}{1+\log(1/\rho_*)}\bigl[1+\log(1/\bar\mu)\bigr].
\]
The last step uses that $x\mapsto x/(1+x)$ is increasing and $\log(1/\bar\mu)\ge\log(1/\rho_*)>0$.

Taking the smallest of the three lower constants and the largest of the three upper constants proves \eqref{eq:two-sided-unit}, and the scaling relation gives the corollary.
\end{proof}

\subsection{Lattice crossing estimates and proof of the subcritical theorem}
\label{sub:sec:setting}
After having explained the proof of \cref{cor:dense-planar} we now proceed with the preparations for the proof of \cref{sub:thm:main}.
We prove \cref{sub:thm:main} by showing that long occupied crossings become unlikely at small point intensity. First, at unit disk radius, we replace chains of points by paths through occupied unit squares. The lattice comparison bounds these paths by paths through sites of two kinds: those near many Poisson lines and those in an independent Bernoulli field of small density. We choose the threshold for the number of lines large enough to start the induction, and then take the point intensity small enough for the comparison to hold.

At each scale, a large crossing forces smaller crossings near successive circles. This is the geometric step in Gou\'er\'e's subcritical argument for the Poisson--Boolean model~\cite[Lemma~3.3]{Gou08}, where the smaller crossing events are independent after a restriction on the disk radii. In our model, distant regions can depend on the same line even at unit disk radius.
In the Manhattan model, this dependence is handled in~\cite[Propositions~3.3--3.5]{JJV23} by a lattice comparison and circuits in a dual randomly stretched lattice. Here the lines have arbitrary directions, and we estimate the joint probability of the smaller crossings directly.

\begin{figure}[!htbp]
  \centering
  \begin{minipage}[c]{0.42\linewidth}
    \centering
    \input{figures/fig_crossing_disks}\par
    (a)
  \end{minipage}\hfill
  \begin{minipage}[c]{0.54\linewidth}
    \centering
    \resizebox{\linewidth}{!}{\input{figures/fig_shared_line}}\par
    (b)
  \end{minipage}
  \caption{The smaller crossing disks and the lines they share. (a)~The dashed path crosses from inside the circle of radius $M\alpha$ to outside the circle of radius $8M\alpha$. The path gives a smaller crossing near a centre $x_i$ on each circle. The disk $\mathcal R_i$ about $x_i$ contains the sites used to determine the smaller crossing. Five circles are shown; the proof uses $a=25$. (b)~Among the three disks shown, $\ell_1$ meets all three and $\ell_2$ meets only the first two. Thus, $\cS=\{\ell_1,\ell_2\}$ and $N_{\cS}=2$. Each grey line meets only one disk.}
  \label{fig:shared-line}
\end{figure}
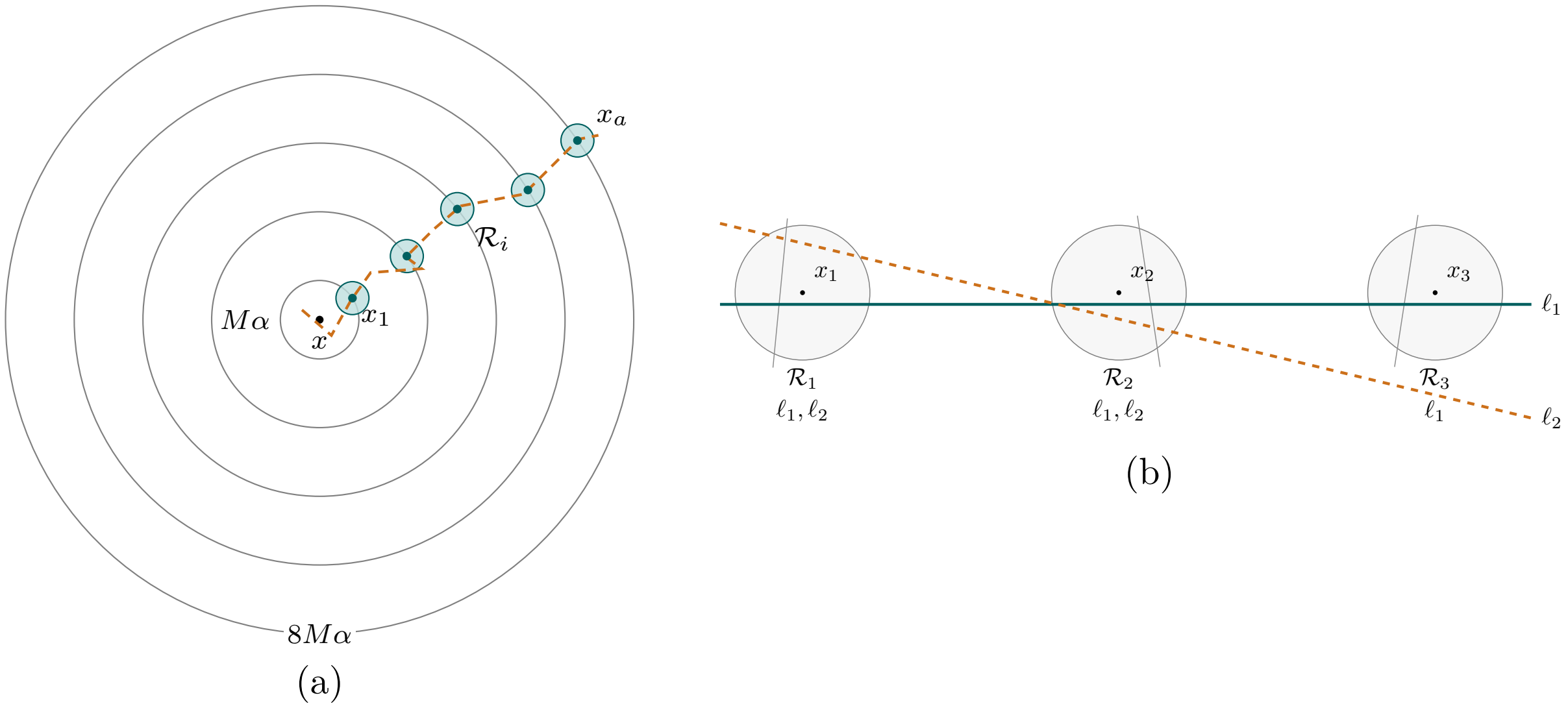

Write $\alpha$ for the smaller scale and $M\alpha$ for the larger scale. On each circle we choose a centre $x_i$ near the crossing path and let $\mathcal R_i$ be the disk of radius $9\alpha$ centred at $x_i$; see \cref{fig:shared-line}(a). Once the centres are fixed, let $\cS$ be the set of Poisson lines meeting at least two of these disks. Write $N_{\cS}=\#\cS$. Given $\cS$, the lines meeting only $\mathcal R_i$ are independent of those meeting only $\mathcal R_l$ for $i\ne l$. The shared lines stay in place. In each disk they meet, we treat them as prescribed lines, as illustrated in \cref{fig:shared-line}(b). 

The induction estimates the crossing probability at scale $\alpha$ even when some lines have been prescribed. One further prescribed line increases the upper bound by a factor of at most $\alpha^{0.11}$. A shared line can meet all $a=25$ disks, so the factor for $N_{\cS}$ such lines is at most $\alpha^{2.75N_{\cS}}$. The centres of the disks are separated by at least a constant times $\alpha^5$. A line hitting two of them must lie in a short interval of directions, as in the geometric comparison for Poisson cylinders in Tykesson and Windisch~\cite[Lemma~3.1]{TW12}. Consequently, $N_{\cS}$ is Poisson with mean at most a constant times $\mu\alpha^{-3}$.

After estimating the probability for a fixed tuple, we sum over the positions of the smaller disks. Here the geometry of the circles matters: a prescribed line can be nearly tangent to at most one of them.

Throughout the crossing estimates we take $r=1$. For $r=1$, a \emph{chain} is a finite sequence of points of~$X_\lambda$ with consecutive points at distance less than~$2$. The centres of the disks of a connected component of~$\Xi_\lambda$ are pairwise joined by chains, since two open unit disks overlap exactly when their centres are at distance less than~$2$. We use the event $\mathcal J(x,\alpha)$ defined before \cref{thm:unique-decay}.
We use the unit-square lattice to compare chains with paths through sites near many Poisson lines or in an independent Bernoulli field. The comparison converts a small point intensity into a high threshold on the number of nearby lines. The multiscale bound must also allow prescribed additional lines, because a line shared by several regions can appear as an additional line in the estimate for an individual region.

Counts in the lattice comparison always use distance one, measured in units of the Boolean disk radius. For a site $z\in\Z^2$ and a finite set~$\Delta$ of prescribed lines, put
\begin{equation*}
  N_1^{\Delta}(z)\coloneqq\#\{\ell\in\cL\colon\dist(z,\ell)\le 1\}+\#\{\ell\in\Delta\colon\dist(z,\ell)\le 1\}\,,
\end{equation*}
and $N_1\coloneqq N_1^\varnothing$. For each $z$, $N_1(z)$ is Poisson with mean $2\mu$.
To couple the Bernoulli field to the occupied squares, let $\mathcal Q(z)\coloneqq z+[-1/2,1/2)^2$ for $z\in\Z^2$. Given~$\cL$, the point counts in these disjoint squares are independent. The conditional probability that $\mathcal Q(z)$ is occupied is $\Psi_z\coloneqq 1-\exp(-\lambda\Lambda(\mathcal Q(z)))$. Every line meeting the square is within distance one of~$z$ and contributes length at most~$\sqrt2$, so $\Psi_z\le\sqrt2\,\lambda N_1(z)$.
Let $(U'_z)_{z\in\Z^2}$ be independent uniform variables on $(0,1)$, independent of $(\cL,X_\lambda)$. Define
\begin{equation*}
  U_z\coloneqq
  \begin{cases}
    \Psi_z U'_z, & X_\lambda\cap\mathcal Q(z)\ne\varnothing,\\
    \Psi_z+(1-\Psi_z)U'_z, & X_\lambda\cap\mathcal Q(z)=\varnothing,
  \end{cases}
  \qquad \omega\coloneqq\{z\in\Z^2\colon U_z\le 1/48\}\,.
\end{equation*}
We claim that $\omega$ is an independent Bernoulli field of density $1/48$ and that it is independent of~$\cL$. To see this, we compute the conditional law of $(U_z)_{z\in\Z^2}$ given~$\cL$. Fix $z\in\Z^2$ and $t\in(0,1)$. Given~$\cL$, the square $\mathcal Q(z)$ is occupied with probability~$\Psi_z$, and then $U_z$ is uniform on $(0,\Psi_z)$. Otherwise, $U_z$ is uniform on $(\Psi_z,1)$. Hence,
\begin{equation*}
  \P(U_z\le t\,\lvert\,\cL)
  =\min\{t,\Psi_z\}+\max\{t-\Psi_z,0\}
  =t\,,
\end{equation*}
where the two terms are the contributions of the occupied and of the empty square. Thus, given~$\cL$, each $U_z$ is uniform on $(0,1)$. Moreover, $U_z$ is a function of $U'_z$ and of the occupation of $\mathcal Q(z)$. Given~$\cL$, these pairs are independent for different~$z$, because the squares are disjoint and the variables $U'_z$ are independent of each other and of $(\cL,X_\lambda)$. Therefore, the conditional law of $(U_z)_{z\in\Z^2}$ given~$\cL$ is the product of uniform laws on $(0,1)$. This conditional law does not depend on~$\cL$, although the variables $\Psi_z$ do. Consequently, $(U_z)_{z\in\Z^2}$ is independent of~$\cL$ and is a family of independent uniform variables, which proves the claim. The field~$\omega$ is not independent of~$X_\lambda$; this dependence is what the coupling uses.
On an occupied square, $U_z\le\Psi_z$. If $N_1(z)<j$ for an integer $j\ge1$, then $\Psi_z\le\sqrt2\,\lambda(j-1)$. Hence, whenever $\sqrt2\,\lambda(j-1)\le 1/48$,
\begin{equation*}
  \{z\in\Z^2\colon X_\lambda\cap\mathcal Q(z)\ne\varnothing\}
  \subseteq \{z\in\Z^2\colon N_1(z)\ge j\}\cup\omega\,.
\end{equation*}

A \emph{path} is a finite sequence of sites with consecutive sites at sup-distance at most~$2$; a step has Euclidean length at most $2\sqrt2<3$. We use these paths to define crossings and then take the supremum over the centre and the prescribed lines.

\begin{definition}[Crossing events]
\label[definition]{sub:def:G}
For $x\in\R^2$, $\alpha\ge5$, $j\in\Z$, and a finite set~$\Delta$ of lines, $\cC_j^{\Delta}(x,\alpha)$ is the event that there is a path $z_1,\dots,z_m$ of sites in $\{z\colon N_1^\Delta(z)\ge j\}\cup\omega$ with $\lvert z_1-x\rvert\le\alpha$, $\lvert z_m-x\rvert>8\alpha$ and $\lvert z_i-x\rvert\le8\alpha$ for $i<m$.
\end{definition}

For a nonnegative integer~$s$, write
\begin{equation*}
  F_j(s;\alpha)\coloneqq\sup_{x\in\R^2}\ \sup_{\lvert\Delta\rvert\le s}\P\bigl(\cC_j^{\Delta}(x,\alpha)\bigr)\,.
\end{equation*}
For fixed $\omega$, the events are increasing in $\Delta$ and $\cL$, and decreasing in $j$; $F_j(s;\alpha)$ is non-decreasing in $s$. All sites of a path as above lie in $\mathcal V(x,\alpha)\coloneqq\{z\colon\lvert z-x\rvert\le8\alpha+3\}$, and a line within distance one of such a site meets $\bar B(x,9\alpha)$ because $8\alpha+4\le9\alpha$. Hence, $\cC_j^{\Delta}(x,\alpha)$ is determined by $(U_z)_{z\in \mathcal V(x,\alpha)}$ and by the lines of $\cL\cup\Delta$ meeting $\bar B(x,9\alpha)$. Since $N_1^\Delta\le N_1+\lvert\Delta\rvert$,
\begin{equation}
\label{sub:eq:trivial}
  F_j(s;\alpha)\le F_{j-s}(0;\alpha)\,.
\end{equation}
The multiscale estimate bounds the probability of a lattice crossing uniformly over the prescribed lines. Put $\gamma_0\coloneqq7$, $\sigma\coloneqq0.005$, $k_c\coloneqq1378$, and define the exponent for a nonnegative integer~$k$ by
\begin{equation}
\label{sub:eq:gamma}
  \gamma(k)\coloneqq\gamma_0-\sigma k\quad(0\le k\le k_c),\qquad\gamma(k)\coloneqq0\quad(k>k_c)\,.
\end{equation}
The exponent decreases as more prescribed lines are allowed. When $k>k_c$, the bound is one. For any initial scale $\alpha_0\ge40$, put $\alpha_n\coloneqq\alpha_0^{5^n}$ for each nonnegative integer~$n$.

\begin{proposition}[Multiscale bound for lattice crossings]
\label[proposition]{sub:thm:induction}
Consider the model with unit disk radius, $r=1$. For every line intensity $\mu>0$ there are an integer $j\ge2$ and an initial scale $\alpha_0\ge40$ such that, for all nonnegative integers $n$ and $s$,
\begin{equation}
\label{sub:eq:hyp}
  F_j(s;\alpha_n)\le\alpha_n^{-\gamma(s)}\,.
\end{equation}
\end{proposition}

For \cref{sub:thm:main} we use this estimate with $s=0$.

\begin{proof}[Proof of \cref{sub:thm:main}]
First take $r=1$. Choose $j$ and $\alpha_0$ as in \cref{sub:thm:induction} and put $\lambda_0(\mu)\coloneqq1/(70(j-1))$. Then $\lambda\le\lambda_0(\mu)$ implies $\sqrt2\,\lambda(j-1)\le\sqrt2/70<1/48$. Thus, the centre of every occupied square lies in $\{N_1\ge j\}\cup\omega$.

Fix $x\in\R^2$ and $n\ge0$, and write $\alpha=\alpha_n$. On $\mathcal J(x,\alpha)$, choose a chain $p_1,\dots,p_m$ from $\bar B(x,\alpha-1)$ to the complement of $\bar B(x,8\alpha+1)$. Let $z_i$ be the centre of the square containing $p_i$. Since $\lVert p_i-z_i\rVert_\infty\le1/2$ and $\lvert p_{i+1}-p_i\rvert<2$, consecutive centres have integer sup-distance less than~$3$, hence at most~$2$. Also, $\lvert p_i-z_i\rvert\le\sqrt2/2<1$, so $\lvert z_1-x\rvert\le\alpha$ and $\lvert z_m-x\rvert>8\alpha$. Stopping at the first centre outside $\bar B(x,8\alpha)$ gives a path in $\{N_1\ge j\}\cup\omega$ realising $\cC_j^\varnothing(x,\alpha)$. Taking probabilities and applying \eqref{sub:eq:hyp} with $s=0$ gives
\begin{equation}
\label{sub:eq:chain-crossing-bound}
  \P(\mathcal J(x,\alpha_n))
  \le \P(\cC_j^\varnothing(x,\alpha_n))
  \le F_j(0;\alpha_n)
  \le\alpha_n^{-7}\,.
\end{equation}
An unbounded component of~$\Xi_\lambda$ meeting $\bar B(0,k)$ forces $\mathcal J(0,\alpha_n)$ for every $n$ with $\alpha_n\ge k+2$. Since $\alpha_n\to\infty$, this has probability zero by \eqref{sub:eq:chain-crossing-bound}. Taking the union over positive integers~$k$ shows that all components are bounded almost surely. For general $r>0$, the map $x\mapsto x/r$ transforms $(\mu,\lambda,r)$ into $(\mu r,\lambda r,1)$. Hence, all components are bounded almost surely when $\lambda\le\lambda_0(\mu r)/r$, giving $\lambda_c(\mu,r)\ge\lambda_0(\mu r)/r>0$.
\end{proof}

\subsection{Proof of \texorpdfstring{\cref{sub:thm:induction}}{the multiscale bound}: lattice crossings}
\label{sub:sec:induction}

We choose the line-count threshold at the initial scale and keep it fixed. For the induction step, we bound the joint crossing probability for a fixed choice of smaller disks by conditioning on all shared lines. The remaining sum over the centres depends only on the prescribed lines at the larger scale.
For the geometry and induction, set
\begin{equation}
\label{sub:eq:param}
  \kappa\coloneqq4,\qquad a\coloneqq25,\qquad\gamma_*\coloneqq0.11,
  \qquad\xi\coloneqq0.1\,.
\end{equation}
Each induction step uses $a$ smaller crossings and the scale ratio $M=\alpha^\kappa$. Appendix~\ref{app:subcritical-parameters} explains these choices and lists the parameters.
Write $M_n=\alpha_n^\kappa$ and $D_n=7M_n\alpha_n/(a-1)$, so that $\alpha_{n+1}=M_n\alpha_n$. Put
$C_a=324\binom a2(a-1)/7$ and $\bar C_a=[3(104+163\sqrt a\,k_c)]^a$.
The constants bound the mean number of shared lines and the number of choices of centres, respectively, after the powers of $\alpha_n$ are taken out. Choose $\alpha_0\ge40$ large enough that
\begin{equation}\label{sub:eq:A3}
   C_a\mu\alpha_0^{-1/4}\le1,\qquad \e \bar C_a\alpha_0^{-\xi}\le1\,.
\end{equation}
Both inequalities persist at all larger scales. Also, $M_n\ge40^4$ and hence $D_n\ge36\alpha_n$. This is the only lower bound on the scale ratio that we use.

The next lemma is the joint crossing estimate. It gives the factor by which shared lines increase the product of the induction bounds.

\begin{lemma}[Joint crossings]
\label[lemma]{sub:lem:joint}
Let $\alpha\ge40$ and $j\in\Z$, and let $x_1,\dots,x_a\in\R^2$ be at pairwise distances at least $D=7\alpha^5/(a-1)$. For $1\le i\le a$, let $\Delta_i$ be a deterministic finite set of prescribed lines, and write $\mathcal R_i=\bar B(x_i,9\alpha)$, $s_i=\lvert\Delta_i\rvert$, and $\cC_i=\cC_j^{\Delta_i}(x_i,\alpha)$. If $F_j(k;\alpha)\le\alpha^{-\gamma(k)}$ for every $k\ge0$, then
\begin{equation}\label{sub:eq:joint}
  \P\Bigl(\bigcap_{i=1}^{a}\cC_i\Bigr)
     \le \exp(C_a\mu\alpha^{-1/4})\prod_{i=1}^{a}\alpha^{-\gamma(s_i)}\,.
\end{equation}
\end{lemma}

\begin{proof}[Proof of \cref{sub:lem:joint}]
Let $\cS$ be the set of lines of $\cL$ meeting at least two of the disks $\mathcal R_i$, and let $N_{\cS}=\#\cS$. Given $\cS$, the Poisson processes of lines meeting just disk $i$, for $1\le i\le a$, are independent: they are restrictions to disjoint sets of line parameters, also disjoint from the parameters of shared lines~\cite[Theorem~5.2]{LP17}. The Bernoulli variables that determine the crossings lie in disjoint sets of sites, since $\mathcal V(x_i,\alpha)\subseteq\mathcal R_i$ and $D\ge36\alpha$. Thus, the events $\cC_i$ are conditionally independent given $\cS$.

In disk $i$, include the shared lines that meet it among the prescribed lines. Almost surely, none of these Poisson lines coincides with a line of the fixed finite set $\Delta_i$, since the intensity measure has no atoms. Given $\cS$, the enlarged set of prescribed lines is therefore fixed and has at most $s_i+N_{\cS}$ elements. Complete the process of lines meeting just disk $i$ to a full Poisson line process by adding an independent process on the complementary set of line parameters. Adding lines can only increase the crossing probability. The successive decreases of~$\gamma$ are $\sigma$ before $k_c$, $\gamma_*$ at $k_c$, and zero thereafter. Since $\sigma\le\gamma_*$, telescoping gives $\gamma(s_i)-\gamma(s_i+N_{\cS})\le\gamma_*N_{\cS}$. Therefore,
\[
  \P\Bigl(\bigcap_i\cC_i\,\Big|\,\cS\Bigr)
  \le\prod_i F_j(s_i+N_{\cS};\alpha)
  \le \alpha^{a\gamma_* N_{\cS}}\prod_i\alpha^{-\gamma(s_i)}\,.
\]
It suffices to bound $\E[\alpha^{a\gamma_* N_{\cS}}]$. Since the disks are fixed, $N_{\cS}$ is the Poisson count of a deterministic set of line parameters.
Consider two of the disks with centres $x_i,x_l$ at distance $d\ge D$. A line with unit normal $n_\theta$ can meet both only if $\lvert(x_l-x_i)\cdot n_\theta\rvert\le18\alpha$. The allowed angles in $[0,\pi)$ have total length $2\arcsin(18\alpha/d)\le18\pi\alpha/d$. At each such angle, the displacements of lines meeting the first disk form an interval of length $18\alpha$. Integrating the intensity measure in \eqref{eq:line-intensity} and summing over pairs gives
\begin{equation*}
  \E N_{\cS}\le\binom a2\,\frac{324\mu\alpha^2}{D}=C_a\mu\alpha^{-3}\,,
\end{equation*}
and therefore
\begin{equation*}
   \E[\alpha^{a\gamma_*N_{\cS}}]
        =\exp\bigl\{(\E N_{\cS})(\alpha^{a\gamma_*}-1)\bigr\}
          \le\exp(C_a\mu\alpha^{-1/4})\,,
\end{equation*}
where the last inequality uses $-3+a\gamma_*=-1/4$. Averaging the conditional bound proves \eqref{sub:eq:joint}.
\end{proof}

For the construction, take $M\ge40^4$ and $\alpha\ge40$. Put $\beta_i=1+7(i-1)/(a-1)$ for $1\le i\le a$, so $\beta_1=1$ and $\beta_a=8$. On the circle of radius $M\beta_i$ about the origin, choose a set $K_i$ of equally spaced points with arc spacing in $[0.49,0.5]$. Every point of the circle is within distance $1/4$ of $K_i$, and $\lvert K_i\rvert\le13M\beta_i\le104M$.

Fix $x\in\R^2$. Each tuple $\boldsymbol k=(k_1,\dots,k_a)\in K_1\times\cdots\times K_a$ gives centres $x_i=x+\alpha k_i$ and disks $\mathcal R_i=\bar B(x_i,9\alpha)$. Consecutive radii differ by $D=7M\alpha/(a-1)\ge36\alpha$, so $\lvert x_i-x_{i'}\rvert\ge M\alpha\lvert\beta_i-\beta_{i'}\rvert\ge D$ for $i\ne i'$. For a finite set $\Delta$ of prescribed lines and $k\in\bigcup_i K_i$, let $s(k)$ count the lines of $\Delta$ meeting $\bar B(x+\alpha k,9\alpha)$.

\par\smallskip\noindent
\begin{minipage}{\linewidth}
  \centering
  \input{figures/fig_circle_construction}
  
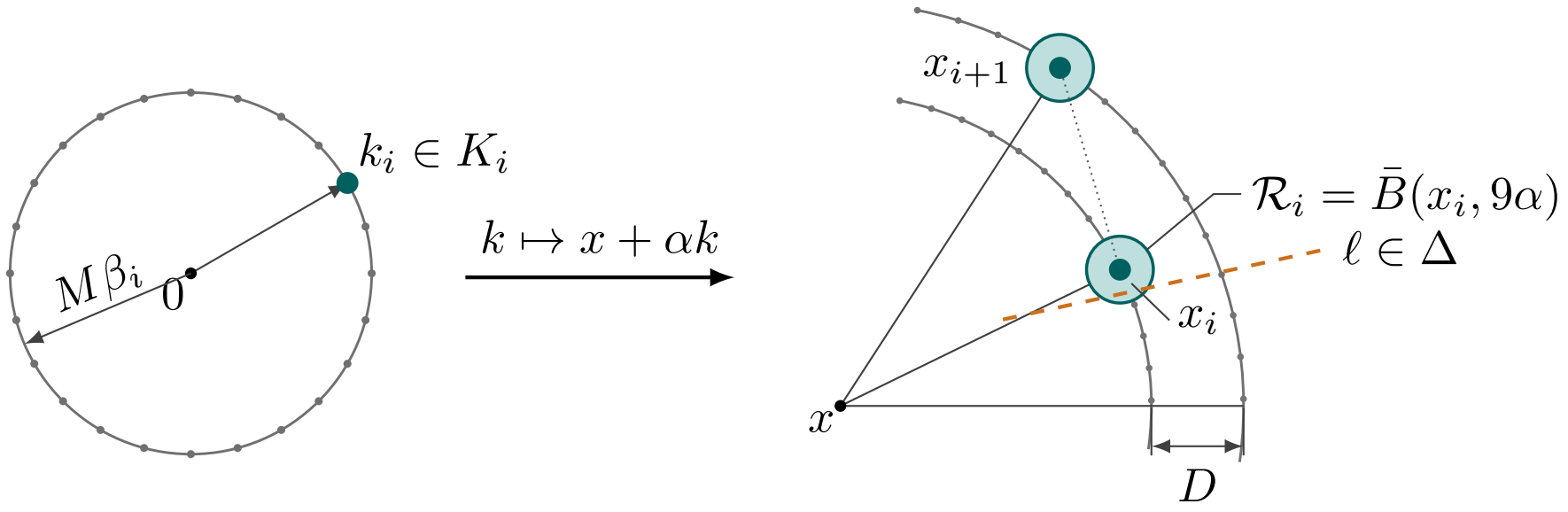
\captionof{figure}{Choosing the crossing disks. Left: choose $k_i\in K_i$. Right: $x_i=x+\alpha k_i$ and $x_{i+1}$ lie on adjacent circles about $x$. Their distance (dotted segment) is at least the radial gap $D$. If $\Delta$ consists of the dashed line, then $s(k_i)=1$ and $s(k_{i+1})=0$. Only some candidate points are shown; the disks are enlarged.}
  \label{fig:circle-construction}
\end{minipage}
\par\bigskip

To pass from one scale to the next, we extract a crossing near each circle and apply \cref{sub:lem:joint} to the resulting tuple. This leaves a sum over the possible centres. We show how a bound on this sum closes the induction before proving the bound.

\begin{proof}[Proof of \cref{sub:thm:induction}]
Choose $\alpha_0$ as in \eqref{sub:eq:A3}. We first choose an integer $j_0\ge1$ so that $F_{j_0}(0;\alpha_0)\le\alpha_0^{-\gamma_0}$. Fix $x\in\R^2$. On $\cC^{\varnothing}_{j_0}(x,\alpha_0)$ either some site of $\mathcal V(x,\alpha_0)$ has $N_1\ge j_0$, or there is a path as in \cref{sub:def:G} in~$\omega$. The set $\mathcal V(x,\alpha_0)$ has at most $\pi(8\alpha_0+4)^2\le300\alpha_0^2$ sites, so the first alternative has probability at most $300\alpha_0^2\,\P(\mathrm{Poi}(2\mu)\ge j_0)\le\alpha_0^{-7}/2$ for $j_0$ large.

In the second alternative the path may be taken self-avoiding; it starts at one of at most $4\alpha_0^2$ sites and has at least $\lceil2.4\alpha_0\rceil$ sites, because it covers a distance of more than $7\alpha_0$ in steps of length at most $2\sqrt2$. There are at most $24^{m-1}$ self-avoiding paths with $m$ sites from a given start, so the probability is at most 
	\[4\alpha_0^2\sum_{m\ge2.4\alpha_0}24^{m-1}48^{-m}\le4\alpha_0^2\,2^{-2.4\alpha_0}\le\alpha_0^{-7}/2\]
	for $\alpha_0\ge40$.

Both estimates are uniform in~$x$. Choosing $j_0$ large enough for the Poisson tail bound gives $F_{j_0}(0;\alpha_0)\le\alpha_0^{-\gamma_0}$. Set $j=j_0+k_c$. For $0\le s\le k_c$, \eqref{sub:eq:trivial} and monotonicity in the threshold give $F_j(s;\alpha_0)\le F_{j-s}(0;\alpha_0)\le F_{j_0}(0;\alpha_0)\le\alpha_0^{-\gamma(s)}$. For $s>k_c$, the desired bound is one at every scale. This establishes \eqref{sub:eq:hyp} at $n=0$.

For the induction step, assume \eqref{sub:eq:hyp} at index~$n$ and write $\alpha=\alpha_n$ and $M=M_n$, so $\alpha_{n+1}=M\alpha$. Fix $0\le s\le k_c$, $x\in\R^2$, and a set $\Delta$ of at most $s$ prescribed lines. A crossing at scale $M\alpha$ yields a crossing at scale $\alpha$ near each of the $a$ circles, with the tuple of centres depending on the crossing:
\begin{equation}\label{sub:eq:inclusion}
  \cC_j^{\Delta}(x,M\alpha)
    \subseteq \bigcup_{\boldsymbol k\in K_1\times\cdots\times K_a}\ \bigcap_{i=1}^a
      \cC_j^{\Delta}(x+\alpha k_i,\alpha)\,.
\end{equation}
Let $z_1,\dots,z_m$ be a path for the event on the left of \eqref{sub:eq:inclusion}, and let $i<a$. Let $m_0$ be the largest index with $\lvert z_{m_0}-x\rvert\le M\beta_i\alpha$; then $m_0<m$ and $\lvert z_{m_0}-x\rvert>M\beta_i\alpha-3$, so there is $k_i\in K_i$ with $\lvert z_{m_0}-x_i\rvert\le3+\alpha/4\le\alpha$. Since $\lvert z_m-x_i\rvert>8M\alpha-M\beta_i\alpha\ge D\ge8\alpha$, the sequence $z_{m_0},z_{m_0+1},\dots$ stopped at its first site at distance more than $8\alpha$ from~$x_i$ realises $\cC_j^{\Delta}(x_i,\alpha)$.

For $i=a$, we have $8M\alpha<\lvert z_m-x\rvert\le8M\alpha+3$, so there is $k_a\in K_a$ with $\lvert z_m-x_a\rvert\le\alpha$, and the reversed sequence $z_m,z_{m-1},\dots$, which ends at $z_1$ with $\lvert z_1-x_a\rvert\ge7M\alpha>8\alpha$, stopped at its first site at distance more than $8\alpha$ from~$x_a$, realises $\cC_j^{\Delta}(x_a,\alpha)$. This proves \eqref{sub:eq:inclusion}.

We next bound the probability of the crossing by summing over the possible choices of centres. For each tuple $\boldsymbol k\in K_1\times\cdots\times K_a$, write $x_i=x+\alpha k_i$ and $\Delta_i=\{\ell\in\Delta\colon\ell\cap\mathcal R_i\ne\varnothing\}$. Then $\lvert\Delta_i\rvert=s(k_i)$ and $\cC_j^\Delta(x_i,\alpha)=\cC_j^{\Delta_i}(x_i,\alpha)$, since only lines meeting $\mathcal R_i$ can affect the crossing. The centres are at pairwise distances at least $D_n=7\alpha^5/(a-1)$, and the induction hypothesis gives $F_j(b;\alpha)\le\alpha^{-\gamma(b)}$ for every integer $b\ge0$. Note that $C_a\mu\alpha^{-1/4}\le C_a\mu\alpha_0^{-1/4}\le1$ by \eqref{sub:eq:A3}.
	Applying the union bound in \eqref{sub:eq:inclusion}, then \cref{sub:lem:joint} to each tuple, gives
\begin{align}
 \P\bigl(\cC_j^\Delta(x,\alpha_{n+1})\bigr)
 &\le \sum_{\boldsymbol k}
      \P\Bigl(\bigcap_{i=1}^a \cC_j^{\Delta_i}(x_i,\alpha)\Bigr)
 \le \exp(C_a\mu\alpha^{-1/4})
      \sum_{\boldsymbol k}\prod_{i=1}^a\alpha^{-\gamma(s(k_i))}\notag\\
 &\le \e\sum_{k_1\in K_1}\cdots\sum_{k_a\in K_a}
      \prod_{i=1}^a\alpha^{-\gamma(s(k_i))}
  = \e\prod_{i=1}^a\sum_{k\in K_i}\alpha^{-\gamma(s(k))}\,.\label{sub:eq:tuple-bound}
\end{align}

To count the possible centres, put $\chi=7M/(2(a-1))$. For the $i$th circle, define its set of near-tangent lines and their number by
\[
 T_i\coloneqq\{\ell\in\Delta:\lvert\dist(x,\ell)-M\beta_i\alpha\rvert<\chi\alpha\},
 \qquad \tau_i\coloneqq\lvert T_i\rvert.
\] Consecutive radii differ by $2\chi\alpha$, so the intervals defining the $T_i$ are disjoint and $\sum_i\tau_i\le\lvert\Delta\rvert\le s$. Write $g=\gamma(s)$, $C_8=80$, and $C_9=163\sqrt a$. The three terms in the counting estimate correspond to disks meeting no prescribed line, only near-tangent prescribed lines, or at least one prescribed line outside $T_i$:
\begin{equation}\label{sub:eq:counting-bound}
 \prod_{i=1}^a\sum_{k\in K_i}\alpha^{-\gamma(s(k))}
 \le \prod_{i=1}^a
   \bigl(104M\alpha^{-7}+C_8\tau_i\sqrt M\,\alpha^{-\gamma(\tau_i)}
                     +C_9s\alpha^{-g}\bigr).
\end{equation}

Assume \eqref{sub:eq:counting-bound} for the moment. Since $M=\alpha^4$ and $\gamma(\tau_i)=7-\sigma\tau_i$, the three powers of $\alpha$ in the $i$th factor have exponents $-3$, $-5+\sigma\tau_i$, and $-g$. Put $f_s(u)=\max\{-3,-5+\sigma u,-g\}$ for $0\le u\le s$. Each coefficient is at most $104+C_9k_c$ because $\tau_i\le s\le k_c$ and $C_8\le C_9$. Thus, the $i$th factor is at most $3(104+C_9k_c)\alpha^{f_s(\tau_i)}$.
The function $f_s$ is convex and non-decreasing. For $s>0$, its chord bound on $[0,s]$ and $\sum_i\tau_i\le s$ give
\begin{align*}
 \sum_i f_s(\tau_i)
 &\le a f_s(0)+\frac{\sum_i\tau_i}{s}\bigl(f_s(s)-f_s(0)\bigr)
 \le (a-1)f_s(0)+f_s(s)\\
 &=-24\min\{3,g\}-\min\{3,g-2\}\le-5g-\xi,
\end{align*}
The equality uses $a=25$ and $\sigma s=7-g$. For the last inequality, the function $g\mapsto24\min\{3,g\}+\min\{3,g-2\}-5g$ is concave on $[\gamma_*,\gamma_0]$, with endpoint values $0.2$ and~$40$, both larger than~$\xi$. For $s=0$, all $\tau_i$ vanish and $\sum_i f_0(\tau_i)=25f_0(0)=-75\le-35-\xi$.
Combining \eqref{sub:eq:counting-bound} with the exponent bounds and using $\bar C_a=[3(104+C_9k_c)]^a$ gives the purely geometric estimate
\begin{equation}\label{sub:eq:geometric-sum}
 \prod_{i=1}^a\sum_{k\in K_i}\alpha^{-\gamma(s(k))}
 \le \bar C_a\alpha^{-5\gamma(s)-\xi}.
\end{equation}
Substituting this into \eqref{sub:eq:tuple-bound} gives
\[
 \P\big(\cC_j^\Delta(x,\alpha_{n+1})\big)
 \le \e\bar C_a\alpha^{-\xi}\alpha_{n+1}^{-\gamma(s)}
 \le \alpha_{n+1}^{-\gamma(s)}.
\]
Here $\alpha_{n+1}=\alpha^5$ and $\e \bar C_a\alpha^{-\xi}\le1$ by \eqref{sub:eq:A3}. Taking the suprema over $x$ and $\lvert\Delta\rvert\le s$ proves \eqref{sub:eq:hyp} at index $n+1$. Together with the initial scale, this proves the proposition once we establish \eqref{sub:eq:counting-bound}.

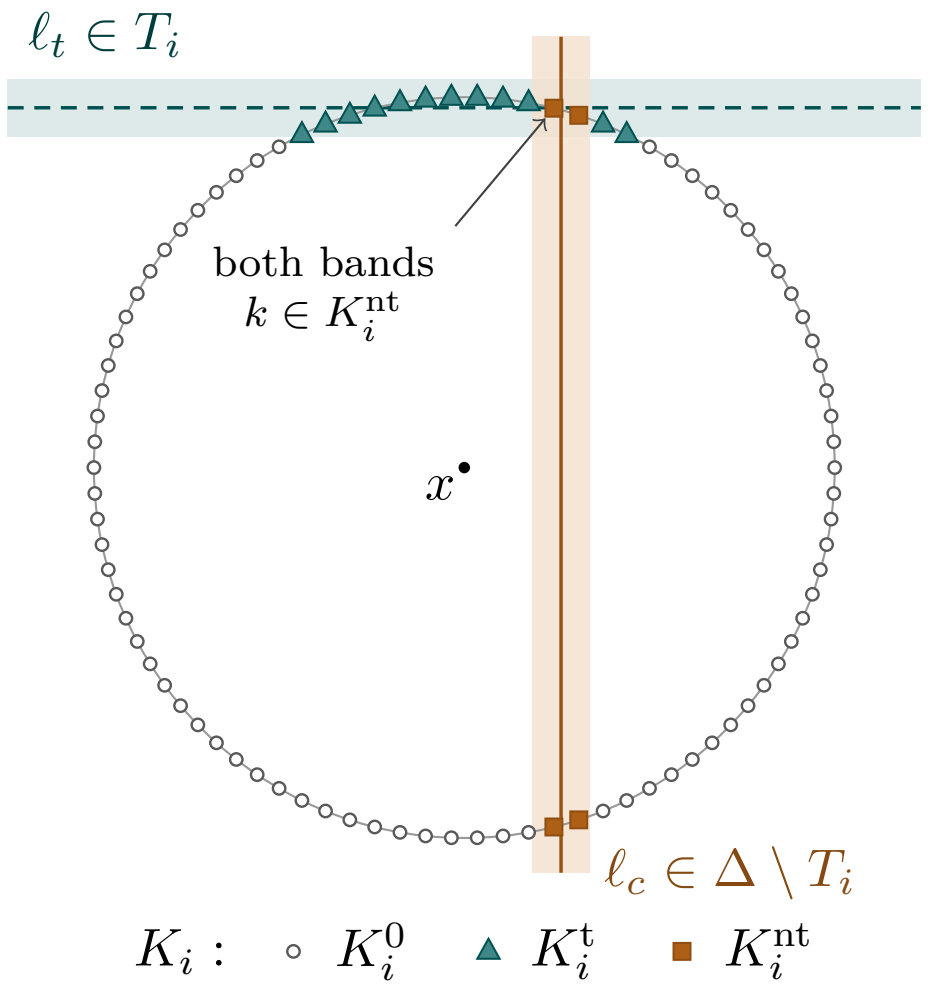
\begin{figure}[!htbp]
  \centering
  \input{figures/fig_subcrossings}
  \caption{The three classes of candidate centres on the $i$th circle. The markers represent $k\in K_i$ at positions $x+\alpha k$. Each shaded band has half-width $9\alpha$, so a centre lies in the band exactly when its disk meets the line. For $\Delta=\{\ell_t,\ell_c\}$, open circles ($K_i^{0}$) lie in neither band, triangles ($K_i^{\mathrm{t}}$) lie only in the band of $\ell_t$, and squares ($K_i^{\mathrm{nt}}$) lie in the band of $\ell_c$, including the overlap. Only some centres are shown, and the bands are enlarged.}
  \label{fig:subcrossings}
\end{figure}

\emph{Counting estimate \eqref{sub:eq:counting-bound}.} Fix $i$ and let $K_i(\ell)=\{k\in K_i:\dist(x+\alpha k,\ell)\le9\alpha\}$. Partition $K_i$ as in \cref{fig:subcrossings}: put 
\[K_i^{\mathrm{nt}}=\bigcup_{\ell\in\Delta\setminus T_i}K_i(\ell), \quad K_i^{\mathrm{t}}=(\bigcup_{\ell\in T_i}K_i(\ell))\setminus K_i^{\mathrm{nt}},\quad \text{ and }\quad K_i^{0}=K_i\setminus(K_i^{\mathrm{nt}}\cup K_i^{\mathrm{t}}).\]
Then $s(k)=0$ on $K_i^{0}$, $s(k)\le\tau_i$ on $K_i^{\mathrm{t}}$, and $s(k)\le s$ on $K_i^{\mathrm{nt}}$. Since $b\mapsto\alpha^{-\gamma(b)}$ is non-decreasing, these bounds give the first inequality in
\[
 \sum_{k\in K_i}\alpha^{-\gamma(s(k))}
 \le \lvert K_i^{0}\rvert\alpha^{-7}
      +\lvert K_i^{\mathrm{t}}\rvert\alpha^{-\gamma(\tau_i)}
      +\lvert K_i^{\mathrm{nt}}\rvert\alpha^{-g}
 \le 104M\alpha^{-7}+C_8\tau_i\sqrt M\,\alpha^{-\gamma(\tau_i)}+C_9s\alpha^{-g}.
\]
For the second inequality it suffices to prove that $\lvert K_i(\ell)\rvert\le C_8\sqrt M$ for every $\ell\in\Delta$ and that $\lvert K_i(\ell)\rvert\le C_9$ for $\ell\in\Delta\setminus T_i$. Indeed, $K_i^{0}\subseteq K_i$, and counting the points in each union with multiplicity gives
 \(\lvert K_i^{0}\rvert
 \le \lvert K_i\rvert\le104M,\) and
\begin{align*}
 \lvert K_i^{\mathrm{t}}\rvert
 \le \sum_{\ell\in T_i}\lvert K_i(\ell)\rvert
	\le C_8\tau_i\sqrt M,\quad\text{ and }\quad
 \lvert K_i^{\mathrm{nt}}\rvert
 \le \sum_{\ell\in\Delta\setminus T_i}\lvert K_i(\ell)\rvert
 \le C_9\lvert\Delta\setminus T_i\rvert\le C_9s.
\end{align*}
Multiplying the resulting bound for the weighted sum over $i$ gives \eqref{sub:eq:counting-bound}.

It remains to count the points in $K_i(\ell)$ for a single line $\ell$. Translate $x$ to the origin and divide distances by $\alpha$. Write $R=M\beta_i$ and $v=\dist(x,\ell)/\alpha$. Measuring the angle $\varphi$ from a unit normal pointing toward the line gives $\lvert R\cos\varphi-v\rvert\le9$ for the points counted. Put 
\[I=[(v-9)/R,(v+9)/R]\cap[-1,1].\] The admissible angles form at most two arcs of total length $2R\int_I(1-u^2)^{-1/2}\dd u$ on the circle. The arc spacing is at least $0.49$, and the integral over an interval of length at most $18/R$ is largest at an endpoint of $[-1,1]$, since the integrand is even and increases with $\lvert u\rvert$. Hence,
\begin{align*}
 \lvert K_i(\ell)\rvert
 &\le 2+\frac{2R}{0.49}\int_I\frac{\dd u}{\sqrt{1-u^2}}
 \le 2+\frac{2R}{0.49}\arccos(1-18/R)\\
 &=2+\frac{4R}{0.49}\arcsin(3/\sqrt R)
 \le 2+\frac{13.2\sqrt R}{0.49}
 \le 80\sqrt M,
\end{align*}
using $M\le R\le8M$, $M\ge40^4$, and $\arcsin y\le1.1y$ for $0\le y\le0.3$. For $\ell\in\Delta\setminus T_i$, either $v\ge R+\chi$, in which case $I$ is empty, or $v\le R-\chi$. In the latter case, every $u\in I$ satisfies $-9/R\le u\le(v+9)/R\le1-(\chi-9)/R$. Hence, 
\[1-u^2=(1-u)(1+u)\ge(\chi-9)(R-9)/R^2\ge\chi/(2R),\] 
where the last step uses $\chi=7M/48$ and $R\ge M\ge40^4$. Substituting $\lvert I\rvert\le18/R$ into the same arc count yields $\lvert K_i(\ell)\rvert\le2+(36/0.49)\sqrt{2R/\chi}\le2+(36/0.49)\sqrt{32(a-1)/7}\le C_9$.
\end{proof}

\begin{remark}[All scales]
\label[remark]{sub:rem:all-scales}
The bound \eqref{sub:eq:chain-crossing-bound} holds at every scale $\alpha\ge\alpha_0$, not only along the sequence $(\alpha_n)$, if the threshold is chosen suitably. Let $\alpha_0$ satisfy \eqref{sub:eq:A3}; then so does every $\alpha_0'\in[\alpha_0,\alpha_0^5]$. Choose $j_0$ such that $600\,\alpha_0^{45}\,\P(\mathrm{Poi}(2\mu)\ge j_0)\le1$. Then $300(\alpha_0')^2\,\P(\mathrm{Poi}(2\mu)\ge j_0)\le(\alpha_0')^{-7}/2$ for all these~$\alpha_0'$, and the estimate for paths in~$\omega$ holds for every initial scale at least~$40$. The proof of \cref{sub:thm:induction} therefore applies with the same threshold $j=j_0+k_c$ to each of the sequences $((\alpha_0')^{5^n})_{n\ge0}$. Every $\alpha\ge\alpha_0$ belongs to one of them: take $n$ maximal with $\alpha_0^{5^n}\le\alpha$ and put $\alpha_0'=\alpha^{5^{-n}}$. Hence, $F_j(s;\alpha)\le\alpha^{-\gamma(s)}$ for all $\alpha\ge\alpha_0$ and all $s\ge0$. For $\lambda\le1/(70(j-1))$, the proof of \cref{sub:thm:main} then gives $\P(\mathcal J(x,\alpha))\le\alpha^{-7}$ for all $x\in\R^2$ and $\alpha\ge\alpha_0$.
\end{remark}

\subsection{The lower bound for sparse lines}
\label{sub:sec:sparse}

We prove \cref{sub:lem:sparse} at line intensity one by letting the disk radius $\rho$ tend to zero. At the proposed lower bound, the point intensity along each line grows like $\rho^{-1}\log(1/\rho)$. A unit square crossed by a line may then contain many points, so it matters how far a chain from the square can travel. To leave a slightly larger disk, the chain must visit every annulus in a family of order $1/\rho$ disjoint annuli. If only a few lines meet the disk, many of these annuli have small total line length. An empty annulus breaks the chain.

We use \cref{sub:thm:induction} to control the remaining squares. The proposition bounds the crossing probabilities for the union of the sites near many lines and an independent Bernoulli field. Its lattice estimate involves only the lines and this field, so the estimate is unchanged when we vary the Boolean radius.

\begin{proof}[Proof of \cref{sub:lem:sparse}]
Take $\mu=1$ and fix $j$ and $\alpha_0$ as in \cref{sub:thm:induction}. As before, $N_1(z)$ counts the lines meeting $\bar B(z,1)$. For $0<\rho\le1/48$, let $W_z$ denote the event that a chain of Cox points with steps of length less than $2\rho$ starts in $\mathcal Q(z)$ and reaches outside $\bar B(z,7/8)$, using points in $\bar B(z,1)$. Write
\[
  \omega_\rho\coloneqq\{z\in\Z^2\colon N_1(z)<j,\ W_z\text{ occurs}\},
  \qquad
  \mathcal D_\rho\coloneqq\{N_1\ge j\}\cup\omega_\rho.
\]
Let $\omega$ be the Bernoulli field of density $1/48$ from \cref{sub:sec:setting}, independent of the lines. We use $\preceq_{\rm st}$ for stochastic domination with respect to inclusion of sets of sites. We will show that, for a universal $c_*>0$ and all sufficiently small $\rho$, the condition $\lambda\rho\le c_*\log(1/\rho)$ implies
\begin{equation}\label{eq:sparse-domination}
  \operatorname{Law}(\omega_\rho\,\lvert\,\cL)
    \preceq_{\rm st}\operatorname{Law}(\omega).
\end{equation}

We first show how \eqref{eq:sparse-domination} rules out percolation. Suppose that a Boolean component is unbounded, and let $p$ be the centre of one of its disks. If $p\in\mathcal Q(z)$, there is a chain from $p$ to a point outside $\bar B(z,7/8)$. Stop this chain at its first such point. All earlier points belong to $\bar B(z,7/8)$, and the last point is at distance less than $7/8+2\rho<1$ from $z$. Hence, $W_z$ occurs. Thus, either $N_1(z)\ge j$ or $z\in\omega_\rho$, so in both cases $z\in\mathcal D_\rho$.

If successive points $p,p'$ of a chain belong to $\mathcal Q(z),\mathcal Q(z')$, then
\[
  \lVert z-z'\rVert_\infty
  \le \lVert z-p\rVert_\infty+|p-p'|+\lVert p'-z'\rVert_\infty
  <1+2\rho<2.
\]
Thus, the unit squares containing centres of disks in the unbounded component give an unbounded connected set of sites in $\mathcal D_\rho$, with the adjacency of \cref{sub:def:G}.

For $x\in\R^2$ and $\alpha\ge5$, write $D_\rho(x,\alpha)$ for the crossing event of \cref{sub:def:G} with site set $\mathcal D_\rho$. Given $\cL$, the sites in $\{N_1\ge j\}$ are fixed. The crossing is an increasing event depending on only finitely many of the remaining sites. Hence, \eqref{eq:sparse-domination} and the independence of $\omega$ from $\cL$ give
\[
 \P(D_\rho(x,\alpha_n)\,\lvert\,\cL)
 \le \P(\cC_j^\varnothing(x,\alpha_n)\,\lvert\,\cL),\qquad
 \P(D_\rho(x,\alpha_n))
 \le \P(\cC_j^\varnothing(x,\alpha_n))
 \le F_j(0;\alpha_n)\le\alpha_n^{-7},
\]
where we averaged over $\cL$ and applied \eqref{sub:eq:hyp} with $s=0$. If an unbounded Boolean component meets $\bar B(0,k)$, one of its disk centres is within $k+\rho$ of the origin. The corresponding site lies in $\bar B(0,k+2)$, so the unbounded set of sites forces $D_\rho(0,\alpha_n)$ whenever $\alpha_n\ge k+2$. Letting $n\to\infty$ and taking the union over integers $k\ge1$ rules out percolation.

To prove \eqref{eq:sparse-domination}, we first bound the probability of $W_z$ given the lines when $N_1(z)<j$. Set $m\coloneqq\lfloor1/(24\rho)\rfloor$ and define
\[
  A_{z,l}\coloneqq\{y\colon 3/4+3(l-1)\rho\le |y-z|<3/4+3l\rho\},
  \qquad 1\le l\le m.
\]
These annuli have width $3\rho$ and lie between the radii $3/4$ and $7/8$, because $3m\rho\le1/8$. The square $\mathcal Q(z)$ lies inside $B(z,3/4)$, since $\sqrt2/2<3/4$. For each $l$, consider the first point of a chain in $W_z$ at distance at least $3/4+3(l-1)\rho$ from $z$. The preceding point is at smaller distance, so the step length bound implies that the chosen point is at distance less than $3/4+3(l-1)\rho+2\rho$. It therefore belongs to $A_{z,l}$. Disjointness of the annuli and the bound of two on the length of a chord of the unit disk now give
\[
 W_z\subseteq\bigcap_{l=1}^m\{X_\lambda(A_{z,l})\ge1\},
 \qquad
 \sum_{l=1}^m\Lambda(A_{z,l})\le\Lambda(\bar B(z,1))\le2N_1(z).
\]
\cref{fig:sparse-annuli} shows the radial distances along one such chain. The gaps between successive distances are smaller than the width of an annulus.

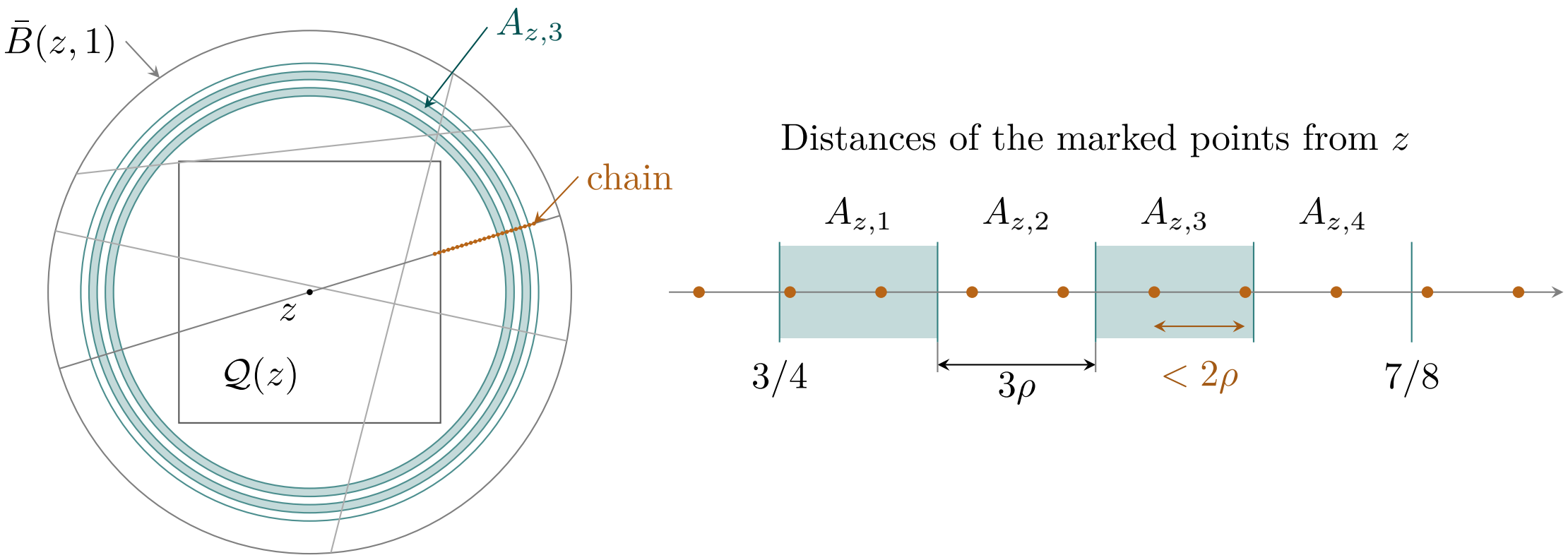
\begin{figure}[ht]
  \centering
  \input{figures/fig_sparse_annuli}
  \caption{A chain from $\mathcal Q(z)$ to outside $\bar B(z,7/8)$ for $\rho=1/96$ and $m=4$. Left: each line contributes at most two units of length in $\bar B(z,1)$. Right: the distances from $z$ of the last ten marked points. Each step changes the distance by less than $2\rho$, so the chain visits all four annuli of width $3\rho$.}
  \label{fig:sparse-annuli}
\end{figure}

On $\{N_1(z)<j\}$, put $J_z\coloneqq\{1\le l\le m\colon\Lambda(A_{z,l})\le4j/m\}$. The sum bound implies $|J_z|\ge m/2$: otherwise the annuli outside $J_z$ would contribute more than $2j$ in total. Also, $m\ge1/(48\rho)$, so $4j/m\le192j\rho$. Given the lines, the set $J_z$ is fixed, and the counts in its annuli are independent Poisson variables of means $\lambda\Lambda(A_{z,l})$. Hence,
\[
  \P(W_z\,\lvert\,\cL)
    \le\prod_{l\in J_z}(1-\e^{-\lambda\Lambda(A_{z,l})})
      \le(1-\e^{-192j\lambda\rho})^{m/2}
    \le\exp\{-\tfrac m2\e^{-192j\lambda\rho}\}
      \le\exp\{-\tfrac1{96\rho}\e^{-192j\lambda\rho}\}.
\]
Choose $c_*\coloneqq1/(384j)$. If $\lambda\rho\le c_*\log(1/\rho)$, then $\e^{-192j\lambda\rho}\ge\sqrt\rho$. Thus, each of at least $m/2$ disjoint annuli has conditional probability at least $\sqrt\rho$ of being empty. Since $m\ge1/(48\rho)$, the probability that all of them contain points tends to zero. On $\{N_1(z)\ge j\}$ the site is absent from $\omega_\rho$ by definition. We therefore obtain the uniform estimate
\begin{equation}\label{eq:sparse-marginal}
 \P(z\in\omega_\rho\,\lvert\,\cL)
 =\1\{N_1(z)<j\}\P(W_z\,\lvert\,\cL)
 \le\exp\{-1/(96\sqrt\rho)\}.
\end{equation}

To apply the domination theorem of Liggett, Schonmann, and Stacey~\cite{LSS97}, we also need independence at a fixed distance. Given $\cL$, membership in $\omega_\rho$ at site $z$ depends only on the Cox points in $\bar B(z,1)$, since the condition $N_1(z)<j$ is then deterministic. For two sets of sites at mutual maximum-norm distance greater than two, the corresponding unions of disks are disjoint. The conditional Poisson restrictions are independent, even when a line of $\cL$ meets both unions. Thus, the conditional field is $2$-dependent in the maximum norm.

For this dependence range, the domination theorem gives a number $p_*>0$ such that a field whose marginal probabilities are all at least $1-p_*$ dominates an independent Bernoulli field of density $47/48$. Choose a universal $\rho_*\in(0,1/48]$ with $\exp\{-1/(96\sqrt{\rho_*})\}\le p_*$. By \eqref{eq:sparse-marginal}, the conditional field of indicators of $\{z\notin\omega_\rho\}$ meets this requirement for $\rho\le\rho_*$ and $\lambda\rho\le c_*\log(1/\rho)$. Taking complements reverses the order and gives \eqref{eq:sparse-domination}. Thus, percolation is impossible throughout this range of $\lambda$, which proves \eqref{sub:eq:sparse}.
\end{proof}

\section{Proof of \texorpdfstring{\cref{thm:unique-decay}}{uniqueness and long connections}}
\label{sec:unique-decay}

For uniqueness, we use the polygon of \cref{sec:initial} to join any two lines that meet a given square by a path inside a larger square. By the uniqueness theorem~\cite[Theorem~6]{JTC22}, this rules out two unbounded components at any positive point intensity. For the crossing bound, we use a collection of almost parallel lines in a narrow strip. A bundle of parallel lines was used in~\cite[Proposition~1.5]{JJV23} to rule out exponential decay in the Manhattan model.

We write $\Lambda|_{Q_t}$ for the restriction of the directing measure to $Q_t$ and $\operatorname{supp}(\Lambda|_{Q_t})$ for its support. The condition to verify is \emph{essential $r$-connectedness}~\cite[Definition~5]{JTC22}. We must construct a field of nonnegative radii $(R_y)_{y\in\R^2}$ jointly stationary with $\Lambda$ such that
\begin{equation}\label{eq:connectivity-tail}
  \lim_{t\to\infty}\P\Big(\sup_{y\in Q_t\cap\mathbb Q^2}R_y\ge t\Big)=0.
\end{equation}
For every $t\ge1$, on the event $\{\sup_{y\in Q_{2t}\cap\mathbb Q^2}R_y<t/2\}$, any two points in $\operatorname{supp}(\Lambda|_{Q_t})$ must be joined by a finite sequence in $\operatorname{supp}(\Lambda|_{Q_{2t}})$ whose consecutive Euclidean distances are less than $r$. This property concerns the support of the measure, before any Cox points are sampled. This property was anticipated for the Poisson line tessellation in~\cite[Section~3.1.2]{JTC22}. Here we verify it by enclosing $Q_t$ in a polygon inside $Q_{2t}$. Every line meeting the inner square intersects the polygon boundary.

\begin{proof}[Proof of uniqueness in \cref{thm:unique-decay}]
For $y\in\R^2$ and $m\in\N$, let $\cA_y(m)$ be the event that each of the four line families in \cref{sec:initial}, with $L=m$, translated by $y$ and with all angles allowed, contains a line. The line-count computation \eqref{eq:initial-line-counts} applies at any positive $m$, since it does not depend on the Boolean radius or the lattice. By stationarity, $\P(\cA_y(m)^c)\le4\e^{-c_0\mu m}$. Define
\[
  R_y\coloneqq64+\sup\bigl(\{m\in\N\colon\cA_y(m)^c\}\cup\{0\}\bigr).
\]
The definition uses coordinates relative to $y$, so translating the lines and $y$ by the same vector leaves $R_y$ unchanged. Hence, the field is jointly stationary with $\Lambda$. For every fixed $y$ it is finite almost surely by the summability of $\P(\cA_y(m)^c)$. The added constant $64$ ensures that we will need the polygon only at scales large enough to move its centre by one unit.

To obtain the uniform bound in \eqref{eq:connectivity-tail}, we use one choice of lines for all centres near a given lattice site. Let $\widetilde{\cA}_z(m)$ be the event defined by the four families at $z\in\Z^2$ with the positive intercept interval reduced to $[1.42m,1.48m]$ and the negative interval reduced to $[-1.48m,-1.42m]$. The slope bound remains $c_1=1/100$. Suppose $\lVert y-z\rVert_\infty\le1$. In coordinates relative to $z$, a line of the horizontal family has equation $w_2-z_2=\iota+\upsilon(w_1-z_1)$. Relative to $y$ this becomes
\[
 w_2-y_2=\iota+(z_2-y_2)+\upsilon(y_1-z_1)
                    +\upsilon(w_1-y_1).
\]
The change in the intercept is at most $1+c_1<0.02m$ if $m\ge64$. The same bound holds for vertical lines by interchanging coordinates. Therefore, a line in a narrower family at $z$ belongs to the corresponding original family at $y$. In particular,
\[
 \widetilde{\cA}_z(m)\subseteq\cA_y(m)
 \quad\text{whenever }m\ge64,\ \lVert y-z\rVert_\infty\le1.
\]
The narrower intercept intervals have length $0.06m$. Replacing $m/10$ by this length in the integration of \eqref{eq:initial-line-counts} gives intensity at least $c'\mu m$ for each narrower family, with $c'>0$ universal. Thus, $\P(\widetilde{\cA}_z(m)^c)\le4\e^{-c'\mu m}$.

For $t\ge128$, choose for every $y\in Q_t$ an integer centre $z\in Q_{t+1}$ with $\lVert y-z\rVert_\infty\le1$. If $R_y\ge t$, at least one original family fails at an integer scale $m\ge t-64$. At that scale $m\ge64$, so $\widetilde{\cA}_z(m)$ fails as well. The same reasoning applies to a supremum over rational $y$, since the radii are integer-valued (or infinite). Consequently,
\[
 \P\Big(\sup_{y\in Q_t\cap\mathbb Q^2}R_y\ge t\Big)
 \le\sum_{z\in\Z^2\cap Q_{t+1}}
       \sum_{m\ge t-64}\P(\widetilde{\cA}_z(m)^c)
 \le4(2\lceil t+1\rceil+1)^2
       \sum_{m\ge t-64}\e^{-c'\mu m}
 \longrightarrow0.
\]
The sums in $m$ are over positive integers. The exponential decay of the geometric series dominates the quadratic factor. For any fixed bounded square, only finitely many integer centres are needed. Summability over $m$ then shows that the radii in that square are almost surely bounded.

We now verify connectivity on $\{\sup_{y\in Q_{2t}\cap\mathbb Q^2}R_y<t/2\}$. This event implies $t>128$ and $R_0<t/2$, so $\cA_0(\lceil t\rceil)$ holds. Let $\Pi$ be the polygon formed by the four selected lines at $m=\lceil t\rceil$. The geometric inclusions proved for \eqref{eq:polygon-definition} give
\[
 Q_t\subseteq Q_{1.3m}\subseteq\interior\Pi,\qquad
 \Pi\subseteq Q_{1.6m}\subseteq\interior Q_{2t},
\]
where the last inclusion uses $1.6(t+1)<2t$. Take any $u,v\in\operatorname{supp}(\Lambda|_{Q_t})$. Only finitely many lines meet $Q_{2t}$ almost surely, so each support point belongs to one of these lines. Follow one such line through $u$ until it meets $\partial\Pi$ at some $u'$, and similarly follow the line through $v$ to $v'\in\partial\Pi$. Such intersection points exist because the polygon is bounded and contains $Q_t$ in its interior. Both segments $[u,u']$ and $[v,v']$ lie in $\Pi$ by convexity. Join $u'$ and $v'$ along the polygon boundary, which consists of segments of the four selected lines. This gives a polygonal path from $u$ to $v$ contained in the support of $\Lambda|_{Q_{2t}}$. Subdividing each of its segments into lengths less than $r$ gives the finite sequence required in the connectivity condition.

This proves essential $r$-connectedness. Dividing $\Lambda$ by $\mu$ preserves the support of every restriction and allows us to use the same connectivity radii. The stationary measure $\Lambda/\mu$ has mean mass one per unit area, and the conditional intensity measure of the Cox process is $(\lambda\mu)(\Lambda/\mu)$. The radius distribution is concentrated at $r$, and the Cox process is ergodic by the mixing argument in \cref{sec:lattice-events}. All the hypotheses of \cite[Theorem~6]{JTC22} hold, giving at most one unbounded component almost surely.
\end{proof}

For a long connection we use a different configuration of lines. At unit disk radius, we ask for order $\log R$ lines to stay within the same strip of width $1/2$ over a distance $10R$. Given these lines, it suffices to find one point in each successive segment of the strip of length $1/2$. The points may come from different lines.

\begin{proof}[Proof of the crossing bound in \cref{thm:unique-decay}]
Under $x\mapsto x/r$, the line intensity, the point intensity along each line, and the crossing scale become $\mu r$, $\lambda r$, and $R/r$, respectively. We write $\mu,\lambda,R$ for these quantities in the proof at unit radius. Consider the family
\[
 \mathfrak F_R\coloneqq\{\ell_2(b,a)\colon|b|\le1/8,\ |a|\le1/(80R)\},
\]
where $\ell_2(b,a)$ is the line $w_2=b+aw_1$ as in \cref{sec:initial}. For $0\le w_1\le10R$, the second coordinate of every line in $\mathfrak F_R$ satisfies $|w_2|\le1/8+10R/(80R)=1/4$. Let $N_R$ count the Poisson lines in this family and let $v_R\coloneqq\nu_\mu(\mathfrak F_R)$ be its mean. A slope $a$ corresponds to a normal angle $\pi/2+\arctan a$, and at this angle the permitted signed displacements form an interval of length $1/(4\sqrt{1+a^2})$. Hence, by \eqref{eq:line-intensity},
\[
 v_R=\frac{\mu}{4\pi}
          \int_{-1/(80R)}^{1/(80R)}
                  (1+a^2)^{-3/2}\dd a,
 \qquad
 \frac{c\mu}{R}\le v_R\le\frac{C\mu}{R}\quad(R\ge1)
\]
for universal $c,C>0$. The factor $1/R$ comes from the range of slopes. The intercept interval has fixed length.

Put $k\coloneqq\lceil(4/\lambda)\log R\rceil$. We first estimate the probability of finding exactly $k$ lines in this family. By the Poisson formula and $k!\le k^k$, for all sufficiently large $R$,
\begin{align}
 \P(N_R=k)
  &=\e^{-v_R}\frac{v_R^k}{k!}
    \ge\exp\{-v_R-k\log(k/v_R)\}
    \ge\exp\{-C_{\mu,\lambda}(\log R)^2\}.
 \label{eq:bundle-probability}
\end{align}
For the last inequality, $k\le C_\lambda\log R$ and $v_R\ge c\mu/R$ imply $\log(k/v_R)\le\log R+\log\log R+C_{\mu,\lambda}'$ for all sufficiently large $R$, while $v_R\le C\mu/R$.

We next show that on $\{N_R=k\}$ the point processes along the selected lines have a conditional probability at least $1/2$ of supplying a crossing. Put $n_R\coloneqq\lfloor20R\rfloor$ and, for $1\le i\le n_R$, let $J_i\coloneqq[(i-1)/2,i/2)$. Given $\cL$, denote by $Y_i$ the number of Cox points contributed by the lines of $\mathfrak F_R\cap\cL$ with first coordinate in $J_i$. Each of these lines contributes a segment of length $\sqrt{1+a^2}/2\ge1/2$ in $J_i\times[-1/4,1/4]$. Hence, the conditional Poisson mean of $Y_i$ is at least $\lambda k/2$ on $\{N_R=k\}$. If $\mathcal G_R\coloneqq\bigcap_{i=1}^{n_R}\{Y_i\ge1\}$, a union bound gives
\begin{equation}\label{eq:bundle-points}
 \P(\mathcal G_R\,\lvert\,\cL)
   \ge1-n_R\e^{-\lambda k/2}
   \ge1-20/R\ge1/2
\end{equation}
on $\{N_R=k\}$ for sufficiently large $R$. Here $\lambda k/2\ge 2\log R$, so the conditional probability that any given rectangle is empty of points from the selected lines is at most $R^{-2}$.

On $\mathcal G_R$, choose one of these points $p_i$ in each rectangle $J_i\times[-1/4,1/4]$. Then the first coordinates of $p_i,p_{i+1}$ differ by at most one, and their second coordinates differ by at most $1/2$. Consequently, $|p_{i+1}-p_i|\le\sqrt{1+1/4}<2$. The first point belongs to $\bar B(0,R-1)$ for large $R$, since its coordinates are bounded by $1/2$ and $1/4$ in absolute value. The last point has first coordinate at least $(n_R-1)/2\ge10R-1>8R+1$ for large $R$. Thus, this chain realises $\mathcal J(0,R)$. Using \eqref{eq:bundle-points} and then \eqref{eq:bundle-probability}, we obtain
\[
 \P(\mathcal J(0,R))\ge
 \E[\1\{N_R=k\}\P(\mathcal G_R\,\lvert\,\cL)]
 \ge\tfrac12\exp\{-C_{\mu,\lambda}(\log R)^2\}.
\]
Absorb the factor $1/2$ into the exponential constant for large $R$. Returning to the original scale replaces $\log R$ by $\log(R/r)$, with the constant and the lower cutoff depending only on $\mu r$ and $\lambda r$.
\end{proof}

\section{Proof of \texorpdfstring{\cref{thm:dense-limit}}{the dense-line limit}}
\label{sec:dense-limit}

Rescaling space by $1/r$ gives $\mu r^2\lambda_c(\mu,r)=(\mu r)\lambda_c(\mu r,1)$. We can therefore take $r=1$ throughout this section. We fix the mean number $\theta>0$ of Cox points per unit area and put $\lambda\coloneqq\theta/\mu$. \cref{thm:dense-limit} follows from the next proposition, which is the statement that we prove in this section.

\begin{proposition}[Dense lines at a fixed mean point density]
\label[proposition]{prop:dense-two-sided}
Let $r=1$ and $\theta>0$, and put $\lambda\coloneqq\theta/\mu$. If $\theta>\lambda_{\rm PB}$, then there is $\mu_0=\mu_0(\theta)$ such that $\Xi_\lambda$ percolates almost surely for every $\mu\ge\mu_0$. If $\theta<\lambda_{\rm PB}$, then there is $\mu_0=\mu_0(\theta)$ such that almost surely all components of~$\Xi_\lambda$ are bounded for every $\mu\ge\mu_0$.
\end{proposition}

The theorem is an immediate consequence.

\begin{proof}[Proof of \cref{thm:dense-limit}]
Let $r=1$. By the first assertion of \cref{prop:dense-two-sided}, every $\theta>\lambda_{\rm PB}$ satisfies $\mu\lambda_c(\mu,1)\le\theta$ for all sufficiently large~$\mu$. By the second assertion and monotonicity in~$\lambda$, every $0<\theta<\lambda_{\rm PB}$ satisfies $\mu\lambda_c(\mu,1)\ge\theta$ for all sufficiently large~$\mu$. Letting $\theta$ tend to $\lambda_{\rm PB}$ from above and from below gives $\mu\lambda_c(\mu,1)\to\lambda_{\rm PB}$ as $\mu\to\infty$. The scaling identity at the start of this section gives the limit for general~$r$.
\end{proof}

Both assertions of \cref{prop:dense-two-sided} reduce to an estimate at a single initial scale. For the first assertion, the criterion \eqref{eq:percolation-criterion} shows that it suffices to make the probability~$q_0$ of a closed crossing small for one admissible choice of the lattice parameters and of the scale~$L_0$. This is \cref{lem:dense-upper}. For the second assertion, we run the induction of \cref{sub:sec:induction} for chains of Cox points. It then suffices to bound the probability of a chain crossing at the scale $\alpha_0=\mu^5$, uniformly over a bounded number of prescribed lines. This is the initial step in the proof of \cref{lem:dense-lower}.

At the initial scale, we compare the Cox points with a homogeneous Poisson process in a finite window. Above the threshold, we match each Poisson point to a nearby Cox point. A closed lattice crossing for the Cox process then gives a vacant crossing for the Poisson process with slightly smaller disks. Below the threshold, we reverse the matching. A chain of Cox points now gives an occupied connection for the Poisson process with slightly larger disks.

The two arguments require different windows. Above the threshold, the criterion \eqref{eq:percolation-criterion} requires a small crossing probability at one fixed scale, uniformly over the allowed deletions of directions. Below the threshold, the mean number of lines shared by the smaller disks increases with $\mu$ at any fixed scale. We start the induction in a window whose diameter grows with $\mu$ and allow prescribed lines in that window. In both cases the comparison with the homogeneous process is needed only at the initial scale. The comparison rests on two tools, which we establish first: a concentration bound for the line length in a small square, \cref{lem:dense-concentration}, and a matching of the two point processes, \cref{lem:dense-coupling}.

Fix $d>0$ and a measurable set $E\subseteq[0,\pi)$. Write $\nu_{\mu,E}$ for the restriction of \eqref{eq:line-intensity} to normal angles in $E$, $\Lambda_E$ for the resulting line length measure, and $\E_E$ for expectation under $\P_E$. Put $p_E\coloneqq|E|/\pi$. For a square $S$ of side length~$d$, the contribution of a line $\ell$ is $f_S(\ell)\coloneqq\mathcal H^1(\ell\cap S)$. At every fixed normal angle, integrating this chord length over the signed displacement gives the area of $S$. Thus, Campbell's formula gives
\[
  \E_E\Lambda_E(S)
    =\int f_S(\ell)\,\nu_{\mu,E}(\d\ell)
    =\frac{\mu}{\pi}\int_E d^2\dd\varphi
    =\mu p_Ed^2.
\]
The following estimate makes the comparison possible in every square of a window containing polynomially many squares, even though a single line can meet many of them.

\begin{lemma}[Concentration of the line length]
\label[lemma]{lem:dense-concentration}
For every $d,\zeta>0$ there is $c=c(d,\zeta)>0$ such that, for all measurable $E\subseteq[0,\pi)$, all squares $S$ of side length~$d$, and all $\mu>0$,
\begin{equation}\label{eq:dense-concentration}
 \P_E\big(|\Lambda_E(S)-\mu p_Ed^2|>\zeta\mu d^2\big)
 \le2\e^{-c\mu}.
\end{equation}
\end{lemma}

The diameter of the square bounds each chord length, so we can control the exponential moment by the mean total length.

\begin{proof}[Proof of \cref{lem:dense-concentration}]
Write $f\coloneqq f_S$ and $Z\coloneqq\Lambda_E(S)-\mu p_Ed^2$. Since $0\le f\le\sqrt2d$, we have $f^2\le\sqrt2d\,f$. For $|t|\le1$, the exponential formula for a Poisson process~\cite[Chapter~3]{LP17} and the inequality $\e^u-1-u\le u^2\e^{|u|}/2$ give, with $K_d\coloneqq\sqrt2d\exp(\sqrt2d)/2$,
\[
 \log\E_E\e^{tZ}
 =\int(\e^{tf(\ell)}-1-tf(\ell))\,\nu_{\mu,E}(\d\ell)
 \le K_dt^2\int f(\ell)\,\nu_{\mu,E}(\d\ell)
 \le K_dt^2\mu d^2.
\]
Take $t\coloneqq\min\{1,\zeta/(2K_d)\}$. For either sign, the exponential Markov inequality gives
\[
 \P_E(\pm Z>\zeta\mu d^2)
 \le\exp\{-(t\zeta-K_dt^2)\mu d^2\}
 \le\exp\{-t\zeta\mu d^2/2\}.
\]
Adding the two bounds proves \eqref{eq:dense-concentration} with $c=t\zeta d^2/2$.
\end{proof}

We next set up the comparison of point counts. Partition the plane into half-open squares of side length~$d$, and fix a finite collection $\mathscr S$ of these squares. We allow a finite deterministic set $\Delta$ of additional lines, each carrying an independent Poisson process of intensity $\lambda$ per unit length, also independent of the original process. Write $X^\Delta$ for the resulting point process under $\P_E$. Conditionally on the random lines, the numbers of points of $X^\Delta$ in disjoint squares are independent Poisson random variables with means
\begin{equation}\label{eq:dense-means}
 m_S=\frac{\theta}{\mu}\Lambda_E(S)
     +\frac{\theta}{\mu}\sum_{\ell\in\Delta}\mathcal H^1(\ell\cap S),
 \qquad
 0\le m_S-\frac{\theta}{\mu}\Lambda_E(S)
      \le \frac{\theta}{\mu}|\Delta|\sqrt2d .
\end{equation}
Each prescribed line contributes at most $\theta\sqrt2d/\mu$ to $m_S$, since its chord in~$S$ has length at most $\sqrt2d$. In particular, if the number of prescribed lines stays bounded, then their total contribution to $m_S$ tends to zero as $\mu\to\infty$, uniformly in the positions of these lines and in the square~$S$.

The matching is the following statement. Write $\delta\coloneqq\sqrt2d$ for the diameter of the squares.

\begin{lemma}[Matching with a homogeneous Poisson process]
\label[lemma]{lem:dense-coupling}
Let $\theta'>0$, let $\mathscr S$ be a finite collection of squares of the partition, and let $\Delta$ be a finite set of prescribed lines. Then $X^\Delta$ can be coupled with a homogeneous Poisson process~$Y$ of intensity~$\theta'$ that is independent of the lines, such that the following holds. If $m_S\ge\theta'd^2$ for every $S\in\mathscr S$, then there is an injection from the points of~$Y$ in the union of the squares of~$\mathscr S$ into the points of~$X^\Delta$ that moves every point by at most~$\delta$. If $m_S\le\theta'd^2$ for every $S\in\mathscr S$, then there is such an injection from the points of~$X^\Delta$ in this union into the points of~$Y$.
\end{lemma}

\begin{proof}[Proof of \cref{lem:dense-coupling}]
Take independent Poisson processes $(P_S)_{S\in\mathscr S}$ of rate one on $[0,\infty)$, independent of the lines. With $P_S(t)$ denoting the count up to time $t$, use
\[
 X^\Delta(S)=P_S(m_S),\qquad Y(S)=P_S(\theta'd^2),\qquad S\in\mathscr S.
\]
In each square, sample the Cox points independently according to the normalised length measure of all the lines there, and the points of $Y$ independently and uniformly in the square. A square with zero conditional mean requires no Cox points. Outside these squares, sample both processes according to their respective conditional laws, independently of the samples inside given the lines. The construction gives the required marginal laws even if the order of the two means varies from square to square. In particular, the conditional law of $Y$ is the same for all line configurations.

If $m_S\ge\theta'd^2$ for every $S\in\mathscr S$, then $Y(S)\le X^\Delta(S)$ in every such square. Pairing points within each square gives an injection from the points of $Y$ in the union of the squares into those of $X^\Delta$, with displacements at most $\delta$. When $m_S\le\theta'd^2$ for every $S\in\mathscr S$, the same construction gives an injection in the opposite direction. These comparisons use only the order of the two times at which we count points of $P_S$.
\end{proof}

We now turn to the first assertion of \cref{prop:dense-two-sided}. It rests on the following estimate at a fixed scale.

\begin{lemma}[Initial estimate above the threshold]
\label[lemma]{lem:dense-upper}
Let $\theta>\lambda_{\rm PB}$ and $\lambda=\theta/\mu$. There are an integer $A\ge2^{20}$, a lattice spacing $0<h\le1/8$, a distance threshold $b\in[1/2,1)$ with $2b+h<2$, and a scale $L_0\in h\N$ with $L_0\ge1$ such that, for all sufficiently large~$\mu$, the probability~$q_0$ in \eqref{eq:uniform-crossing-probability} satisfies $q_0\le\varepsilon$, with the tolerance $\varepsilon=(2C_1A^4)^{-1}$ of the criterion \eqref{eq:percolation-criterion}.
\end{lemma}

Given this estimate, the first assertion follows from the criterion.

\begin{proof}[Proof of the first assertion of \cref{prop:dense-two-sided}]
With the parameters of \cref{lem:dense-upper}, the criterion \eqref{eq:percolation-criterion} gives almost sure percolation at $\lambda=\theta/\mu$ for all sufficiently large~$\mu$.
\end{proof}

To prove \cref{lem:dense-upper}, we use the matching from~$Y$ into the Cox process, with no prescribed lines. We choose the Poisson intensity and disk radius so that the comparison model remains supercritical after allowing for both the displacement of points and the interpolation of lattice paths.

\begin{proof}[Proof of \cref{lem:dense-upper}]
Fix $\theta>\lambda_{\rm PB}$. Choose $\lambda_{\rm PB}<\theta'<\theta$ and then $\eta\in(0,1/6)$ small enough that $\theta'(1-3\eta)^2>\lambda_{\rm PB}$. Since $\delta_0=64\sum_{k\ge0}A_k^{-1}$ in \eqref{eq:scales-angular-loss} tends to zero as $A$ increases, we can choose an integer $A\ge2^{20}$ such that
\[
 \varepsilon_+\coloneqq1-\delta_0/\pi-\theta'/\theta>0.
\]
Choose $0<h\le\min\{1/8,\eta/2\}$ and $0<d\le\eta/2$. For the lattice states in \eqref{eq:site-states} take $b=1-\eta$. Then $1/2\le b<1$ and $2b+h<2$, so the criterion \eqref{eq:percolation-criterion} applies with its fixed tolerance $\varepsilon=(2C_1 A^4)^{-1}$.

For $L\in h\N$, $L\ge1$, let $\mathscr S_L$ consist of the squares of side length~$d$ meeting $Q_{3L}$. Write $G_E(L)$ for the event that $m_S\ge\theta'd^2$ for all $S\in\mathscr S_L$. Here $\Delta=\varnothing$, so that $m_S=(\theta/\mu)\Lambda_E(S)$ by \eqref{eq:dense-means}. Couple the Cox process with a homogeneous Poisson process~$Y$ of intensity~$\theta'$ as in \cref{lem:dense-coupling}, with $\mathscr S=\mathscr S_L$ and $\Delta=\varnothing$.

Let $\mathcal V_L(Y)$ be the event that some site $z\in h\Z^2\cap Q_L$ is joined to a point at distance at least $L$ from $z$ by a vacant path in the Poisson--Boolean model on $Y$ with disk radius $1-3\eta$.

We will establish the inclusion and probability bounds
\begin{align}
 \cB(0,L)\cap G_E(L)&\subseteq\mathcal V_L(Y),
   \label{eq:dense-upper-inclusion}\\
 \sup_{E\in\cE_0}\P_E(G_E(L)^\c)&\le 2|\mathscr S_L|\e^{-c\mu},
   \label{eq:dense-upper-window}\\
 \P(\mathcal V_L(Y))&\le C(2L/h+1)^2\e^{-c'L},
   \label{eq:dense-upper-vacant}
\end{align}
where $c,c',C>0$ are independent of $L$, $\mu$, and $E$. The inclusion gives $\cB(0,L)\subseteq G_E(L)^\c\cup\mathcal V_L(Y)$. Since $Y$ has the same marginal law for every $E$, the two probability bounds yield
\[
 \sup_{E\in\cE_0}\P_E(\cB(0,L))
 \le\sup_{E\in\cE_0}\P_E(G_E(L)^\c)+\P(\mathcal V_L(Y))
 \le 2|\mathscr S_L|\e^{-c\mu}+C(2L/h+1)^2\e^{-c'L}.
\]
First choose $L_0=L$ large enough to make the second term at most $\varepsilon/2$. With this finite collection of squares fixed, take $\mu$ large enough to make the first term at most $\varepsilon/2$. Then $q_0\le\varepsilon$ by \eqref{eq:uniform-crossing-probability}. It therefore remains to prove \eqref{eq:dense-upper-inclusion}--\eqref{eq:dense-upper-vacant}.

\emph{Proof of \eqref{eq:dense-upper-inclusion}.} On $G_E(L)$, every point of~$Y$ in~$Q_{3L}$ is matched to a Cox point at distance at most~$\delta$. Let $z\in Q_{2L}$ be a closed site. If $y\in Y$ satisfied $|y-z|<b-\delta$, then $y\in Q_{3L}$ since $b<1\le L$. Its matched Cox point $p$ would satisfy $|p-z|\le\delta+|y-z|<b$, contradicting the definition of a closed site. Hence, $\dist(z,Y)\ge b-\delta$. Any point $w$ of the segment joining two consecutive sites of a closed star path in $Q_{2L}$ is within $\sqrt2h$ of a closed site. It follows that
\[
 \dist(w,Y)\ge b-\delta-\sqrt2h
 \ge 1-\eta-\sqrt2\eta>1-3\eta .
\]
Consequently, on $G_E(L)$ a crossing in $\cB(0,L)$ gives a vacant path for the Poisson--Boolean model on $Y$ with disk radius $1-3\eta$. The path starts at a site of $h\Z^2\cap Q_L$ and ends on $\partial Q_{2L}$, at distance at least $L$ from its starting site. This proves \eqref{eq:dense-upper-inclusion}.

\emph{Proof of \eqref{eq:dense-upper-window}.} For every $E\in\cE_0$ we have $p_E\ge1-\delta_0/\pi$, and hence $\theta'/\theta\le p_E-\varepsilon_+$ by the definition of~$\varepsilon_+$. Thus, if $G_E(L)$ fails, then there is a square $S\in\mathscr S_L$ with $m_S<\theta'd^2$, and for this square
\[
 \Lambda_E(S)=(\mu/\theta)m_S<\mu(\theta'/\theta)d^2
    \le\mu(p_E-\varepsilon_+)d^2.
\]
The line length in~$S$ is then below its mean $\mu p_Ed^2$ by more than $\varepsilon_+\mu d^2$. By \eqref{eq:dense-concentration} with $\zeta=\varepsilon_+$, the probability of this deviation is at most $2\e^{-c\mu}$ uniformly in $E$. A union bound over $\mathscr S_L$ proves \eqref{eq:dense-upper-window}.

\emph{Proof of \eqref{eq:dense-upper-vacant}.} For each fixed starting site, the probability of such a vacant connection is at most $C\e^{-c'L}$ by the exponential bound of Ahlberg, Tassion, and Teixeira~\cite[Theorem~1.2(ii)]{ATT18}. Indeed, the radius is constant and rescaling to unit radius gives intensity $\theta'(1-3\eta)^2>\lambda_{\rm PB}$. There are $(2L/h+1)^2$ possible starting sites. A union bound over these sites proves \eqref{eq:dense-upper-vacant}.
\end{proof}

For the second assertion of \cref{prop:dense-two-sided}, a comparison of the point processes is useful only at the first scale. At larger scales, we apply the geometric argument of \cref{sub:sec:induction} to chains of points. The distinction from the lattice argument is that a prescribed line now contributes a random set of points. We keep track of these points when conditioning on the lines shared by several disks.

Throughout the remaining argument we use all directions, so $E=[0,\pi)$. For a finite set $\Delta$ of prescribed lines and $\alpha\ge40$, let $\mathcal I^\Delta(x,\alpha)$ be the event that there are points $p_1,\ldots,p_m$ of $X^\Delta$ such that
\[
  |p_1-x|\le\alpha,\qquad |p_m-x|>8\alpha,\qquad
  |p_i-x|\le8\alpha,\quad |p_{i+1}-p_i|<2\quad(1\le i<m).
\]
The condition on the earlier points amounts to stopping at the first exit from $\bar B(x,8\alpha)$. Since $|p_m-x|<8\alpha+2\le9\alpha$, the event depends only on the configuration in $\bar B(x,9\alpha)$.

As in the lattice argument, a line shared by several disks becomes a prescribed line after conditioning. We therefore allow an arbitrary number $s\ge0$ of prescribed lines and take the supremum over their positions:
\[
 I(s;\alpha)\coloneqq\sup_{x\in\R^2}\ \sup_{|\Delta|\le s}
           \P(\mathcal I^\Delta(x,\alpha)).
\]
Here $s$ is an integer and the sets $\Delta$ in the supremum are deterministic. The second assertion rests on the following bound, which is the analogue of \cref{sub:thm:induction} for chains of points.

\begin{lemma}[Chain crossings below the threshold]
\label[lemma]{lem:dense-lower}
Let $0<\theta<\lambda_{\rm PB}$ and $\lambda=\theta/\mu$. Let $\gamma$ be as in \eqref{sub:eq:gamma}, and put $\alpha_0\coloneqq\mu^5$ and $\alpha_{n+1}\coloneqq\alpha_n^5$. Then, for all sufficiently large~$\mu$,
\begin{equation}\label{eq:dense-induction}
 I(s;\alpha_n)\le\alpha_n^{-\gamma(s)}
 \qquad(n,s\ge0).
\end{equation}
\end{lemma}

Given this bound, the second assertion follows as in the proof of \cref{sub:thm:main}.

\begin{proof}[Proof of the second assertion of \cref{prop:dense-two-sided}]
We use \eqref{eq:dense-induction} with $s=0$. If an unbounded component meets $\bar B(0,k)$, it contains a disk with centre at distance at most $k+1$ from the origin. From that centre a chain reaches outside $\bar B(0,8\alpha_n)$ whenever $\alpha_n\ge k+1$. Stopping at its first exit gives $\mathcal I^\varnothing(0,\alpha_n)$. By \eqref{eq:dense-induction} the probability of such an unbounded component is at most $\alpha_n^{-7}$ for every such $n$, hence zero. Taking the union over integers $k\ge1$ rules out all unbounded components.
\end{proof}

We prove \cref{lem:dense-lower} by induction over the scales. The choice of $\alpha_0$ serves two purposes. First, the two inequalities in \eqref{sub:eq:A3} must hold uniformly over the scales of the induction. With $C_a,\bar C_a$ and $\xi$ as in \cref{sub:sec:induction}, we have
\[
 C_a\mu\alpha_0^{-1/4}=C_a\mu^{-1/4}\longrightarrow0,\qquad
 \e\bar C_a\alpha_0^{-\xi}=\e\bar C_a\mu^{-5\xi}\longrightarrow0.
\]
Thus, for all sufficiently large $\mu$ we have $\alpha_0\ge40$ and both bounds hold at every $\alpha_n\ge\alpha_0$. Second, only polynomially many squares meet the initial disk, so the exponential error in \eqref{eq:dense-concentration} is small enough even after summing over them.

\begin{proof}[Proof of \cref{lem:dense-lower}]
Choose $\theta<\theta'<\lambda_{\rm PB}$ and then $d>0$ small enough that $\delta=\sqrt2d<1$ and $\theta'(1+\delta)^2<\lambda_{\rm PB}$.

\emph{Initial scale.} To prove \eqref{eq:dense-induction} at $n=0$, it suffices to treat $0\le s\le k_c$, since $\gamma(s)=0$ for $s>k_c$. Fix $x\in\R^2$ and $|\Delta|\le s$. Let $\mathscr S_x$ be the collection of squares of side length~$d$ meeting $\bar B(x,9\alpha_0)$, and let $G^\Delta_x$ be the event that $m_S\le\theta'd^2$ for every $S\in\mathscr S_x$. Couple $X^\Delta$ with a homogeneous Poisson process~$Y$ of intensity~$\theta'$ as in \cref{lem:dense-coupling}, with $\mathscr S=\mathscr S_x$.

Let $Z_x\coloneqq\Z^2\cap\bar B(x,\alpha_0+2)$ and, for $z\in Z_x$, let $H_z$ be the event that $z$ is connected to $\R^2\setminus\bar B(z,6\alpha_0)$ in the union of the disks $B(y,1+\delta)$, $y\in Y$. We will establish
\begin{align}
 \mathcal I^\Delta(x,\alpha_0)\cap G_x^\Delta
 &\subseteq\bigcup_{z\in Z_x} H_z,
   \label{eq:dense-initial-inclusion}\\
 \P((G_x^\Delta)^\c)&\le 2C_d\alpha_0^2\e^{-c\mu},
   \label{eq:dense-lower-window}\\
 \sum_{z\in Z_x}\P(H_z)&\le CC'\alpha_0^2\e^{-c'\alpha_0},
   \label{eq:dense-lower-occupied}
\end{align}
with positive constants independent of $x$, $\Delta$, and $\mu$. The inclusion implies that a chain crossing requires either a failure of the count comparison or an occupied connection from one of the sites in $Z_x$. Hence, the two probability bounds give
\[
 \P(\mathcal I^\Delta(x,\alpha_0))
 \le\P((G_x^\Delta)^\c)+\sum_{z\in Z_x}\P(H_z)
 \le 2C_d\alpha_0^2\e^{-c\mu}+CC'\alpha_0^2\e^{-c'\alpha_0}
 \le\alpha_0^{-7}\le\alpha_0^{-\gamma(s)}.
\]
For the penultimate inequality, multiplication by $\alpha_0^7$ leaves a factor $\alpha_0^9=\mu^{45}$ in each term, and both products tend to zero. The last inequality uses $\gamma(s)\le7$. Taking the suprema over $x$ and $\Delta$ proves \eqref{eq:dense-induction} at the initial scale once we establish \eqref{eq:dense-initial-inclusion}--\eqref{eq:dense-lower-occupied}.

\emph{Proof of \eqref{eq:dense-initial-inclusion}.} On $G^\Delta_x$, the coupling gives an injection from the points of~$X^\Delta$ in $\bar B(x,9\alpha_0)$ into~$Y$ with displacements at most~$\delta$. Match the points $p_i$ of a chain in $\mathcal I^\Delta(x,\alpha_0)$ to points $y_i$ of $Y$ in their respective squares. The displacement bound $|p_i-y_i|\le\delta$ gives
\[
 |y_{i+1}-y_i|\le |p_{i+1}-p_i|+2\delta<2(1+\delta),\qquad
 |y_1-x|\le\alpha_0+\delta,\qquad |y_m-x|>8\alpha_0-\delta .
\]
Thus, the disks of radius $1+\delta$ about the $y_i$ form an occupied connection. To bound its probability by a sum over deterministic starting points, let $z$ be the centre of the unit square $\mathcal Q(z)$ containing $y_1$. Then $|z-y_1|\le\sqrt2/2<1+\delta$, so $z$ lies in the first disk. Also, $|z-x|\le\alpha_0+2$ and $|y_m-z|>7\alpha_0-3>6\alpha_0$. Hence, $z\in Z_x$ and $H_z$ occurs, proving \eqref{eq:dense-initial-inclusion}.

\emph{Proof of \eqref{eq:dense-lower-window}.} We use half of the difference between $\theta'd^2$ and $\theta d^2$ for the prescribed lines. Indeed, for sufficiently large $\mu$, \eqref{eq:dense-means} gives
\[
 m_S\le\frac{\theta}{\mu}\Lambda(S)+\frac{\theta k_c\delta}{\mu}
     \le\frac{\theta}{\mu}\Lambda(S)+\frac{\theta'-\theta}{2}d^2.
\]
Hence, if $m_S>\theta'd^2$, then $\Lambda(S)>\mu(1+\varepsilon_-)d^2$, with $\varepsilon_-\coloneqq(\theta'-\theta)/(2\theta)>0$. As $|\mathscr S_x|\le C_d\alpha_0^2$ for a constant $C_d$ independent of $x$, \eqref{eq:dense-concentration} and a union bound give \eqref{eq:dense-lower-window}. The same constants work for every placement of the prescribed lines.

\emph{Proof of \eqref{eq:dense-lower-occupied}.} There are at most $C\alpha_0^2$ choices for $z$. The Poisson--Boolean model on $Y$ with radius $1+\delta$ is strictly subcritical by our choice of $\theta'$ and $\delta$. Its probability of an occupied connection from a fixed point to distance $6\alpha_0$ is at most $C'\e^{-c'\alpha_0}$ by Duminil-Copin, Raoufi, and Tassion~\cite[Theorems~1.2 and~1.4]{DRT20}. Their moment and tail assumptions hold for constant radii, after a fixed rescaling to a radius less than one. Summing over $Z_x$ proves \eqref{eq:dense-lower-occupied}.

\emph{Induction step.} Suppose now that \eqref{eq:dense-induction} holds at index $n$ for every $s\ge0$. As at the initial scale, the bound is trivial for $s>k_c$. Write $\alpha\coloneqq\alpha_n$, $M\coloneqq\alpha^4$, and fix $0\le s\le k_c$, $x\in\R^2$, and $|\Delta|\le s$. We recall how the circles in \cref{fig:circle-construction} determine the smaller crossings. For $1\le i\le a$, the candidate centres $x_i=x+\alpha k_i$ with $k_i\in K_i$ lie on the circle about $x$ of radius $M\beta_i\alpha$. Every point on the circle is within distance $\alpha/4$ of a candidate centre. Centres on different circles are separated by at least $D=7\alpha^5/(a-1)\ge36\alpha$. For a tuple $\boldsymbol k\in K_1\times\cdots\times K_a$ set
\[
 \mathcal R_i\coloneqq\bar B(x_i,9\alpha),\qquad
 \Delta_i\coloneqq\{\ell\in\Delta\colon\ell\cap\mathcal R_i\ne\varnothing\},
 \qquad s(k_i)\coloneqq|\Delta_i|.
\]
For each subset of $\Delta$ we use the same point processes on its lines. Since a crossing at $x_i$ depends only on the points in $\mathcal R_i$, deleting the prescribed lines outside $\Delta_i$ leaves this crossing unchanged.

We will establish the geometric inclusion
\begin{equation}\label{eq:dense-inclusion}
 \mathcal I^\Delta(x,M\alpha)
 \subseteq\bigcup_{\boldsymbol k\in K_1\times\cdots\times K_a}
       \bigcap_{i=1}^{a}\mathcal I^{\Delta_i}(x_i,\alpha).
\end{equation}
and, for every tuple $\boldsymbol k$, the joint probability bound
\begin{equation}\label{eq:dense-joint}
 \P\Big(\bigcap_{i=1}^a\mathcal I^{\Delta_i}(x_i,\alpha)\Big)
 \le\e\prod_{i=1}^a\alpha^{-\gamma(s(k_i))}.
\end{equation}
The inclusion reduces the large crossing to joint crossings at the smaller scale; the probability bound controls the dependence due to lines meeting several disks. The remaining sum over tuples is bounded by the geometric estimate \eqref{sub:eq:geometric-sum}. Indeed, by a union bound and \eqref{eq:dense-joint},
\begin{align*}
 \P(\mathcal I^\Delta(x,\alpha_{n+1}))
 &\le\sum_{\boldsymbol k}\P\Big(\bigcap_{i=1}^a\mathcal I^{\Delta_i}(x_i,\alpha)\Big)
 \le\e\sum_{\boldsymbol k}\prod_{i=1}^a\alpha^{-\gamma(s(k_i))}\\
 &=\e\prod_{i=1}^a\sum_{k\in K_i}\alpha^{-\gamma(s(k))}
 \le\e\bar C_a\alpha^{-\xi}\alpha^{-5\gamma(s)}
 \le\alpha_{n+1}^{-\gamma(s)}.
\end{align*}
The sum factors because $s(k_i)$ depends only on $k_i$ for fixed $x,\Delta$. The product is exactly the one in \eqref{sub:eq:geometric-sum}: the circles, the disks, and the prescribed lines are unchanged. The last inequality uses \eqref{sub:eq:A3} and $\alpha_{n+1}=\alpha^5$. Taking the suprema over $x$ and $\Delta$ proves the induction step once we establish \eqref{eq:dense-inclusion} and \eqref{eq:dense-joint}.

\emph{Proof of \eqref{eq:dense-inclusion}.} Fix a chain $p_1,\ldots,p_m$ for the event on the left of \eqref{eq:dense-inclusion}. In the proof of \eqref{sub:eq:inclusion}, the only restriction on the path needed to choose the centres is the bound of three on its step lengths. Here the steps have length less than two. For $i<a$, the last chain point inside the closed disk of radius $M\beta_i\alpha$ about $x$ lies within distance two of the circle, hence within $2+\alpha/4\le\alpha$ of some $x_i$. The final point $p_m$ satisfies
\[
 |p_m-x_i|\ge |p_m-x|-|x_i-x|>(8-\beta_i)M\alpha\ge D>8\alpha.
\]
The part of the chain from the chosen point up to its first exit from $\bar B(x_i,8\alpha)$ gives $\mathcal I^{\Delta_i}(x_i,\alpha)$.

For the outermost circle the chain ends as soon as it crosses the circle. Here $8M\alpha<|p_m-x|<8M\alpha+2$, so we can choose $x_a$ with $|p_m-x_a|\le2+\alpha/4\le\alpha$. Follow the chain in reverse, starting at $p_m$. Since $|p_1-x_a|\ge8M\alpha-M\alpha=7M\alpha>8\alpha$, the reversed chain exits $\bar B(x_a,8\alpha)$. Stopping at this exit gives the last of the $a$ crossings. This proves \eqref{eq:dense-inclusion}.

\emph{Proof of \eqref{eq:dense-joint}.} Fix one tuple and write $\mathcal I_i\coloneqq\mathcal I^{\Delta_i}(x_i,\alpha)$. Let $\cS$ be the set of random lines meeting at least two of the disks $\mathcal R_i$, and put $N_{\cS}\coloneqq\#\cS$. We condition on the positions and directions of the lines in $\cS$, leaving their point processes random. The lines meeting just one disk form independent Poisson processes for different disks, also independent of $\cS$, by restriction on the space of line parameters. Their point processes are independent as well. A line in $\cS$ can contribute points to several disks, but the intervals it cuts out in these disks are disjoint because $D\ge36\alpha$. The Poisson process on that line has independent restrictions to those intervals. The same holds for any prescribed line meeting several disks. These observations give conditional independence of the $\mathcal I_i$ given $\cS$.

To apply the induction hypothesis in disk $i$, treat the shared lines meeting that disk as additional prescribed lines. Given $\cS$, the set
\[
 \widehat\Delta_i\coloneqq\Delta_i\cup\{\ell\in\cS\colon\ell\cap\mathcal R_i\ne\varnothing\}
 \quad\text{is fixed and satisfies}\quad
 |\widehat\Delta_i|\le s(k_i)+N_{\cS}.
\] Almost surely, no shared line coincides with a prescribed line, since the line intensity measure is diffuse. The point processes on the enlarged set have precisely the law required for prescribed lines. The remaining random lines in disk $i$ are restricted to those meeting this disk alone. Add an independent Poisson process on the complementary set of line parameters, with independent point processes on its lines. This gives a full Poisson line process without removing any point of the original crossing. Consequently,
\[
 \P\Big(\bigcap_{i=1}^a\mathcal I_i\,\Big|\,\cS\Big)
 =\prod_{i=1}^a\P(\mathcal I_i\,\lvert\,\cS)
 \le\prod_{i=1}^a I(s(k_i)+N_{\cS};\alpha)
 \le\prod_{i=1}^a\alpha^{-\gamma(s(k_i)+N_{\cS})}
 \le\alpha^{a\gamma_* N_{\cS}}\prod_{i=1}^a\alpha^{-\gamma(s(k_i))}.
\]
The induction hypothesis applies even when the enlarged set has more than $k_c$ lines, in which case the corresponding bound is one. The final inequality follows by summing $\gamma(u)-\gamma(u+1)\le\gamma_*$ over $N_{\cS}$ steps. At $u=k_c$, the decrease is exactly $\gamma_*$, so the same estimate holds across the cutoff.

Only the number of shared lines remains random in the last bound. The estimate for $N_{\cS}$ in the proof of \cref{sub:lem:joint} concerns the line process alone. For our disks it gives $\E N_{\cS}\le C_a\mu\alpha^{-3}$, and $N_{\cS}$ is Poisson. Since $a\gamma_*=2.75$, we obtain
\[
 \E[\alpha^{a\gamma_* N_{\cS}}]
 =\exp\{(\E N_{\cS})(\alpha^{a\gamma_*}-1)\}
 \le\exp(C_a\mu\alpha^{-1/4})\le\e
\]
by \eqref{sub:eq:A3}. Averaging the conditional bound proves \eqref{eq:dense-joint}.
\end{proof}

\section{Extensions and the decay of long connections}
\label{sec:extensions}
The recursion in \cref{prop:recursion} uses three facts: adding points cannot create a closed crossing; the crossing event $\cB(x,L)$ depends only on the points in a bounded window; and the directions of lines meeting two distant windows form a set of small angular measure. The initial estimate uses that four lines in the plane can enclose a square, and the percolation criterion uses planar duality. We discuss extensions to random radii, to higher dimensions, and to other directional distributions. \cref{rem:hyperplanes,rem:dense-lines} and \cref{sec:anisotropic} contain proof sketches. \cref{sec:subcritical-outlook} states the open question on the decay of long connections.

\subsection{Random radii}
\label{sec:random-radii}

Let $\varrho$ be a probability measure on $(0,\infty)$, and write $\bar\varrho(t)\coloneqq\varrho([t,\infty))$ for $t>0$. Conditionally on~$\cL$ and~$X_\lambda$, attach to each point $x\in X_\lambda$ an independent radius~$\rho_x$ with law~$\varrho$, and define $\lambda_c(\mu,\varrho)$ as in \eqref{eq:critical-intensity} with $\bigcup_{x\in X_\lambda}B(x,\rho_x)$ in place of~$\Xi_\lambda$. Fix $t>0$ with $\bar\varrho(t)>0$. By the marking and restriction theorems~\cite[Theorems~5.2 and~5.6]{LP17}, the points with $\rho_x\ge t$ form a Cox process with the law of $X_{\lambda\bar\varrho(t)}$, and the disks of radius~$t$ around them are contained in the occupied set. With the constant~$C$ of \cref{thm:main}, we obtain
\begin{equation}\label{eq:random-radii}
  \lambda_c(\mu,\varrho)\le C\inf\biggl\{\frac{1+\logp(1/(\mu t))}{t\,\bar\varrho(t)}\colon t>0,\ \bar\varrho(t)>0\biggr\}<\infty
\end{equation}
without any moment condition. If the radii are attached to the lines instead, so that all points on a line share one radius, then the same argument applies to the lines with radius at least~$t$, which form a Poisson line process with intensity $\mu\bar\varrho(t)$. The bound then holds with $1+\logp(1/(\mu t\bar\varrho(t)))$ in the numerator and $t$ in the denominator, so that the tail enters only through the logarithm. For bounded radii, \cref{sub:thm:main} and monotonicity give $\lambda_c(\mu,\varrho)>0$. As for the Poisson--Boolean model~\cite{Gou08}, a finite second moment is necessary for a subcritical phase. Indeed, the strong law of large numbers for the number of lines meeting $B(0,t/2)$ gives almost surely $\Lambda(B(0,t))\ge\mu t^2$ for all large~$t$. If $\int_{(0,\infty)}t^2\,\varrho(\d t)=\infty$, then for every $n\in\N$, conditionally on~$\cL$, the number of points $x\in X_\lambda$ with $\rho_x>\lVert x\rVert_2+n$ is Poisson with infinite mean, so the occupied set is almost surely~$\R^2$ for every $\lambda>0$. Whether a finite second moment is sufficient for unbounded radii remains open.

\subsection{Higher dimensions}
\label{sec:higher-dimensions}

Let $m\ge3$. In~$\R^m$, the points can lie on a stationary isotropic Poisson line process, with $\mu$ the expected line length per unit volume and $\lambda$ the point intensity per unit length, or on a stationary isotropic Poisson hyperplane process, with $\mu$ the expected surface area per unit volume and $\lambda$ the point intensity per unit $(m-1)$-dimensional volume. The occupied set is the union of the balls $B(x,r)\subseteq\R^m$ around the Cox points.

The multiscale argument carries over to both models with dimension-dependent constants $\tilde c_m,\widetilde C_m>0$, lattice spacing $h\coloneqq r/\lceil4\sqrt m\rceil$, and cubes $Q_L(x)\coloneqq x+[-L,L]^m$. In dimension $m\ge3$ we use exterior boundaries in place of planar rectangle duality. Write $G(L)$ for the existence of a finite nearest-neighbour connected open set in $Q_{2L}$ whose convex hull contains $Q_L$. If its open cluster is finite, the exterior boundary is closed and star-connected by Tim\'ar~\cite[Lemma~2]{Tim13}. Its convex hull contains that of the cluster: for every nonzero vector, a site maximising its scalar product with that vector has an outward neighbour in the exterior boundary. Hence, on $G(4L_0)$ such a boundary has maximum-norm diameter at least $8L_0$ and contains a closed crossing at the largest scale $L_n$ at most one eighth of its diameter. The possible centres are covered by $O(A_n^m)$ points of $L_n\Z^m$. A line or hyperplane meeting both $Q_{3L}(x)$ and $Q_{3L}(y)$ has its direction in a set of normalised measure at most $\widetilde C_mL/\lVert x-y\rVert_2$, which is at most $\widetilde C_m/A_n$ in the recursion. With $A$ large depending on~$m$, the recursion $q_{n+1}\le(6A_n+1)^{2m}q_n^2$ yields the conclusion of \cref{thm:main} as soon as $q_0\le\varepsilon(m)$ and $\P(G(4L_0))\ge1-\varepsilon(m)$ for a suitable $\varepsilon(m)>0$. The two models differ in the initial estimate.

\begin{remark}[Poisson hyperplanes]
\label[remark]{rem:hyperplanes}
For hyperplanes, the polygon of \cref{sec:initial} becomes a polytope~$\Pi$ with $Q_{1.3L}\subseteq\interior \Pi\subseteq Q_{1.6L}$, bounded by $2m$ hyperplanes close to the faces of a cube. Each of the $2m$ families has intensity at least $\tilde c_m\mu L$. Within~$Q_{2L}$, each selected hyperplane splits into at most $\widetilde C_m(1+L/r)^{m-1}$ cells of diameter at most~$r/16$ and $(m-1)$-dimensional volume at least $\tilde c_mr^{m-1}$. If every cell contains a Cox point, then the tiles meeting~$\partial\Pi$ form a nearest-neighbour connected set of open sites that excludes closed star crossings. The analog of \cref{prop:initial} then reads
\begin{equation*}
  \max\bigl\{\P_E(\cB(0,L)),\ \P_E(G(L)^\c)\bigr\}\le \widetilde C_m\e^{-\tilde c_m\mu L}+\widetilde C_m(1+L/r)^{m-1}\e^{-\tilde c_m\lambda r^{m-1}}\,,
\end{equation*}
and the parameter choice in \eqref{eq:parameter-choice} leads to $\lambda_c\le \widetilde C_mr^{-(m-1)}[1+\logp(1/(\mu r))]$. Percolation holds almost surely by the mixing result of Hug and Schneider~\cite[Theorem~7.1.4]{HS24}.
\end{remark}

For lines in $\R^m$ with $m\ge3$, this construction fails. Almost surely, any two lines are disjoint, whereas blocking closed star crossings requires an $(m-1)$-dimensional surface of open sites. For dense lines, a union bound at a fixed scale suffices.

\begin{remark}[Dense lines in higher dimensions]
\label[remark]{rem:dense-lines}
Consider lines in~$\R^m$ with $m\ge3$. There is a constant $\widetilde C_m$ such that $\Xi_\lambda$ percolates almost surely whenever $\mu r^{m-1}\ge \widetilde C_m$ and $\lambda r\ge \widetilde C_m$. Indeed, choose $L_0\coloneqq r$. Under every~$\P_E$ with $E\in\cE_0$, the expected number of lines meeting $B(z,r/4)$ is at least $\tilde c_m\mu r^{m-1}$, and any such line has a chord of length at least $\sqrt3r/2$ in $B(z,r/2)$. Hence, a site is closed with probability at most $\exp(-\tilde c_m\mu r^{m-1})+\exp(-\sqrt3\lambda r/2)$, and a union bound over the at most~$\widetilde C_m$ sites in~$Q_{4r}$ gives both initial bounds. The line process is mixing by the covariance bound in the proof of Tykesson and Windisch~\cite[Lemma~3.3]{TW12}. The same zero--one argument as for \eqref{eq:percolation-zero-one} therefore gives almost sure percolation.
\end{remark}

Whether $\lambda_c(\mu,r)<\infty$ holds for lines in~$\R^m$, $m\ge3$, at every $\mu>0$ remains open. The environment does not exclude percolation, since the union of the cylinders $\ell+B(0,r)$, $\ell\in\cL$, is connected for every positive intensity~\cite{BT16}. We have not examined analogs of \cref{sub:thm:main} in higher dimensions.

\subsection{Other directional distributions}
\label{sec:anisotropic}

The proofs use isotropy in only a few places. Let $\vartheta$ be a probability measure on $[0,\pi)$ with a Lebesgue density bounded by $\bar f/\pi$ for some $\bar f\ge1$, and replace the intensity measure in \eqref{eq:line-intensity} by $\mu\,\vartheta(\d\theta)\,\d\varsigma$. Then \cref{sub:thm:main} remains true, with a function~$\lambda_0$ that also depends on~$\bar f$. Indeed, \cref{sec:subcritical} uses the directional distribution in two places only. The count $N_1(z)$ is Poisson with mean $2\mu$ for every~$\vartheta$, and in the proof of \cref{sub:lem:joint} the bound on $\E N_{\cS}$ is multiplied by~$\bar f$. For \cref{thm:main}, the zero--one law \eqref{eq:percolation-zero-one} and \cref{prop:recursion} extend. In \cref{prop:initial}, one can select lines with directions close to two non-parallel directions in the support of~$\vartheta$. They bound a quadrilateral close to a parallelogram, and the lattice geometry of \cref{sec:initial} has to be adapted to this shape. We expect that \cref{thm:main} extends in this way, with a constant depending on~$\vartheta$, but we have not written out this adaptation.

\subsection{Decay of long connections}
\label{sec:subcritical-outlook}

By \cref{sub:rem:all-scales,thm:unique-decay}, for small $\lambda$ the crossing probability at scale $R$ lies between $\exp(-C(\log R)^2)$ and $R^{-7}$ at unit radius. Its precise order, and its behaviour throughout the subcritical phase, remain open. The same question is open for the model of horizontal and vertical lines, where the corresponding lower bound is of order $\exp(-C\log R\,\log\log R)$~\cite[Proposition~1.5]{JJV23}.

\appendix
\crefalias{section}{appendix}
\section{Choice of exponents for the subcritical proof}
\label{app:subcritical-parameters}

The parameters in \cref{sub:sec:induction} must make the sum over crossing centres small enough and control the effect of lines shared by the smaller disks. We explain how the chosen values meet these two requirements. With $M=\alpha^\kappa$, the target at the larger scale is $(M\alpha)^{-\gamma(s)}=\alpha^{-(1+\kappa)\gamma(s)}$.

Without prescribed lines, each of the $a$ circles has $O(M)$ candidate centres. The sum over tuples is therefore of order $(M\alpha^{-\gamma_0})^a$, which decays faster than the target if $a(\gamma_0-\kappa)>(1+\kappa)\gamma_0$.

For $0\le s\le k_c$, let $\tau_i$ count the prescribed lines nearly tangent to the $i$th circle. The disks that meet no prescribed line, meet only near-tangent prescribed lines, or meet a prescribed line that is not nearly tangent contribute at most constant multiples of $M\alpha^{-\gamma_0}$, $\tau_i\sqrt M\,\alpha^{-\gamma(\tau_i)}$, and $s\alpha^{-\gamma(s)}$, respectively. Each prescribed line is nearly tangent to at most one circle, so $\sum_i\tau_i\le s$. The largest of the three exponents is convex and non-decreasing in~$\tau_i$. Hence, the sum of these exponents is largest when one circle accounts for all $s$ near-tangencies.

A shared Poisson line costs a factor of at most $\alpha^{a\gamma_*}$ across the disks: the successive decreases of~$\gamma$ are at most~$\gamma_*$, including the drop to zero. Its intensity is of order $\mu\alpha^{1-\kappa}$, so a negative exponent requires $a\gamma_*<\kappa-1$. With $g=\gamma(s)$, the first line below gives the margin in the count of candidate centres, and the second gives the exponent for a shared line:
\begin{align}
\label{sub:eq:P1}
  24\min\{3,g\}+\min\{3,g-2\}-5g &\ge 0.2>\xi
       \qquad(\gamma_*\le g\le\gamma_0)\,,\\
\label{sub:eq:P3}
  1-\kappa+a\gamma_*&=-0.25\,.
\end{align}
The left side of \eqref{sub:eq:P1} is concave in~$g$ and has values $0.2$ and $40$ at the two endpoints. Equation~\eqref{sub:eq:P3} follows from $a\gamma_*=25\cdot0.11=2.75$. \Cref{tab:parameters} collects the main parameters of the subcritical proof.

\par\smallskip\noindent
\begin{minipage}{\linewidth}
  \centering
  \footnotesize
  \begin{tabular}{@{}>{\raggedright\arraybackslash}p{1.4cm}>{\raggedright\arraybackslash}p{6.3cm}>{\raggedright\arraybackslash}p{2.3cm}>{\raggedright\arraybackslash}p{3.4cm}@{}}
    \toprule
    Symbol & Meaning & Value & Introduced\\
    \midrule
    $a$ & number of smaller crossings per step & $25$ & \eqref{sub:eq:param}\\
    $\kappa$ & exponent of the scale ratio $M=\alpha^\kappa$ & $4$ & \eqref{sub:eq:param}\\
    $\alpha_n$ & scales & $\alpha_0^{5^n}$, $\alpha_0\ge40$ & \cref{sub:sec:setting}\\
    $\gamma_0$ & crossing exponent without prescribed lines & $7$ & \eqref{sub:eq:gamma}\\
    $\sigma$ & loss of exponent per prescribed line & $0.005$ & \eqref{sub:eq:gamma}\\
    $k_c$ & largest number of prescribed lines with a nontrivial bound & $1378$ & \eqref{sub:eq:gamma}\\
    $\gamma_*$ & smallest positive exponent, $\gamma(k_c)$ & $0.11$ & \eqref{sub:eq:param}\\
    $\xi$ & determines the factor $\alpha_n^{-\xi}$ in \eqref{sub:eq:A3} & $0.1$ & \eqref{sub:eq:param}\\
    $j$ & level of the induction & $j_0+k_c$ & proof of \cref{sub:thm:induction}\\
    $\lambda_0(\mu)$ & intensity below which all components are bounded & $1/(70(j-1))$ & proof of \cref{sub:thm:main}\\
    $\omega$ & independent Bernoulli field & density $1/48$ & \cref{sub:sec:setting}\\
    \bottomrule
  \end{tabular}
  \captionof{table}{Main parameters in the proof of \cref{sub:thm:main}.}
  \label{tab:parameters}
\end{minipage}
\par\smallskip

\section*{Acknowledgements}

BJ acknowledges the financial support of the Leibniz Association within the Leibniz Junior Research Group on Probabilistic Methods for Dynamic Communication Networks (DYCOMNET) as part of the Leibniz Competition (grant no.~J105/2020), of the Berlin Mathematics Research Centre MATH+ through the project EF-MA-Sys-2 on Information Flow \& Emergent Behaviour in Complex Networks, and of the Deutsche Forschungsgemeinschaft (DFG) through Project P27 within the SPP~2265.

\section*{Use of AI tools}

The simulations, proofs, computations, figures and the text of this paper were developed with substantial assistance from the AI systems Claude (Anthropic) and ChatGPT (OpenAI), in an interactive process directed by the authors. BJ used these systems through scientific licences provided by Anthropic and OpenAI, while CH used ChatGPT through a personal subscription.

\bibliographystyle{amsalpha-doi}
{\small\bibliography{references}}

\end{document}

%% file: figures/fig_model.tex
\begin{tikzpicture}[x=0.95cm,y=0.95cm]
  \begin{scope}
    \clip (0,0) rectangle (12.0,7.0);
    \draw[gray!55, thin] (12.931,3.038) -- (-0.450,6.078);
    \draw[gray!55, thin] (12.738,5.187) -- (-0.040,6.930);
    \draw[gray!55, thin] (8.149,-3.105) -- (1.438,-1.738);
    \draw[gray!55, thin] (9.952,-2.213) -- (3.714,10.059);
    \draw[gray!55, thin] (7.018,-3.371) -- (3.584,10.013);
    \draw[gray!55, thin] (1.051,-1.374) -- (-0.224,6.584);
    \draw[gray!55, thin] (12.200,6.631) -- (1.040,-1.363);
    \draw[gray!55, thin] (12.245,0.459) -- (11.112,8.203);
    \draw[gray!55, thin] (11.511,7.728) -- (8.776,-2.868);
    \fill[gray!25, opacity=0.75] (11.601,3.340) circle (0.5);
    \fill[retainedfill, opacity=0.75] (10.393,3.615) circle (0.5);
    \fill[retainedfill, opacity=0.75] (9.654,3.782) circle (0.5);
    \fill[retainedfill, opacity=0.75] (9.533,3.810) circle (0.5);
    \fill[retainedfill, opacity=0.75] (9.021,3.926) circle (0.5);
    \fill[retainedfill, opacity=0.75] (8.744,3.989) circle (0.5);
    \fill[retainedfill, opacity=0.75] (8.544,4.035) circle (0.5);
    \fill[retainedfill, opacity=0.75] (6.417,4.518) circle (0.5);
    \fill[gray!25, opacity=0.75] (2.466,5.415) circle (0.5);
    \fill[gray!25, opacity=0.75] (2.434,5.423) circle (0.5);
    \fill[gray!25, opacity=0.75] (1.064,5.734) circle (0.5);
    \fill[gray!25, opacity=0.75] (0.420,5.880) circle (0.5);
    \fill[gray!25, opacity=0.75] (0.086,5.956) circle (0.5);
    \fill[gray!25, opacity=0.75] (11.971,5.291) circle (0.5);
    \fill[gray!25, opacity=0.75] (11.870,5.305) circle (0.5);
    \fill[retainedfill, opacity=0.75] (10.837,5.446) circle (0.5);
    \fill[gray!25, opacity=0.75] (7.977,5.836) circle (0.5);
    \fill[retainedfill, opacity=0.75] (5.509,6.173) circle (0.5);
    \fill[retainedfill, opacity=0.75] (4.837,6.265) circle (0.5);
    \fill[retainedfill, opacity=0.75] (4.805,6.269) circle (0.5);
    \fill[retainedfill, opacity=0.75] (4.802,6.269) circle (0.5);
    \fill[retainedfill, opacity=0.75] (4.700,6.283) circle (0.5);
    \fill[gray!25, opacity=0.75] (2.697,6.557) circle (0.5);
    \fill[gray!25, opacity=0.75] (2.442,6.592) circle (0.5);
    \fill[gray!25, opacity=0.75] (2.119,6.636) circle (0.5);
    \fill[gray!25, opacity=0.75] (0.502,6.856) circle (0.5);
    \fill[gray!25, opacity=0.75] (0.235,6.893) circle (0.5);
    \fill[gray!25, opacity=0.75] (8.355,0.928) circle (0.5);
    \fill[retainedfill, opacity=0.75] (7.400,2.807) circle (0.5);
    \fill[retainedfill, opacity=0.75] (7.216,3.169) circle (0.5);
    \fill[retainedfill, opacity=0.75] (7.043,3.509) circle (0.5);
    \fill[retainedfill, opacity=0.75] (6.952,3.688) circle (0.5);
    \fill[retainedfill, opacity=0.75] (6.848,3.893) circle (0.5);
    \fill[retainedfill, opacity=0.75] (6.537,4.504) circle (0.5);
    \fill[retainedfill, opacity=0.75] (6.474,4.630) circle (0.5);
    \fill[retainedfill, opacity=0.75] (6.432,4.711) circle (0.5);
    \fill[retainedfill, opacity=0.75] (6.236,5.098) circle (0.5);
    \fill[retainedfill, opacity=0.75] (6.177,5.213) circle (0.5);
    \fill[retainedfill, opacity=0.75] (5.839,5.879) circle (0.5);
    \fill[retainedfill, opacity=0.75] (5.282,6.975) circle (0.5);
    \fill[gray!25, opacity=0.75] (6.033,0.466) circle (0.5);
    \fill[retainedfill, opacity=0.75] (5.605,2.137) circle (0.5);
    \fill[retainedfill, opacity=0.75] (5.474,2.644) circle (0.5);
    \fill[retainedfill, opacity=0.75] (5.311,3.282) circle (0.5);
    \fill[retainedfill, opacity=0.75] (5.299,3.327) circle (0.5);
    \fill[retainedfill, opacity=0.75] (5.180,3.792) circle (0.5);
    \fill[retainedfill, opacity=0.75] (5.070,4.220) circle (0.5);
    \fill[retainedfill, opacity=0.75] (4.979,4.575) circle (0.5);
    \fill[retainedfill, opacity=0.75] (4.882,4.952) circle (0.5);
    \fill[retainedfill, opacity=0.75] (4.726,5.561) circle (0.5);
    \fill[retainedfill, opacity=0.75] (4.589,6.096) circle (0.5);
    \fill[retainedfill, opacity=0.75] (4.470,6.562) circle (0.5);
    \fill[retainedfill, opacity=0.75] (4.437,6.687) circle (0.5);
    \fill[gray!25, opacity=0.75] (0.414,2.603) circle (0.5);
    \fill[gray!25, opacity=0.75] (0.339,3.071) circle (0.5);
    \fill[gray!25, opacity=0.75] (0.269,3.504) circle (0.5);
    \fill[gray!25, opacity=0.75] (0.205,3.908) circle (0.5);
    \fill[gray!25, opacity=0.75] (0.126,4.399) circle (0.5);
    \fill[gray!25, opacity=0.75] (0.059,4.817) circle (0.5);
    \fill[gray!25, opacity=0.75] (11.592,6.195) circle (0.5);
    \fill[retainedfill, opacity=0.75] (10.196,5.196) circle (0.5);
    \fill[retainedfill, opacity=0.75] (10.100,5.126) circle (0.5);
    \fill[retainedfill, opacity=0.75] (9.942,5.013) circle (0.5);
    \fill[retainedfill, opacity=0.75] (9.382,4.612) circle (0.5);
    \fill[retainedfill, opacity=0.75] (8.707,4.129) circle (0.5);
    \fill[retainedfill, opacity=0.75] (8.110,3.701) circle (0.5);
    \fill[retainedfill, opacity=0.75] (7.594,3.331) circle (0.5);
    \fill[retainedfill, opacity=0.75] (6.567,2.596) circle (0.5);
    \fill[retainedfill, opacity=0.75] (6.189,2.325) circle (0.5);
    \fill[retainedfill, opacity=0.75] (5.232,1.639) circle (0.5);
    \fill[gray!25, opacity=0.75] (3.327,0.275) circle (0.5);
    \fill[gray!25, opacity=0.75] (2.995,0.037) circle (0.5);
    \fill[gray!25, opacity=0.75] (11.755,3.806) circle (0.5);
    \fill[gray!25, opacity=0.75] (11.344,6.619) circle (0.5);
    \fill[gray!25, opacity=0.75] (11.309,6.857) circle (0.5);
    \fill[gray!25, opacity=0.75] (11.321,6.992) circle (0.5);
    \fill[gray!25, opacity=0.75] (9.874,1.387) circle (0.5);
    \fill[gray!70!black] (11.601,3.340) circle (0.045);
    \fill[retained] (10.393,3.615) circle (0.045);
    \fill[retained] (9.654,3.782) circle (0.045);
    \fill[retained] (9.533,3.810) circle (0.045);
    \fill[retained] (9.021,3.926) circle (0.045);
    \fill[retained] (8.744,3.989) circle (0.045);
    \fill[retained] (8.544,4.035) circle (0.045);
    \fill[retained] (6.417,4.518) circle (0.045);
    \fill[gray!70!black] (2.466,5.415) circle (0.045);
    \fill[gray!70!black] (2.434,5.423) circle (0.045);
    \fill[gray!70!black] (1.064,5.734) circle (0.045);
    \fill[gray!70!black] (0.420,5.880) circle (0.045);
    \fill[gray!70!black] (0.086,5.956) circle (0.045);
    \fill[gray!70!black] (11.971,5.291) circle (0.045);
    \fill[gray!70!black] (11.870,5.305) circle (0.045);
    \fill[retained] (10.837,5.446) circle (0.045);
    \fill[gray!70!black] (7.977,5.836) circle (0.045);
    \fill[retained] (5.509,6.173) circle (0.045);
    \fill[retained] (4.837,6.265) circle (0.045);
    \fill[retained] (4.805,6.269) circle (0.045);
    \fill[retained] (4.802,6.269) circle (0.045);
    \fill[retained] (4.700,6.283) circle (0.045);
    \fill[gray!70!black] (2.697,6.557) circle (0.045);
    \fill[gray!70!black] (2.442,6.592) circle (0.045);
    \fill[gray!70!black] (2.119,6.636) circle (0.045);
    \fill[gray!70!black] (0.502,6.856) circle (0.045);
    \fill[gray!70!black] (0.235,6.893) circle (0.045);
    \fill[gray!70!black] (8.355,0.928) circle (0.045);
    \fill[retained] (7.400,2.807) circle (0.045);
    \fill[retained] (7.216,3.169) circle (0.045);
    \fill[retained] (7.043,3.509) circle (0.045);
    \fill[retained] (6.952,3.688) circle (0.045);
    \fill[retained] (6.848,3.893) circle (0.045);
    \fill[retained] (6.537,4.504) circle (0.045);
    \fill[retained] (6.474,4.630) circle (0.045);
    \fill[retained] (6.432,4.711) circle (0.045);
    \fill[retained] (6.236,5.098) circle (0.045);
    \fill[retained] (6.177,5.213) circle (0.045);
    \fill[retained] (5.839,5.879) circle (0.045);
    \fill[retained] (5.282,6.975) circle (0.045);
    \fill[gray!70!black] (6.033,0.466) circle (0.045);
    \fill[retained] (5.605,2.137) circle (0.045);
    \fill[retained] (5.474,2.644) circle (0.045);
    \fill[retained] (5.311,3.282) circle (0.045);
    \fill[retained] (5.299,3.327) circle (0.045);
    \fill[retained] (5.180,3.792) circle (0.045);
    \fill[retained] (5.070,4.220) circle (0.045);
    \fill[retained] (4.979,4.575) circle (0.045);
    \fill[retained] (4.882,4.952) circle (0.045);
    \fill[retained] (4.726,5.561) circle (0.045);
    \fill[retained] (4.589,6.096) circle (0.045);
    \fill[retained] (4.470,6.562) circle (0.045);
    \fill[retained] (4.437,6.687) circle (0.045);
    \fill[gray!70!black] (0.414,2.603) circle (0.045);
    \fill[gray!70!black] (0.339,3.071) circle (0.045);
    \fill[gray!70!black] (0.269,3.504) circle (0.045);
    \fill[gray!70!black] (0.205,3.908) circle (0.045);
    \fill[gray!70!black] (0.126,4.399) circle (0.045);
    \fill[gray!70!black] (0.059,4.817) circle (0.045);
    \fill[gray!70!black] (11.592,6.195) circle (0.045);
    \fill[retained] (10.196,5.196) circle (0.045);
    \fill[retained] (10.100,5.126) circle (0.045);
    \fill[retained] (9.942,5.013) circle (0.045);
    \fill[retained] (9.382,4.612) circle (0.045);
    \fill[retained] (8.707,4.129) circle (0.045);
    \fill[retained] (8.110,3.701) circle (0.045);
    \fill[retained] (7.594,3.331) circle (0.045);
    \fill[retained] (6.567,2.596) circle (0.045);
    \fill[retained] (6.189,2.325) circle (0.045);
    \fill[retained] (5.232,1.639) circle (0.045);
    \fill[gray!70!black] (3.327,0.275) circle (0.045);
    \fill[gray!70!black] (2.995,0.037) circle (0.045);
    \fill[gray!70!black] (11.755,3.806) circle (0.045);
    \fill[gray!70!black] (11.344,6.619) circle (0.045);
    \fill[gray!70!black] (11.309,6.857) circle (0.045);
    \fill[gray!70!black] (11.321,6.992) circle (0.045);
    \fill[gray!70!black] (9.874,1.387) circle (0.045);
  \end{scope}
  \draw (0,0) rectangle (12.0,7.0);
\end{tikzpicture}

%% file: figures/fig_angular_deletion.tex
\begin{tikzpicture}[x=1.45cm,y=1.45cm,font=\small]
  \newcommand{\panel}[1]{%
    \begin{scope}
      \clip (-0.9,-0.75) rectangle (6.9,1.75);
      \draw[gray!45, thin] (1.8,-1) -- (3.6,2);
      \draw[gray!45, thin] (3.3,-1) -- (2.1,2);
      \foreach \ax/\ay/\bx/\by in {0.3/0/0.8/1, 0/0.2/1/0.9, 0.6/0/0.6/1,
          0.2/1/0.867/0, 5/0.1/5.9/1, 5.4/0/5.4/1, 5.5/1/5.833/0, 5/0.8/6/0.3}{%
        \coordinate (A) at (\ax,\ay); \coordinate (B) at (\bx,\by);
        \draw[retained!60, thin] ($(A)!-6!(B)$) -- ($(A)!7!(B)$);
        \foreach \t in {0.2,0.5,0.8}{%
          \fill[retainedfill, opacity=0.7] ($(A)!\t!(B)$) circle (0.11);
          \fill[retained] ($(A)!\t!(B)$) circle (0.03);
        }%
      }
      \ifnum#1=1
        \foreach \yc/\s in {0.3/0.05, 0.9/-0.12, 0.1/0.1, 0.7/0.03}{%
          \draw[deleted, dashed, thick] (-1,{\yc-\s}) -- (7,{\yc+7*\s});
          \foreach \x in {0.3,0.75,5.3,5.75}{%
            \fill[deleted!35, opacity=0.7] (\x,{\yc+\s*\x}) circle (0.11);
            \fill[deleted] (\x,{\yc+\s*\x}) circle (0.03);
          }%
        }
      \fi
    \end{scope}
    \draw[thick] (0,0) rectangle (1,1);
    \draw[thick] (5,0) rectangle (6,1);
    \node[below, fill=white, inner sep=1pt] at (0.5,-0.08) {window $1$};
    \node[below, fill=white, inner sep=1pt] at (5.5,-0.08) {window $2$};
  }
  \panel{1}
  \node[anchor=west] at (-0.9,1.6) {(a)};
  \begin{scope}[shift={(3,1.2)}]
    \fill[deleted!35] (0,0) -- (76:0.35) arc (76:104:0.35) -- cycle;
    \draw (0.35,0) arc (0:180:0.35) -- cycle;
    \node[font=\scriptsize] at (0,-0.15) {normal angles};
  \end{scope}
  \begin{scope}[shift={(0,-2.75)}]
    \panel{0}
    \node[anchor=west] at (-0.9,1.6) {(b)};
  \end{scope}
  \begin{scope}[shift={(0,-3.75)}]
    \draw[retained, thin] (0.4,0) -- (1.1,0); \fill[retained] (0.75,0) circle (0.03);
    \node[anchor=west] at (1.15,0) {remaining lines and points};
    \draw[deleted, dashed, thick] (4.3,0) -- (5.0,0); \fill[deleted] (4.65,0) circle (0.03);
    \node[anchor=west] at (5.05,0) {deleted lines and points};
  \end{scope}
\end{tikzpicture}

%% file: figures/fig_rectangles.tex
\begin{tikzpicture}[x=0.88cm,y=0.68cm,>=stealth,font=\small]
 \fill[retained!7] (0,-2) rectangle (8,2);
 \draw[gray] (0,-2) rectangle (8,2);
 \fill[retained!12] (0,-1) rectangle (4,1);
 \draw[retained!80!black] (0,-1) rectangle (4,1);
 \fill[deleted!20] (2,-2) rectangle (3,2);
 \draw[deleted] (2,-2) rectangle (3,2);
 \draw[retained!90!black,very thick] (0,0.28)--(0.7,0.28)--(0.7,-0.1)--(1.4,-0.1)--(1.4,0.48)--(2.5,0.48)--(2.5,0.12)--(3.4,0.12)--(3.4,0.55)--(4,0.55);
 \draw[retained!90!black,very thick,dashed] (0,-1.45)--(1.25,-1.45)--(1.25,-1.2)--(2.7,-1.2)--(2.7,-1.58)--(4.4,-1.58)--(4.4,-0.55)--(5.3,-0.55)--(5.3,0.8)--(6.6,0.8)--(6.6,0.28)--(8,0.28);
 \draw[deleted,very thick] (2.35,-2)--(2.35,-0.75)--(2.7,-0.75)--(2.7,0.85)--(2.2,0.85)--(2.2,2);
 \node[anchor=west,retained!80!black] at (0.05,0.82) {$H(t)$};
 \node[anchor=west,retained!80!black] at (5.0,1.58) {$H(2t)$};
 \node[above,deleted!80!black] at (2.5,2) {$V(t)$};
 \foreach \x/\lab in {0/0,2/2t,3/3t,4/4t,8/8t}{
  \draw[gray] (\x,-2)--(\x,-2.13) node[below,black] {$\lab$};
 }
 \node[left] at (0,2) {$2t$};
 \node[left] at (0,1) {$t$};
 \node[left] at (0,-1) {$-t$};
 \node[left] at (0,-2) {$-2t$};
\end{tikzpicture}

%% file: figures/fig_recursion.tex
\begin{tikzpicture}[x=0.4cm,y=0.4cm]
  \begin{scope}
    \clip (-14.5,-13) rectangle (15.5,15.5);
    \foreach \i in {-18,...,18} \foreach \j in {-18,...,18} \fill[gray!45] (\i,\j) circle (0.06);
  \end{scope}
  \node[anchor=south west, font=\small] at (-6,-6) {$Q_R$};
  \node[anchor=south west, font=\small] at (-12,-12) {$Q_{2R}$};
  \fill[retainedfill!45] (3.0,2.0) rectangle (9.0,8.0);
  \fill[retainedfill!45] (9.0,7.0) rectangle (15.0,13.0);
  \draw[thick] (-6,-6) rectangle (6,6);
  \draw[thick] (-12,-12) rectangle (12,12);
  \draw[gray, dashed] (3.0,2.0) rectangle (9.0,8.0);
  \draw[retained] (4.0,3.0) rectangle (8.0,7.0);
  \draw[retained] (5.0,4.0) rectangle (7.0,6.0);
  \fill[retained] (6.0,5.0) circle (0.18) node[above right=-2pt, font=\small] {$x$};
  \draw[gray, dashed] (9.0,7.0) rectangle (15.0,13.0);
  \draw[retained] (10.0,8.0) rectangle (14.0,12.0);
  \draw[retained] (11.0,9.0) rectangle (13.0,11.0);
  \fill[retained] (12.0,10.0) circle (0.18) node[below right=-2pt, font=\small] {$y$};
  \draw[deleted, densely dashed, thick] (-3.000,-1.500) -- (-1.000,0.500) -- (1.500,0.000) -- (2.500,2.500) -- (4.500,3.000) -- (5.000,4.500) -- (6.000,4.600) -- (7.200,5.600) -- (7.600,7.400) -- (9.400,8.000) -- (10.200,9.600) -- (11.200,10.000) -- (12.000,10.300);
  \draw[deleted, line width=1.6pt] (6.000,4.600) -- (7.200,5.600) -- (7.511,7.000);
  \draw[deleted, line width=1.6pt] (12.000,10.300) -- (11.200,10.000) -- (10.200,9.600) -- (10.000,9.200);
  \fill[black] (6.000,4.600) circle (0.2) node[below left=-2pt, font=\small] {$z_{\mathrm{in}}$};
  \fill[black] (12.000,10.300) circle (0.2) node[above left=-1pt, font=\small] {$z_{\mathrm{out}}$};
  \node[font=\scriptsize, anchor=north] at (6.000,2.000) {$Q_{3L}(x)$};
  \node[font=\scriptsize, anchor=south] at (12.000,13.000) {$Q_{3L}(y)$};
\end{tikzpicture}

%% file: figures/fig_polygon.tex
\begin{tikzpicture}[x=2.1cm,y=2.1cm]
  \fill[retainedfill!55] (-1.562,-1.438) rectangle ++(0.125,0.125);
  \fill[retainedfill!55] (-1.562,-1.312) rectangle ++(0.125,0.125);
  \fill[retainedfill!55] (-1.562,-1.188) rectangle ++(0.125,0.125);
  \fill[retainedfill!55] (-1.562,-1.062) rectangle ++(0.125,0.125);
  \fill[retainedfill!55] (-1.562,-0.938) rectangle ++(0.125,0.125);
  \fill[retainedfill!55] (-1.562,-0.812) rectangle ++(0.125,0.125);
  \fill[retainedfill!55] (-1.562,-0.688) rectangle ++(0.125,0.125);
  \fill[retainedfill!55] (-1.562,-0.562) rectangle ++(0.125,0.125);
  \fill[retainedfill!55] (-1.562,-0.438) rectangle ++(0.125,0.125);
  \fill[retainedfill!55] (-1.438,-1.438) rectangle ++(0.125,0.125);
  \fill[retainedfill!55] (-1.438,-0.438) rectangle ++(0.125,0.125);
  \fill[retainedfill!55] (-1.438,-0.312) rectangle ++(0.125,0.125);
  \fill[retainedfill!55] (-1.438,-0.188) rectangle ++(0.125,0.125);
  \fill[retainedfill!55] (-1.438,-0.062) rectangle ++(0.125,0.125);
  \fill[retainedfill!55] (-1.438,0.062) rectangle ++(0.125,0.125);
  \fill[retainedfill!55] (-1.438,0.188) rectangle ++(0.125,0.125);
  \fill[retainedfill!55] (-1.438,0.312) rectangle ++(0.125,0.125);
  \fill[retainedfill!55] (-1.438,0.438) rectangle ++(0.125,0.125);
  \fill[retainedfill!55] (-1.438,0.562) rectangle ++(0.125,0.125);
  \fill[retainedfill!55] (-1.438,0.688) rectangle ++(0.125,0.125);
  \fill[retainedfill!55] (-1.438,0.812) rectangle ++(0.125,0.125);
  \fill[retainedfill!55] (-1.438,0.938) rectangle ++(0.125,0.125);
  \fill[retainedfill!55] (-1.438,1.062) rectangle ++(0.125,0.125);
  \fill[retainedfill!55] (-1.438,1.188) rectangle ++(0.125,0.125);
  \fill[retainedfill!55] (-1.438,1.312) rectangle ++(0.125,0.125);
  \fill[retainedfill!55] (-1.312,-1.438) rectangle ++(0.125,0.125);
  \fill[retainedfill!55] (-1.312,1.312) rectangle ++(0.125,0.125);
  \fill[retainedfill!55] (-1.188,-1.438) rectangle ++(0.125,0.125);
  \fill[retainedfill!55] (-1.188,1.312) rectangle ++(0.125,0.125);
  \fill[retainedfill!55] (-1.062,-1.438) rectangle ++(0.125,0.125);
  \fill[retainedfill!55] (-1.062,1.312) rectangle ++(0.125,0.125);
  \fill[retainedfill!55] (-0.938,-1.438) rectangle ++(0.125,0.125);
  \fill[retainedfill!55] (-0.938,1.312) rectangle ++(0.125,0.125);
  \fill[retainedfill!55] (-0.812,-1.438) rectangle ++(0.125,0.125);
  \fill[retainedfill!55] (-0.812,1.312) rectangle ++(0.125,0.125);
  \fill[retainedfill!55] (-0.688,-1.438) rectangle ++(0.125,0.125);
  \fill[retainedfill!55] (-0.688,1.312) rectangle ++(0.125,0.125);
  \fill[retainedfill!55] (-0.562,-1.438) rectangle ++(0.125,0.125);
  \fill[retainedfill!55] (-0.562,1.312) rectangle ++(0.125,0.125);
  \fill[retainedfill!55] (-0.438,-1.438) rectangle ++(0.125,0.125);
  \fill[retainedfill!55] (-0.438,1.312) rectangle ++(0.125,0.125);
  \fill[retainedfill!55] (-0.312,-1.438) rectangle ++(0.125,0.125);
  \fill[retainedfill!55] (-0.312,1.312) rectangle ++(0.125,0.125);
  \fill[retainedfill!55] (-0.312,1.438) rectangle ++(0.125,0.125);
  \fill[retainedfill!55] (-0.188,-1.438) rectangle ++(0.125,0.125);
  \fill[retainedfill!55] (-0.188,1.438) rectangle ++(0.125,0.125);
  \fill[retainedfill!55] (-0.062,-1.438) rectangle ++(0.125,0.125);
  \fill[retainedfill!55] (-0.062,1.438) rectangle ++(0.125,0.125);
  \fill[retainedfill!55] (0.062,-1.438) rectangle ++(0.125,0.125);
  \fill[retainedfill!55] (0.062,1.438) rectangle ++(0.125,0.125);
  \fill[retainedfill!55] (0.188,-1.562) rectangle ++(0.125,0.125);
  \fill[retainedfill!55] (0.188,-1.438) rectangle ++(0.125,0.125);
  \fill[retainedfill!55] (0.188,1.438) rectangle ++(0.125,0.125);
  \fill[retainedfill!55] (0.312,-1.562) rectangle ++(0.125,0.125);
  \fill[retainedfill!55] (0.312,1.438) rectangle ++(0.125,0.125);
  \fill[retainedfill!55] (0.438,-1.562) rectangle ++(0.125,0.125);
  \fill[retainedfill!55] (0.438,1.438) rectangle ++(0.125,0.125);
  \fill[retainedfill!55] (0.562,-1.562) rectangle ++(0.125,0.125);
  \fill[retainedfill!55] (0.562,1.438) rectangle ++(0.125,0.125);
  \fill[retainedfill!55] (0.688,-1.562) rectangle ++(0.125,0.125);
  \fill[retainedfill!55] (0.688,1.438) rectangle ++(0.125,0.125);
  \fill[retainedfill!55] (0.812,-1.562) rectangle ++(0.125,0.125);
  \fill[retainedfill!55] (0.812,1.438) rectangle ++(0.125,0.125);
  \fill[retainedfill!55] (0.938,-1.562) rectangle ++(0.125,0.125);
  \fill[retainedfill!55] (0.938,1.438) rectangle ++(0.125,0.125);
  \fill[retainedfill!55] (1.062,-1.562) rectangle ++(0.125,0.125);
  \fill[retainedfill!55] (1.062,1.438) rectangle ++(0.125,0.125);
  \fill[retainedfill!55] (1.188,-1.562) rectangle ++(0.125,0.125);
  \fill[retainedfill!55] (1.188,1.438) rectangle ++(0.125,0.125);
  \fill[retainedfill!55] (1.312,-1.562) rectangle ++(0.125,0.125);
  \fill[retainedfill!55] (1.312,0.812) rectangle ++(0.125,0.125);
  \fill[retainedfill!55] (1.312,0.938) rectangle ++(0.125,0.125);
  \fill[retainedfill!55] (1.312,1.062) rectangle ++(0.125,0.125);
  \fill[retainedfill!55] (1.312,1.188) rectangle ++(0.125,0.125);
  \fill[retainedfill!55] (1.312,1.312) rectangle ++(0.125,0.125);
  \fill[retainedfill!55] (1.312,1.438) rectangle ++(0.125,0.125);
  \fill[retainedfill!55] (1.438,-1.562) rectangle ++(0.125,0.125);
  \fill[retainedfill!55] (1.438,-1.438) rectangle ++(0.125,0.125);
  \fill[retainedfill!55] (1.438,-1.312) rectangle ++(0.125,0.125);
  \fill[retainedfill!55] (1.438,-1.188) rectangle ++(0.125,0.125);
  \fill[retainedfill!55] (1.438,-1.062) rectangle ++(0.125,0.125);
  \fill[retainedfill!55] (1.438,-0.938) rectangle ++(0.125,0.125);
  \fill[retainedfill!55] (1.438,-0.812) rectangle ++(0.125,0.125);
  \fill[retainedfill!55] (1.438,-0.688) rectangle ++(0.125,0.125);
  \fill[retainedfill!55] (1.438,-0.562) rectangle ++(0.125,0.125);
  \fill[retainedfill!55] (1.438,-0.438) rectangle ++(0.125,0.125);
  \fill[retainedfill!55] (1.438,-0.312) rectangle ++(0.125,0.125);
  \fill[retainedfill!55] (1.438,-0.188) rectangle ++(0.125,0.125);
  \fill[retainedfill!55] (1.438,-0.062) rectangle ++(0.125,0.125);
  \fill[retainedfill!55] (1.438,0.062) rectangle ++(0.125,0.125);
  \fill[retainedfill!55] (1.438,0.188) rectangle ++(0.125,0.125);
  \fill[retainedfill!55] (1.438,0.312) rectangle ++(0.125,0.125);
  \fill[retainedfill!55] (1.438,0.438) rectangle ++(0.125,0.125);
  \fill[retainedfill!55] (1.438,0.562) rectangle ++(0.125,0.125);
  \fill[retainedfill!55] (1.438,0.688) rectangle ++(0.125,0.125);
  \fill[retainedfill!55] (1.438,0.812) rectangle ++(0.125,0.125);
  \draw[retained!50, very thin] (-1.562,-1.438) rectangle ++(0.125,0.125);
  \draw[retained!50, very thin] (-1.562,-1.312) rectangle ++(0.125,0.125);
  \draw[retained!50, very thin] (-1.562,-1.188) rectangle ++(0.125,0.125);
  \draw[retained!50, very thin] (-1.562,-1.062) rectangle ++(0.125,0.125);
  \draw[retained!50, very thin] (-1.562,-0.938) rectangle ++(0.125,0.125);
  \draw[retained!50, very thin] (-1.562,-0.812) rectangle ++(0.125,0.125);
  \draw[retained!50, very thin] (-1.562,-0.688) rectangle ++(0.125,0.125);
  \draw[retained!50, very thin] (-1.562,-0.562) rectangle ++(0.125,0.125);
  \draw[retained!50, very thin] (-1.562,-0.438) rectangle ++(0.125,0.125);
  \draw[retained!50, very thin] (-1.438,-1.438) rectangle ++(0.125,0.125);
  \draw[retained!50, very thin] (-1.438,-0.438) rectangle ++(0.125,0.125);
  \draw[retained!50, very thin] (-1.438,-0.312) rectangle ++(0.125,0.125);
  \draw[retained!50, very thin] (-1.438,-0.188) rectangle ++(0.125,0.125);
  \draw[retained!50, very thin] (-1.438,-0.062) rectangle ++(0.125,0.125);
  \draw[retained!50, very thin] (-1.438,0.062) rectangle ++(0.125,0.125);
  \draw[retained!50, very thin] (-1.438,0.188) rectangle ++(0.125,0.125);
  \draw[retained!50, very thin] (-1.438,0.312) rectangle ++(0.125,0.125);
  \draw[retained!50, very thin] (-1.438,0.438) rectangle ++(0.125,0.125);
  \draw[retained!50, very thin] (-1.438,0.562) rectangle ++(0.125,0.125);
  \draw[retained!50, very thin] (-1.438,0.688) rectangle ++(0.125,0.125);
  \draw[retained!50, very thin] (-1.438,0.812) rectangle ++(0.125,0.125);
  \draw[retained!50, very thin] (-1.438,0.938) rectangle ++(0.125,0.125);
  \draw[retained!50, very thin] (-1.438,1.062) rectangle ++(0.125,0.125);
  \draw[retained!50, very thin] (-1.438,1.188) rectangle ++(0.125,0.125);
  \draw[retained!50, very thin] (-1.438,1.312) rectangle ++(0.125,0.125);
  \draw[retained!50, very thin] (-1.312,-1.438) rectangle ++(0.125,0.125);
  \draw[retained!50, very thin] (-1.312,1.312) rectangle ++(0.125,0.125);
  \draw[retained!50, very thin] (-1.188,-1.438) rectangle ++(0.125,0.125);
  \draw[retained!50, very thin] (-1.188,1.312) rectangle ++(0.125,0.125);
  \draw[retained!50, very thin] (-1.062,-1.438) rectangle ++(0.125,0.125);
  \draw[retained!50, very thin] (-1.062,1.312) rectangle ++(0.125,0.125);
  \draw[retained!50, very thin] (-0.938,-1.438) rectangle ++(0.125,0.125);
  \draw[retained!50, very thin] (-0.938,1.312) rectangle ++(0.125,0.125);
  \draw[retained!50, very thin] (-0.812,-1.438) rectangle ++(0.125,0.125);
  \draw[retained!50, very thin] (-0.812,1.312) rectangle ++(0.125,0.125);
  \draw[retained!50, very thin] (-0.688,-1.438) rectangle ++(0.125,0.125);
  \draw[retained!50, very thin] (-0.688,1.312) rectangle ++(0.125,0.125);
  \draw[retained!50, very thin] (-0.562,-1.438) rectangle ++(0.125,0.125);
  \draw[retained!50, very thin] (-0.562,1.312) rectangle ++(0.125,0.125);
  \draw[retained!50, very thin] (-0.438,-1.438) rectangle ++(0.125,0.125);
  \draw[retained!50, very thin] (-0.438,1.312) rectangle ++(0.125,0.125);
  \draw[retained!50, very thin] (-0.312,-1.438) rectangle ++(0.125,0.125);
  \draw[retained!50, very thin] (-0.312,1.312) rectangle ++(0.125,0.125);
  \draw[retained!50, very thin] (-0.312,1.438) rectangle ++(0.125,0.125);
  \draw[retained!50, very thin] (-0.188,-1.438) rectangle ++(0.125,0.125);
  \draw[retained!50, very thin] (-0.188,1.438) rectangle ++(0.125,0.125);
  \draw[retained!50, very thin] (-0.062,-1.438) rectangle ++(0.125,0.125);
  \draw[retained!50, very thin] (-0.062,1.438) rectangle ++(0.125,0.125);
  \draw[retained!50, very thin] (0.062,-1.438) rectangle ++(0.125,0.125);
  \draw[retained!50, very thin] (0.062,1.438) rectangle ++(0.125,0.125);
  \draw[retained!50, very thin] (0.188,-1.562) rectangle ++(0.125,0.125);
  \draw[retained!50, very thin] (0.188,-1.438) rectangle ++(0.125,0.125);
  \draw[retained!50, very thin] (0.188,1.438) rectangle ++(0.125,0.125);
  \draw[retained!50, very thin] (0.312,-1.562) rectangle ++(0.125,0.125);
  \draw[retained!50, very thin] (0.312,1.438) rectangle ++(0.125,0.125);
  \draw[retained!50, very thin] (0.438,-1.562) rectangle ++(0.125,0.125);
  \draw[retained!50, very thin] (0.438,1.438) rectangle ++(0.125,0.125);
  \draw[retained!50, very thin] (0.562,-1.562) rectangle ++(0.125,0.125);
  \draw[retained!50, very thin] (0.562,1.438) rectangle ++(0.125,0.125);
  \draw[retained!50, very thin] (0.688,-1.562) rectangle ++(0.125,0.125);
  \draw[retained!50, very thin] (0.688,1.438) rectangle ++(0.125,0.125);
  \draw[retained!50, very thin] (0.812,-1.562) rectangle ++(0.125,0.125);
  \draw[retained!50, very thin] (0.812,1.438) rectangle ++(0.125,0.125);
  \draw[retained!50, very thin] (0.938,-1.562) rectangle ++(0.125,0.125);
  \draw[retained!50, very thin] (0.938,1.438) rectangle ++(0.125,0.125);
  \draw[retained!50, very thin] (1.062,-1.562) rectangle ++(0.125,0.125);
  \draw[retained!50, very thin] (1.062,1.438) rectangle ++(0.125,0.125);
  \draw[retained!50, very thin] (1.188,-1.562) rectangle ++(0.125,0.125);
  \draw[retained!50, very thin] (1.188,1.438) rectangle ++(0.125,0.125);
  \draw[retained!50, very thin] (1.312,-1.562) rectangle ++(0.125,0.125);
  \draw[retained!50, very thin] (1.312,0.812) rectangle ++(0.125,0.125);
  \draw[retained!50, very thin] (1.312,0.938) rectangle ++(0.125,0.125);
  \draw[retained!50, very thin] (1.312,1.062) rectangle ++(0.125,0.125);
  \draw[retained!50, very thin] (1.312,1.188) rectangle ++(0.125,0.125);
  \draw[retained!50, very thin] (1.312,1.312) rectangle ++(0.125,0.125);
  \draw[retained!50, very thin] (1.312,1.438) rectangle ++(0.125,0.125);
  \draw[retained!50, very thin] (1.438,-1.562) rectangle ++(0.125,0.125);
  \draw[retained!50, very thin] (1.438,-1.438) rectangle ++(0.125,0.125);
  \draw[retained!50, very thin] (1.438,-1.312) rectangle ++(0.125,0.125);
  \draw[retained!50, very thin] (1.438,-1.188) rectangle ++(0.125,0.125);
  \draw[retained!50, very thin] (1.438,-1.062) rectangle ++(0.125,0.125);
  \draw[retained!50, very thin] (1.438,-0.938) rectangle ++(0.125,0.125);
  \draw[retained!50, very thin] (1.438,-0.812) rectangle ++(0.125,0.125);
  \draw[retained!50, very thin] (1.438,-0.688) rectangle ++(0.125,0.125);
  \draw[retained!50, very thin] (1.438,-0.562) rectangle ++(0.125,0.125);
  \draw[retained!50, very thin] (1.438,-0.438) rectangle ++(0.125,0.125);
  \draw[retained!50, very thin] (1.438,-0.312) rectangle ++(0.125,0.125);
  \draw[retained!50, very thin] (1.438,-0.188) rectangle ++(0.125,0.125);
  \draw[retained!50, very thin] (1.438,-0.062) rectangle ++(0.125,0.125);
  \draw[retained!50, very thin] (1.438,0.062) rectangle ++(0.125,0.125);
  \draw[retained!50, very thin] (1.438,0.188) rectangle ++(0.125,0.125);
  \draw[retained!50, very thin] (1.438,0.312) rectangle ++(0.125,0.125);
  \draw[retained!50, very thin] (1.438,0.438) rectangle ++(0.125,0.125);
  \draw[retained!50, very thin] (1.438,0.562) rectangle ++(0.125,0.125);
  \draw[retained!50, very thin] (1.438,0.688) rectangle ++(0.125,0.125);
  \draw[retained!50, very thin] (1.438,0.812) rectangle ++(0.125,0.125);
  \draw[gray, dashed] (-1,-1) rectangle (1,1);
  \draw[gray, densely dotted] (-1.3,-1.3) rectangle (1.3,1.3);
  \draw[gray, densely dotted] (-1.6,-1.6) rectangle (1.6,1.6);
  \draw[thick] (-2,-2) rectangle (2,2);
  \draw[gray!80, thin] (-2.000,1.370) -- (2.000,1.530);
  \draw[gray!80, thin] (-2.000,-1.370) -- (2.000,-1.490);
  \draw[gray!80, thin] (1.540,-2.000) -- (1.400,2.000);
  \draw[gray!80, thin] (-1.510,-2.000) -- (-1.330,2.000);
  \draw[retained, very thick] (1.417,1.507) -- (1.522,-1.476) -- (-1.482,-1.386) -- (-1.357,1.396) -- cycle;
  \fill[black] (-1.985,1.371) circle (0.018);
  \fill[black] (-1.905,1.374) circle (0.018);
  \fill[black] (-1.854,1.376) circle (0.018);
  \fill[black] (-1.778,1.379) circle (0.018);
  \fill[black] (-1.715,1.381) circle (0.018);
  \fill[black] (-1.688,1.382) circle (0.018);
  \fill[black] (-1.630,1.385) circle (0.018);
  \fill[black] (-1.518,1.389) circle (0.018);
  \fill[black] (-1.492,1.390) circle (0.018);
  \fill[black] (-1.432,1.393) circle (0.018);
  \fill[black] (-1.323,1.397) circle (0.018);
  \fill[black] (-1.294,1.398) circle (0.018);
  \fill[black] (-1.210,1.402) circle (0.018);
  \fill[black] (-1.171,1.403) circle (0.018);
  \fill[black] (-1.099,1.406) circle (0.018);
  \fill[black] (-1.068,1.407) circle (0.018);
  \fill[black] (-0.976,1.411) circle (0.018);
  \fill[black] (-0.900,1.414) circle (0.018);
  \fill[black] (-0.860,1.416) circle (0.018);
  \fill[black] (-0.785,1.419) circle (0.018);
  \fill[black] (-0.728,1.421) circle (0.018);
  \fill[black] (-0.704,1.422) circle (0.018);
  \fill[black] (-0.599,1.426) circle (0.018);
  \fill[black] (-0.548,1.428) circle (0.018);
  \fill[black] (-0.505,1.430) circle (0.018);
  \fill[black] (-0.460,1.432) circle (0.018);
  \fill[black] (-0.347,1.436) circle (0.018);
  \fill[black] (-0.309,1.438) circle (0.018);
  \fill[black] (-0.233,1.441) circle (0.018);
  \fill[black] (-0.161,1.444) circle (0.018);
  \fill[black] (-0.110,1.446) circle (0.018);
  \fill[black] (-0.036,1.449) circle (0.018);
  \fill[black] (-0.006,1.450) circle (0.018);
  \fill[black] (0.080,1.453) circle (0.018);
  \fill[black] (0.120,1.455) circle (0.018);
  \fill[black] (0.211,1.458) circle (0.018);
  \fill[black] (0.269,1.461) circle (0.018);
  \fill[black] (0.283,1.461) circle (0.018);
  \fill[black] (0.347,1.464) circle (0.018);
  \fill[black] (0.413,1.467) circle (0.018);
  \fill[black] (0.521,1.471) circle (0.018);
  \fill[black] (0.550,1.472) circle (0.018);
  \fill[black] (0.623,1.475) circle (0.018);
  \fill[black] (0.665,1.477) circle (0.018);
  \fill[black] (0.739,1.480) circle (0.018);
  \fill[black] (0.793,1.482) circle (0.018);
  \fill[black] (0.852,1.484) circle (0.018);
  \fill[black] (0.928,1.487) circle (0.018);
  \fill[black] (0.990,1.490) circle (0.018);
  \fill[black] (1.071,1.493) circle (0.018);
  \fill[black] (1.119,1.495) circle (0.018);
  \fill[black] (1.196,1.498) circle (0.018);
  \fill[black] (1.253,1.500) circle (0.018);
  \fill[black] (1.323,1.503) circle (0.018);
  \fill[black] (1.364,1.505) circle (0.018);
  \fill[black] (1.395,1.506) circle (0.018);
  \fill[black] (1.499,1.510) circle (0.018);
  \fill[black] (1.567,1.513) circle (0.018);
  \fill[black] (1.625,1.515) circle (0.018);
  \fill[black] (1.666,1.517) circle (0.018);
  \fill[black] (1.736,1.519) circle (0.018);
  \fill[black] (1.767,1.521) circle (0.018);
  \fill[black] (1.867,1.525) circle (0.018);
  \fill[black] (1.912,1.526) circle (0.018);
  \fill[black] (1.956,1.528) circle (0.018);
  \fill[black] (-1.996,-1.370) circle (0.018);
  \fill[black] (-1.886,-1.373) circle (0.018);
  \fill[black] (-1.816,-1.376) circle (0.018);
  \fill[black] (-1.810,-1.376) circle (0.018);
  \fill[black] (-1.705,-1.379) circle (0.018);
  \fill[black] (-1.667,-1.380) circle (0.018);
  \fill[black] (-1.621,-1.381) circle (0.018);
  \fill[black] (-1.551,-1.383) circle (0.018);
  \fill[black] (-1.460,-1.386) circle (0.018);
  \fill[black] (-1.392,-1.388) circle (0.018);
  \fill[black] (-1.382,-1.389) circle (0.018);
  \fill[black] (-1.285,-1.391) circle (0.018);
  \fill[black] (-1.259,-1.392) circle (0.018);
  \fill[black] (-1.156,-1.395) circle (0.018);
  \fill[black] (-1.118,-1.396) circle (0.018);
  \fill[black] (-1.023,-1.399) circle (0.018);
  \fill[black] (-0.955,-1.401) circle (0.018);
  \fill[black] (-0.923,-1.402) circle (0.018);
  \fill[black] (-0.831,-1.405) circle (0.018);
  \fill[black] (-0.812,-1.406) circle (0.018);
  \fill[black] (-0.764,-1.407) circle (0.018);
  \fill[black] (-0.671,-1.410) circle (0.018);
  \fill[black] (-0.644,-1.411) circle (0.018);
  \fill[black] (-0.572,-1.413) circle (0.018);
  \fill[black] (-0.498,-1.415) circle (0.018);
  \fill[black] (-0.424,-1.417) circle (0.018);
  \fill[black] (-0.390,-1.418) circle (0.018);
  \fill[black] (-0.336,-1.420) circle (0.018);
  \fill[black] (-0.224,-1.423) circle (0.018);
  \fill[black] (-0.196,-1.424) circle (0.018);
  \fill[black] (-0.095,-1.427) circle (0.018);
  \fill[black] (-0.037,-1.429) circle (0.018);
  \fill[black] (-0.008,-1.430) circle (0.018);
  \fill[black] (0.059,-1.432) circle (0.018);
  \fill[black] (0.124,-1.434) circle (0.018);
  \fill[black] (0.193,-1.436) circle (0.018);
  \fill[black] (0.252,-1.438) circle (0.018);
  \fill[black] (0.311,-1.439) circle (0.018);
  \fill[black] (0.377,-1.441) circle (0.018);
  \fill[black] (0.458,-1.444) circle (0.018);
  \fill[black] (0.493,-1.445) circle (0.018);
  \fill[black] (0.550,-1.446) circle (0.018);
  \fill[black] (0.629,-1.449) circle (0.018);
  \fill[black] (0.661,-1.450) circle (0.018);
  \fill[black] (0.726,-1.452) circle (0.018);
  \fill[black] (0.829,-1.455) circle (0.018);
  \fill[black] (0.863,-1.456) circle (0.018);
  \fill[black] (0.926,-1.458) circle (0.018);
  \fill[black] (0.955,-1.459) circle (0.018);
  \fill[black] (1.041,-1.461) circle (0.018);
  \fill[black] (1.113,-1.463) circle (0.018);
  \fill[black] (1.140,-1.464) circle (0.018);
  \fill[black] (1.238,-1.467) circle (0.018);
  \fill[black] (1.300,-1.469) circle (0.018);
  \fill[black] (1.327,-1.470) circle (0.018);
  \fill[black] (1.423,-1.473) circle (0.018);
  \fill[black] (1.475,-1.474) circle (0.018);
  \fill[black] (1.549,-1.476) circle (0.018);
  \fill[black] (1.591,-1.478) circle (0.018);
  \fill[black] (1.674,-1.480) circle (0.018);
  \fill[black] (1.738,-1.482) circle (0.018);
  \fill[black] (1.755,-1.483) circle (0.018);
  \fill[black] (1.819,-1.485) circle (0.018);
  \fill[black] (1.919,-1.488) circle (0.018);
  \fill[black] (1.998,-1.490) circle (0.018);
  \fill[black] (1.539,-1.985) circle (0.018);
  \fill[black] (1.537,-1.910) circle (0.018);
  \fill[black] (1.534,-1.840) circle (0.018);
  \fill[black] (1.533,-1.796) circle (0.018);
  \fill[black] (1.531,-1.731) circle (0.018);
  \fill[black] (1.529,-1.673) circle (0.018);
  \fill[black] (1.526,-1.608) circle (0.018);
  \fill[black] (1.524,-1.533) circle (0.018);
  \fill[black] (1.522,-1.489) circle (0.018);
  \fill[black] (1.520,-1.423) circle (0.018);
  \fill[black] (1.517,-1.337) circle (0.018);
  \fill[black] (1.516,-1.321) circle (0.018);
  \fill[black] (1.513,-1.227) circle (0.018);
  \fill[black] (1.510,-1.155) circle (0.018);
  \fill[black] (1.509,-1.119) circle (0.018);
  \fill[black] (1.507,-1.063) circle (0.018);
  \fill[black] (1.504,-0.966) circle (0.018);
  \fill[black] (1.503,-0.939) circle (0.018);
  \fill[black] (1.501,-0.881) circle (0.018);
  \fill[black] (1.498,-0.804) circle (0.018);
  \fill[black] (1.495,-0.726) circle (0.018);
  \fill[black] (1.495,-0.701) circle (0.018);
  \fill[black] (1.492,-0.626) circle (0.018);
  \fill[black] (1.490,-0.564) circle (0.018);
  \fill[black] (1.487,-0.472) circle (0.018);
  \fill[black] (1.485,-0.435) circle (0.018);
  \fill[black] (1.482,-0.347) circle (0.018);
  \fill[black] (1.481,-0.328) circle (0.018);
  \fill[black] (1.479,-0.256) circle (0.018);
  \fill[black] (1.476,-0.175) circle (0.018);
  \fill[black] (1.473,-0.099) circle (0.018);
  \fill[black] (1.472,-0.065) circle (0.018);
  \fill[black] (1.471,-0.017) circle (0.018);
  \fill[black] (1.469,0.038) circle (0.018);
  \fill[black] (1.466,0.125) circle (0.018);
  \fill[black] (1.464,0.166) circle (0.018);
  \fill[black] (1.461,0.265) circle (0.018);
  \fill[black] (1.459,0.329) circle (0.018);
  \fill[black] (1.458,0.350) circle (0.018);
  \fill[black] (1.455,0.417) circle (0.018);
  \fill[black] (1.452,0.511) circle (0.018);
  \fill[black] (1.450,0.563) circle (0.018);
  \fill[black] (1.448,0.634) circle (0.018);
  \fill[black] (1.447,0.667) circle (0.018);
  \fill[black] (1.445,0.716) circle (0.018);
  \fill[black] (1.442,0.787) circle (0.018);
  \fill[black] (1.439,0.880) circle (0.018);
  \fill[black] (1.438,0.909) circle (0.018);
  \fill[black] (1.436,0.975) circle (0.018);
  \fill[black] (1.434,1.041) circle (0.018);
  \fill[black] (1.431,1.103) circle (0.018);
  \fill[black] (1.429,1.164) circle (0.018);
  \fill[black] (1.426,1.257) circle (0.018);
  \fill[black] (1.426,1.271) circle (0.018);
  \fill[black] (1.424,1.323) circle (0.018);
  \fill[black] (1.420,1.443) circle (0.018);
  \fill[black] (1.417,1.500) circle (0.018);
  \fill[black] (1.415,1.568) circle (0.018);
  \fill[black] (1.414,1.596) circle (0.018);
  \fill[black] (1.411,1.689) circle (0.018);
  \fill[black] (1.409,1.749) circle (0.018);
  \fill[black] (1.408,1.768) circle (0.018);
  \fill[black] (1.405,1.861) circle (0.018);
  \fill[black] (1.403,1.928) circle (0.018);
  \fill[black] (1.401,1.979) circle (0.018);
  \fill[black] (-1.509,-1.968) circle (0.018);
  \fill[black] (-1.506,-1.921) circle (0.018);
  \fill[black] (-1.504,-1.856) circle (0.018);
  \fill[black] (-1.501,-1.801) circle (0.018);
  \fill[black] (-1.499,-1.750) circle (0.018);
  \fill[black] (-1.495,-1.656) circle (0.018);
  \fill[black] (-1.493,-1.613) circle (0.018);
  \fill[black] (-1.488,-1.519) circle (0.018);
  \fill[black] (-1.488,-1.505) circle (0.018);
  \fill[black] (-1.483,-1.391) circle (0.018);
  \fill[black] (-1.480,-1.342) circle (0.018);
  \fill[black] (-1.477,-1.266) circle (0.018);
  \fill[black] (-1.474,-1.206) circle (0.018);
  \fill[black] (-1.472,-1.145) circle (0.018);
  \fill[black] (-1.470,-1.103) circle (0.018);
  \fill[black] (-1.468,-1.076) circle (0.018);
  \fill[black] (-1.464,-0.970) circle (0.018);
  \fill[black] (-1.462,-0.943) circle (0.018);
  \fill[black] (-1.459,-0.874) circle (0.018);
  \fill[black] (-1.456,-0.790) circle (0.018);
  \fill[black] (-1.453,-0.737) circle (0.018);
  \fill[black] (-1.451,-0.682) circle (0.018);
  \fill[black] (-1.446,-0.588) circle (0.018);
  \fill[black] (-1.445,-0.547) circle (0.018);
  \fill[black] (-1.443,-0.502) circle (0.018);
  \fill[black] (-1.440,-0.446) circle (0.018);
  \fill[black] (-1.436,-0.347) circle (0.018);
  \fill[black] (-1.434,-0.309) circle (0.018);
  \fill[black] (-1.430,-0.229) circle (0.018);
  \fill[black] (-1.429,-0.194) circle (0.018);
  \fill[black] (-1.426,-0.142) circle (0.018);
  \fill[black] (-1.423,-0.059) circle (0.018);
  \fill[black] (-1.419,0.019) circle (0.018);
  \fill[black] (-1.418,0.041) circle (0.018);
  \fill[black] (-1.414,0.141) circle (0.018);
  \fill[black] (-1.411,0.211) circle (0.018);
  \fill[black] (-1.408,0.265) circle (0.018);
  \fill[black] (-1.405,0.328) circle (0.018);
  \fill[black] (-1.405,0.339) circle (0.018);
  \fill[black] (-1.400,0.439) circle (0.018);
  \fill[black] (-1.397,0.515) circle (0.018);
  \fill[black] (-1.396,0.526) circle (0.018);
  \fill[black] (-1.393,0.601) circle (0.018);
  \fill[black] (-1.390,0.663) circle (0.018);
  \fill[black] (-1.387,0.740) circle (0.018);
  \fill[black] (-1.384,0.795) circle (0.018);
  \fill[black] (-1.381,0.860) circle (0.018);
  \fill[black] (-1.378,0.940) circle (0.018);
  \fill[black] (-1.377,0.954) circle (0.018);
  \fill[black] (-1.374,1.019) circle (0.018);
  \fill[black] (-1.371,1.085) circle (0.018);
  \fill[black] (-1.368,1.146) circle (0.018);
  \fill[black] (-1.366,1.204) circle (0.018);
  \fill[black] (-1.361,1.322) circle (0.018);
  \fill[black] (-1.358,1.376) circle (0.018);
  \fill[black] (-1.357,1.390) circle (0.018);
  \fill[black] (-1.354,1.477) circle (0.018);
  \fill[black] (-1.351,1.527) circle (0.018);
  \fill[black] (-1.349,1.589) circle (0.018);
  \fill[black] (-1.346,1.652) circle (0.018);
  \fill[black] (-1.342,1.732) circle (0.018);
  \fill[black] (-1.339,1.790) circle (0.018);
  \fill[black] (-1.337,1.838) circle (0.018);
  \fill[black] (-1.335,1.889) circle (0.018);
  \fill[black] (-1.332,1.959) circle (0.018);
  \node[font=\small, fill=white, inner sep=1pt] at (0,0) {$Q_L$};
  \node[font=\small, fill=white, inner sep=1pt] at (0,0.7) {$\Pi$};
  \node[font=\small, anchor=north east] at (2,2) {$Q_{2L}$};
  \node[font=\scriptsize, anchor=south west, fill=white, inner sep=1pt] at (-1.3,-1.27) {$Q_{1.3L}$};
  \node[font=\scriptsize, anchor=south west, fill=white, inner sep=1pt] at (-1.6,-1.97) {$Q_{1.6L}$};
  \node[font=\small, anchor=west] at (2.02,1.53) {$\mathcal F_{\uparrow}$};
  \node[font=\small, anchor=west] at (2.02,-1.49) {$\mathcal F_{\downarrow}$};
  \node[font=\small, anchor=south] at (1.40,2.02) {$\mathcal F_{\rightarrow}$};
  \node[font=\small, anchor=south] at (-1.33,2.02) {$\mathcal F_{\leftarrow}$};
\end{tikzpicture}

%% file: figures/fig_crossing_disks.tex
\begin{tikzpicture}
  \begin{scope}[x=0.4cm,y=0.4cm]
    \foreach \r in {1,2.75,4.5,6.25,8} \draw[gray] (0,0) circle (\r);
    \fill[black] (0,0) circle (0.1) node[below=1pt, font=\scriptsize] {$x$};
    \foreach \p in {(0.836,0.550),(2.221,1.621),(3.506,2.819),(5.305,3.305),(6.566,4.566)}
      \filldraw[draw=retained, fill=retainedfill, fill opacity=0.8] \p circle (0.42);
    \draw[deleted, thick, densely dashed] (-0.45,0.25) -- (0.3,-0.4) -- (0.8,0.5) -- (1.3,1.2) -- (2.6,1.3) -- (2.2,1.6) -- (2.9,2.3) -- (3.6,2.9) -- (5.2,3.2) -- (5.6,3.6) -- (6.6,4.6) -- (7.1,4.7);
    \foreach \p in {(0.836,0.550),(2.221,1.621),(3.506,2.819),(5.305,3.305),(6.566,4.566)}
      \fill[retained] \p circle (0.11);
    \node[font=\scriptsize, anchor=north west, inner sep=1pt] at (0.95,0.35) {$x_1$};
    \node[font=\scriptsize, anchor=south west, inner sep=1pt] at (6.95,4.85) {$x_a$};
    \node[font=\scriptsize, anchor=north west, inner sep=2pt] at (3.75,2.55) {$\mathcal R_i$};
    \node[font=\scriptsize, fill=white, inner sep=1pt] at (-1.9,0) {$M\alpha$};
    \node[font=\scriptsize, fill=white, inner sep=1pt] at (0,-8) {$8M\alpha$};
  \end{scope}
\end{tikzpicture}

%% file: figures/fig_shared_line.tex
\begin{tikzpicture}[x=1cm,y=1cm,font=\small]
  \foreach \x/\i in {0/1,4.6/2,9.2/3}{
    \filldraw[fill=black!3,draw=black!50] (\x,0) circle (.98);
    \node at (\x,-1.25) {$\mathcal R_{\i}$};
  }
  \draw[black!45] (-.43,-1.09) -- (-.22,1.08);
  \draw[black!45] (5.20,-1.08) -- (4.87,1.12);
  \draw[black!45] (8.61,-1.08) -- (8.95,1.13);
  \draw[very thick,retained] (-1.2,-.17) -- (10.6,-.17)
    node[right,text=black] {$\ell_1$};
  \draw[very thick,deleted,dashed] (-1.2,1.008) -- (10.6,-1.824)
    node[right,text=black] {$\ell_2$};
  \foreach \x/\i in {0/1,4.6/2,9.2/3}{
    \fill (\x,0) circle (1pt) node[above right=1pt] {$x_{\i}$};
  }
  \node at (0,-1.72) {$\ell_1,\ell_2$};
  \node at (4.6,-1.72) {$\ell_1,\ell_2$};
  \node at (9.2,-1.72) {$\ell_1$};
\end{tikzpicture}

%% file: figures/fig_circle_construction.tex
\begin{tikzpicture}[>=latex,font=\small,
  ring/.style={draw=black!56,line width=.55pt},
  dim/.style={draw=black!75,thin},
  point/.style={circle,fill=retained,inner sep=1.65pt},
  disk/.style={draw=retained,fill=retainedfill,line width=.65pt}]
  \begin{scope}[shift={(0cm,0.06cm)}]
    \draw[ring] (0,0) circle (1.35);
    \foreach \t in {0,15,...,345} \fill[black!56] (\t:1.35) circle (0.85pt);
    \coordinate (k) at (30:1.35);
    \draw[dim,->] (0,0)--(k);
    \fill (0,0) circle (1.25pt) node[below left,inner sep=1.1pt] {$0$};
    \node[point] at (k) {};
    \node[anchor=south west,inner sep=2pt] at (k) {$k_i\in K_i$};
    \draw[dim,->] (0,0)--(203:1.35) node[midway,above,sloped,inner sep=1pt] {$M\beta_i$};
  \end{scope}
  \draw[->,thick] (2.05,.03)--(4.06,.03)
    node[midway,above=3pt,inner sep=1pt] {$k\mapsto x+\alpha k$};
  \begin{scope}[shift={(4.85cm,-.93cm)},x=.86cm,y=.86cm]
    \coordinate (X) at (0,0);
    \coordinate (P) at (26:2.70);
    \coordinate (Q) at (57:3.50);
    \foreach \r in {2.70,3.50} {
      \draw[ring] (-8:\r) arc[start angle=-8,end angle=79,radius=\r];
      \foreach \t in {1,7,...,79} \fill[black!55] (\t:\r) circle[radius=.029];
    }
    \draw[dim] (X)--(3.5,0);
    \draw[dim] (X)--(P) (X)--(Q);
    \fill (X) circle (1.25pt) node[below left,inner sep=1pt] {$x$};
    \path[disk] (P) circle[radius=.29];
    \path[disk] (Q) circle[radius=.29];
    \draw[black!65,densely dotted] (P)--(Q);
    \draw[deleted,thick,dashed] (1.41,.75)--(4.26,1.37)
      node[right,inner sep=2pt,text=black] {$\ell\in\Delta$};
    \node[point] at (P) {};
    \node[point] at (Q) {};
    \draw[dim] ($(P)+(.10,-.12)$)--($(P)+(.43,-.44)$);
    \node[anchor=west,inner sep=1.5pt] at ($(P)+(.43,-.44)$) {$x_i$};
    \node[anchor=east,inner sep=1.5pt] at ($(Q)+(-.34,-.03)$) {$x_{i+1}$};
    \draw[dim] ($(P)+(.23,.17)$)--(3.24,1.84)--(3.48,1.84);
    \node[anchor=west,inner sep=2pt] at (3.48,1.84) {$\mathcal R_i=\bar B(x_i,9\alpha)$};
    \draw[dim] (2.70,-.015)--(2.70,-.43) (3.50,-.015)--(3.50,-.43);
    \draw[dim,<->] (2.70,-.35)--(3.50,-.35) node[midway,below=1pt] {$D$};
  \end{scope}
\end{tikzpicture}

%% file: figures/fig_subcrossings.tex
\begin{tikzpicture}
  \begin{scope}[font=\small]
    \def\rad{2.45}
    \def\topline{2.38}
    \def\crossline{0.64}
    \def\halfwidth{0.19}
    \def\emptypt#1{\draw[draw=black!65, fill=white, line width=.45pt]
      #1 circle[radius=.041];}
    \def\tangentpt#1{\begin{scope}[shift={#1}]
      \filldraw[draw=retained!85!black, fill=retained!75, line width=.38pt]
      (0,.084) -- (-.074,-.049) -- (.074,-.049) -- cycle;\end{scope}}
    \def\crosspt#1{\begin{scope}[shift={#1}]
      \filldraw[draw=deleted!70!black, fill=deleted!85!black, line width=.38pt]
      (-.056,-.056) rectangle (.056,.056);\end{scope}}
    \fill[retained!13] (-3.02,{\topline-\halfwidth}) rectangle (3.02,{\topline+\halfwidth});
    \fill[deleted!20,opacity=.85] ({\crossline-\halfwidth},-2.68)
          rectangle ({\crossline+\halfwidth},2.85);
    \draw[retained!85!black, densely dashed, line width=.65pt]
      (-3.02,\topline) -- (3.02,\topline);
    \draw[deleted!75!black, line width=.65pt]
      (\crossline,-2.68) -- (\crossline,2.85);
    \node[anchor=south west,font=\small,text=retained!65!black] at (-3.02,2.58)
      {$\ell_t\in T_i$};
    \node[anchor=west,font=\small,text=deleted!65!black] at (.79,-2.68)
      {$\ell_c\in\Delta\setminus T_i$};
    \draw[black!40] (0,0) circle (\rad);
    \foreach \ang in {0,4,...,356}{
      \pgfmathtruncatemacro{\crosshit}{abs(\rad*cos(\ang)-\crossline)<=\halfwidth}
      \pgfmathtruncatemacro{\tanhit}{abs(\rad*sin(\ang)-\topline)<=\halfwidth}
      \ifnum\crosshit=1 \crosspt{(\ang:\rad)}
      \else\ifnum\tanhit=1 \tangentpt{(\ang:\rad)}
      \else \emptypt{(\ang:\rad)}\fi\fi
    }
    \fill (0,0) circle(.038) node[below left,inner sep=1.5pt] {$x$};
    \node[font=\scriptsize,align=center] (both) at (-.93,1.15) {both bands\\$k\in K_i^{\mathrm{nt}}$};
    \draw[black!75,thin,->,shorten >=2.5pt] (both.north east) -- (76:\rad);
    \node[anchor=east] at (-1.44,-3.2) {$K_i:$};
    \emptypt{(-1.13,-3.2)} \node[anchor=west] at (-.99,-3.2) {$K_i^{0}$};
    \tangentpt{(.16,-3.2)} \node[anchor=west] at (.30,-3.2) {$K_i^{\mathrm{t}}$};
    \crosspt{(1.44,-3.2)} \node[anchor=west] at (1.58,-3.2) {$K_i^{\mathrm{nt}}$};
  \end{scope}
\end{tikzpicture}

%% file: figures/fig_sparse_annuli.tex
\begin{tikzpicture}[font=\small,>=stealth]
 \begin{scope}[x=2.45cm,y=2.45cm]
  \foreach \i in {0,2}{
    \pgfmathsetmacro{\rin}{.75+\i/32}
    \pgfmathsetmacro{\rout}{\rin+1/32}
    \fill[even odd rule,retained!23] (0,0) circle[radius=\rout]
                                        (0,0) circle[radius=\rin];
  }
  \draw[gray] (0,0) circle[radius=1];
  \foreach \i in {0,...,4}{
    \pgfmathsetmacro{\ra}{.75+\i/32}
    \draw[retained!70,thin] (0,0) circle[radius=\ra];
  }
  \draw[black!65] (-.5,-.5) rectangle (.5,.5);
  \begin{scope}
    \clip (0,0) circle[radius=1];
    \draw[gray!65] (-1,.24)--(1,-.19) (.08,-1)--(.59,1) (-1,.44)--(1,.66);
    \draw[gray] (197:1)--(17:1);
    \draw[deleted!90!black] (17:.50)--(17:.896);
    \foreach \i in {0,...,22}{
      \fill[deleted!90!black] (17:{.50+.018*\i}) circle[radius=.53pt];
    }
  \end{scope}
  \fill (0,0) circle[radius=.8pt] node[below left,inner sep=3pt] {$z$};
  \node at (-.19,-.32) {$\mathcal Q(z)$};
  \draw[gray,<-] (125:1)--++(-.13,.14) node[left,black,inner sep=2pt] {$\bar B(z,1)$};
  \draw[retained!85!black,<-] (58:.829)--++(.24,.31) node[right,inner sep=2pt] {$A_{z,3}$};
  \draw[deleted!85!black,<-] (17:.896)--++(.17,.18) node[right,inner sep=2pt] {chain};
 \end{scope}
 \begin{scope}[shift={(4.40,0)},x=1.48cm,y=1cm]
   \node at (2,1.42) {Distances of the marked points from $z$};
   \foreach \i in {0,2} {
     \fill[retained!23] (\i,-.43) rectangle ({\i+1},.43);
   }
   \foreach \i in {0,...,4} {
     \draw[retained!80] (\i,-.47)--(\i,.47);
   }
   \draw[gray,->] (-.70,0)--(4.96,0);
   \foreach \i in {13,...,22}{
     \fill[deleted!90!black] ({32*(.50+.018*\i-.75)},0) circle[radius=1.55pt];
   }
   \foreach \i in {1,...,4} {
     \node at ({\i-.5},.71) {$A_{z,\i}$};
   }
   \node[below] at (0,-.5) {$3/4$};
   \node[below] at (4,-.5) {$7/8$};
   \draw[<->] (1,-.68)--node[midway,below,inner sep=2pt] {$3\rho$}(2,-.68);
   \draw[gray] (1,-.47)--(1,-.75) (2,-.47)--(2,-.75);
   \draw[deleted!80!black,<->] (2.368,-.32)--(2.944,-.32);
   \node[deleted!80!black] at (2.656,-.8) {$<2\rho$};
 \end{scope}
\end{tikzpicture}